\documentclass[a4paper,12pt]{amsart}
\usepackage{graphicx} 
\usepackage{inputenc}
\usepackage{tikz}
\usetikzlibrary{cd}
\usetikzlibrary{arrows.meta}
\IfFileExists{CJK.sty}{\usepackage{CJK}}{}
\usepackage[colorlinks=true,linkcolor=blue,citecolor=blue,urlcolor=blue]{hyperref}
\usepackage{geometry,url,color}
\usepackage{amsfonts,amssymb,amsmath,fancyhdr,mathrsfs}
\usepackage{amsthm,array,ragged2e,graphicx,enumitem}
\usepackage{booktabs,float,multirow,diagbox,longtable}
\usepackage{xcolor}
\usepackage{doi}
\usepackage{capt-of}
\usepackage[numbers,square]{natbib}

\allowdisplaybreaks
\justifying
\numberwithin{equation}{section}
\newtheorem{theorem}{Theorem}[section]
\newtheorem{definition}[theorem]{Definition}
\newtheorem{lemma}[theorem]{Lemma}
\newtheorem{proposition}[theorem]{Proposition}

\newtheorem{corollary}[theorem]{Corollary}

\newtheorem{example}[theorem]{Example}

\newcommand{\Aut}{\mathrm{Aut}}
\newcommand{\Hom}{\mathrm{Hom}}
\newcommand{\End}{\mathrm{End}}
\newcommand{\id}{\mathrm{id}}

\newcommand{\Ker}{\mathrm{Ker}}
\newcommand{\im}{\mathrm{Im}}
\newcommand{\Coker}{\mathrm{Coker}}

\newcommand{\Span}{\mathrm{span}}

\newcommand{\Res}{\mathrm{Res}}

\newcommand{\Ext}{\mathrm{Ext}}

\newcommand{\Tot}{\mathrm{Tot}}
\newcommand{\cone}{\mathrm{cone}}

\newcommand{\op}{\mathrm{op}}

\newcommand{\diff}{\mathrm{d}}
\newcommand{\mmod}{\mathrm{mod}}

\newcommand{\rep}{\mathrm{rep}}

\newcommand{\rk}{\mathrm{rk}}

\newcommand{\Stab}{\mathrm{Stab}}

\newcommand{\linp}[1]{\left\langle#1\right\rangle}
\newcommand{\udv}{\underline{\dim}}
\newcommand{\GL}{\mathrm{GL}}

\newcommand{\codim}{\mathrm{codim}}

\newcommand{\add}{\mathrm{add}}

\newcommand{\Iso}{\mathrm{Iso}}

\newcommand{\pr}{\mathrm{pr}}

\newcommand{\Fl}{\mathrm{Fl}}

\newcommand{\Gr}{\mathrm{Gr}}
\newcommand{\wt}{\mathrm{wt}}
\newcommand{\IC}{\mathrm{IC}}
\newcommand{\st}{\mathrm{st}}
\newcommand{\grmod}{\mathrm{grmod}}
\newcommand{\grproj}{\mathrm{grproj}}
\newcommand{\gr}{\mathrm{gr}}
\newcommand{\pt}{\mathrm{pt}}

\title[Categorical Reineke Inversion and KLR Algebras]{Categorical Reineke Inversion and Projective Resolutions over KLR Algebras}
\author[Wenyu Gao and Fan Xu]{Wenyu Gao* and Fan Xu}
\address{Department of Mathematical Sciences\\
Tsinghua University,\hfill\break
Beijing 100084, P.~R.~China} \email{gwy23@mails.tsinghua.edu.cn (W. Gao)}
\address{Department of Mathematical Sciences\\
Tsinghua University,\hfill\break
Beijing 100084, P.~R.~China} \email{fanxu@mail.tsinghua.edu.cn (F. Xu)}
\thanks{$*$~Corresponding author.}


\begin{document}
\begin{abstract}
Let $Q$ be a finite acyclic quiver and $\mu$ a slope function on $\rep_{\mathbb{C}}Q$. For any nonzero dimension vector $\gamma$, we construct a complex of sheaves using flags of $\mu$-destabilizing subobjects. We prove that its total complex is isomorphic to the extension by zero of the constant sheaf on the $\mu$-semistable locus. This gives a categorification of Reineke inversion. Using the normalized Lusztig complex, we associate to the semistable locus a graded left module $M_\mu(\gamma)$ over the KLR algebra $R(\gamma)$. We prove that applying a contravariant Ext functor term by term to the shifted Reineke complex gives a graded projective resolution of $M_\mu(\gamma)$ of length at most $\sum_{i\in Q_0}\gamma_i-1$. If the semistable locus is nonempty, $M_\mu(\gamma)$ is indecomposable and graded projective over the corresponding face quotient. For each real Schur root in symmetric affine type, we obtain a graded projective resolution of the real root module for a suitable convex order and an expansion of the corresponding PBW root vector in the canonical basis. We also prove that two slope functions give the same semistable locus in dimension vector $\gamma$ if and only if the corresponding graded $R(\gamma)$-modules are isomorphic.
\end{abstract}
\maketitle

\section{Introduction}
In \cite{Rei2003}, Reineke used the existence and uniqueness of Harder--Narasimhan (HN for short) filtrations of representations of quivers over finite fields to obtain a recursion in the Ringel--Hall algebra. He solved this recursion in \cite[Theorem~5.1]{Rei2003}. Bridgeland and Toledano Laredo \cite[\S5.4]{BT2012} stated the HN identity and Reineke inversion in the Hall algebra of constructible functions.

In \cite{Lus1991}, Lusztig constructed the canonical basis of the negative part $U^-$ of a quantum group using perverse sheaves on quiver representation varieties. The basis elements correspond to the simple perverse sheaves occurring, up to shifts, in the direct images of constant sheaves under the maps forgetting complete graded flags of subrepresentations. See also \cite{Sch2009}.

Khovanov and Lauda \cite{KL2009,KL2011} and Rouquier \cite{Rou2008} independently introduced a family of graded algebras, called Khovanov--Lauda--Rouquier (KLR for short) algebras. Their categories of finitely generated graded projective modules categorify the integral form of $U^-$. In the symmetric case, Varagnolo and Vasserot \cite{VV2011} realized KLR algebras as Ext-algebras of Lusztig complexes. In characteristic zero, they identified the canonical basis with the classes of suitably shifted indecomposable graded projective modules.

Using this geometric realization, Kato \cite{Kat2014} categorified PBW bases in types $A$, $D$ and $E$. Brundan, Kleshchev and McNamara \cite{BKM2014} gave an algebraic construction of standard modules categorifying PBW bases in all finite types. McNamara \cite{McN2017} constructed such modules in symmetric affine type. In particular, the class of a real root module is the corresponding PBW root vector \cite[Theorem~18.2]{McN2017}.

In the present paper, we categorify Reineke inversion by a complex whose terms belong to the Lusztig category. We prove that the corresponding complex of graded projective modules over the KLR algebra is a projective resolution.

\subsection{Main results of the paper}
Let $Q$ be a finite acyclic quiver and $\mu$ a slope function on $\mathcal{A}=\rep_{\mathbb{C}}Q$. Fix $0\neq\gamma\in\mathbb{N}Q_0$. In $\mathcal{H}(\mathcal{A})$, write $\kappa_\gamma$ and $\delta^\mu_\gamma$ for the characteristic functions of the representation variety $\mathbb{E}_\gamma$ and its $\mu$-semistable locus $\mathbb{E}^\mu_\gamma$, respectively. Reineke inversion takes the form
\[\delta^\mu_\gamma=\sum_{d\in\mathscr{D}_\mu(\gamma)}(-1)^{\ell(d)-1}\kappa_{\gamma^1}*\dots*\kappa_{\gamma^{\ell(d)}},\]
where $\mathscr{D}_\mu(\gamma)$ consists of the ordered factorizations $d=(\gamma^1,\dots,\gamma^s)$ of $\gamma$ into nonzero dimension vectors such that
\[\mu(\gamma^1+\dots+\gamma^r)>\mu(\gamma),\qquad 1\leqslant r<\ell(d)=s.\]
For $M\in\mathbb{E}_\gamma$, let $\mathcal{F}_d(M)$ be the variety of flags $0=U_0\subsetneqq\dots\subsetneqq U_s=M$ of subrepresentations with $\udv(U_r/U_{r-1})=\gamma^r$. Then $(\kappa_{\gamma^1}*\dots*\kappa_{\gamma^s})(M)=\chi(\mathcal{F}_d(M))$.

Let $G_\gamma=\prod_{i\in Q_0}\GL_{\gamma_i}(\mathbb{C})$ act on $\mathbb{E}_\gamma$ by base change. Write $j_{\mu,\gamma}:\mathbb{E}^\mu_\gamma\hookrightarrow\mathbb{E}_\gamma$ for the open embedding and $q_d:\widetilde{\mathcal{F}}_d\rightarrow\mathbb{E}_\gamma$ for the projection $(M,U_\bullet)\mapsto M$ with $U_\bullet\in\mathcal{F}_d(M)$. In Section 3, we define the \emph{Reineke complex} $\mathcal{I}^\bullet_\mu(\gamma)$ with terms
\[\mathcal{I}^p_\mu(\gamma)=\bigoplus_{\substack{d\in\mathscr{D}_\mu(\gamma)\\\ell(d)=p+1}}K_d,\qquad K_d=q_{d*}\mathbb{Q}_{\widetilde{\mathcal{F}}_d}.\]
The differential $\partial^p$ is the alternating sum of the maps induced by forgetting $U_r$.
\begin{theorem}[Theorem~\ref{categorification of Reineke inversion}]
    In $D^b_{G_\gamma}(\mathbb{E}_\gamma)$, we have a natural isomorphism
    \[\Tot\mathcal{I}^\bullet_\mu(\gamma)\cong j_{\mu,\gamma,!}\mathbb{Q}_{\mathbb{E}^\mu_\gamma}.\]
\end{theorem}
Taking the Euler characteristics of the stalks, we recover (\ref{Reineke inversion}).

For the normalized Lusztig complex $\mathcal{L}_\gamma$, we consider the KLR algebra $R(\gamma)$ and the contravariant functor $Y_\gamma$ given by
\[R(\gamma)=\Ext^\bullet_{G_\gamma}(\mathcal{L}_\gamma,\mathcal{L}_\gamma),\qquad Y_\gamma(X)=\Ext^\bullet_{G_\gamma}(X,\mathcal{L}_\gamma).\]
Write $D_\gamma=\dim\mathbb{E}_\gamma$ and $C_\gamma=\mathbb{Q}_{\mathbb{E}_\gamma}[D_\gamma]$. Set
\[P^\mu_p(\gamma)=Y_\gamma(\mathcal{I}^p_\mu(\gamma)[D_\gamma]),\qquad M_\mu(\gamma)=Y_\gamma(j_{\mu,\gamma,!}j_{\mu,\gamma}^*C_\gamma).\]
By Proposition~\ref{Kd in Lusztig category}, each $K_d$ belongs to the Lusztig category $\mathcal{Q}_\gamma$. Hence each $P^\mu_p(\gamma)$ is graded projective. Our main result is the following theorem.
\begin{theorem}[Theorem~\ref{general projective resolution}]
    For any slope function $\mu$, the sequence
    \[\dots\longrightarrow P^\mu_2(\gamma)\xrightarrow{\partial_2}P^\mu_1(\gamma)\xrightarrow{\partial_1}P^\mu_0(\gamma)\xrightarrow{Y_\gamma(\eta)}M_\mu(\gamma)\longrightarrow0\]
    is a graded projective resolution of $M_\mu(\gamma)$ over $R(\gamma)$ of length at most $\dim\gamma-1$.
\end{theorem}
Here $\dim\gamma=\sum_{i\in Q_0}\gamma_i$, $\partial_p=Y_\gamma(\partial^{p-1}[D_\gamma])$ and $\eta:j_{\mu,\gamma,!}j_{\mu,\gamma}^*C_\gamma\rightarrow C_\gamma$ is the counit. The proof uses the purity in Proposition~\ref{purity of compactly supported cohomology} and the surjectivity of the restriction map in Theorem~\ref{surjectivity of restriction}.

By Proposition~\ref{indecomposable projective module over the face quotient}, $M_\mu(\gamma)\cong S_\mu(\gamma)\otimes_{R(\gamma)}P^\mu_0(\gamma)$, where $S_\mu(\gamma)$ is the face quotient of $R(\gamma)$. If $\mathbb{E}^\mu_\gamma\neq\varnothing$, then $M_\mu(\gamma)$ is indecomposable and graded projective over $S_\mu(\gamma)$.

Let $\beta$ be a real Schur root and $M_\beta$ the exceptional representation of dimension vector $\beta$. Whenever $M_\beta$ is $\mu$-stable, $\mathbb{E}^\mu_\beta$ coincides with the orbit of $M_\beta$ under the $G_\beta$-action. Thus all such $\mu$ give the same module $M(\beta)=M_\mu(\beta)$ (Theorem~\ref{projective resolution for a real Schur root}).
\begin{theorem}[Theorem~\ref{affine real root module} and Corollary~\ref{PBW root vector and Reineke complex}]
    Suppose that $Q$ is of affine type. Let $\Delta(\beta)$ and $E_\beta$ be the real root module and the PBW root vector for the convex order in Subsection~\ref{real root modules in affine type}, respectively. If $M_\beta$ is $\mu$-stable, then
    \[M(\beta)\cong\Delta(\beta),\qquad E_\beta=\sum_{p=0}^{\dim\beta-1}(-1)^p[P^\mu_p(\beta)].\]
\end{theorem}
Multiplying by $1-v^2$, we obtain the expansion of the dual canonical basis element $G^*_{b_\beta}$ corresponding to $C_\beta$ in the canonical basis (Theorem~\ref{dual canonical basis and Reineke complex}).

Finally, in Section 6 we compare the resolutions for different slope functions.
\begin{theorem}[Lemma~\ref{inclusion of semistable loci} and Theorem~\ref{comparison of minimal complexes}]
    Let $\mu,\nu$ be two slope functions. Then $\mathbb{E}^\mu_\gamma\subseteq\mathbb{E}^\nu_\gamma$ if and only if there exists a surjective homomorphism $M_\nu(\gamma)\twoheadrightarrow M_\mu(\gamma)$ of graded left $R(\gamma)$-modules. Moreover,
    \[\mathbb{E}^\mu_\gamma=\mathbb{E}^\nu_\gamma\iff M_\mu(\gamma)\cong M_\nu(\gamma)\iff(P^\mu_\bullet(\gamma))^{\min}\cong(P^\nu_\bullet(\gamma))^{\min}.\]
\end{theorem}
For the family $\mu_t$ in Example~\ref{wall-crossing for A3} of type $A_3$, the semistable locus is constant for $-1<t<1$, whereas $P^{\mu_t}_\bullet(\gamma)$ is minimal if and only if $t=0$.

\subsection{Connections with existing works}
In the cohomological wall-crossing formula of Davison and Meinhardt \cite[Theorem~B]{DM2020}, the semistable factors are ordered by decreasing slopes as in (\ref{HN identity}). In (\ref{Reineke inversion}), we require $\mu(U_r)>\mu(M)$ for $1\leqslant r<s$, and the quotients $U_r/U_{r-1}$ need not be semistable.

In \cite[\S5]{Rei2003}, Reineke considered coarsenings of an ordered factorization. We consider the partially ordered variety $P_\mu(M)$ of destabilizing subobjects of a $\mu$-unstable representation $M$. For the first HN factor $A$ of $M$, we have $U+A\in P_\mu(M)$ for any $U\in P_\mu(M)$, but $U\mapsto U+A$ need not be a morphism of varieties. In Proposition~\ref{augmentation for an unstable object}, we use pairs of flags to reduce to $\{U\in P_\mu(M)\mid A\subseteq U\}$. Since $A$ is its least element, the augmented complex is acyclic as in the cohomological inclusion--exclusion of Das and Howe \cite[Lemma~3.2.4]{DH2024}.

In finite type, the resolutions in \cite[\S4.5]{BKM2014} are constructed recursively using minimal pairs of positive roots in finite type. Our construction uses the ordered factorizations in (\ref{Reineke inversion}) for any $\gamma\neq0$. For a real Schur root $\beta$ in affine type and the convex order in Subsection~\ref{real root modules in affine type}, $\Delta(\beta)$ is projective in the cuspidal category \cite[Definition~2.21]{MT2017}. Our construction gives a graded projective resolution of $\Delta(\beta)$ over $R(\beta)$.
\subsection{Conventions and notation}
In this paper, we always write $\mathbb{N}=\{0,1,2,\dots\}$. For any $i\in Q_0$, we write $e_i$ for the dimension vector of the simple representation at $i$. We also write $e_i$ for the trivial path at $i$ when there is no ambiguity.

Every subcategory is assumed to be full. For a category $\mathcal{C}$, we write $X\in\mathcal{C}$ to mean that $X$ is an object of $\mathcal{C}$, and $\mathcal{B}\subseteq\mathcal{C}$ to mean that $\mathcal{B}$ is a subcategory of $\mathcal{C}$. We write $\Iso(\mathcal{C})$ for the set of isomorphism classes of objects of $\mathcal{C}$. When there is no ambiguity, we also write $X$ for its isomorphism class in $\Iso(\mathcal{C})$.

Let $\mathcal{S}$ be a collection of objects of an additive category $\mathcal{C}$. We denote by $\add\mathcal{S}$ the additive hull of $\mathcal{S}$, namely the smallest additive subcategory of $\mathcal{C}$ containing all direct summands of finite direct sums of objects in $\mathcal{S}$. If $\mathcal{S}=\{X_1,\dots,X_n\}$ is finite, we also write $\add(X_1,\dots,X_n)=\add\mathcal{S}$.

For an additive category $\mathcal{C}$, we write $K_0^\oplus(\mathcal{C})$ for its split Grothendieck group and $[X]$ for the class of $X\in\mathcal{C}$ in $K_0^\oplus(\mathcal{C})$. If $\mathcal{C}$ is abelian or triangulated, we write $K_0(\mathcal{C})$ for its Grothendieck group and $\udv X$ for the class of $X$ in $K_0(\mathcal{C})$. When there is no ambiguity, we also write $[X]$ for its image in $K_0(\mathcal{C})$.

For a continuous map $f$ between topological spaces, we write $^\circ f_*$ and $^\circ f_!$ for the direct image functor and the direct image functor with proper support, respectively. We write $f_*$ and $f_!$ for their right derived functors.

For a graded $\mathbb{Q}$-algebra $R$, we write $R-\grmod$ for the category of finitely generated graded left $R$-modules and $R-\grproj$ for its subcategory consisting of graded projective modules. Unless otherwise specified, all homomorphisms of graded modules are of degree zero. For $M=\bigoplus_{n\in\mathbb{Z}}M^n\in R-\grmod$ and $a\in\mathbb{Z}$, we denote by $M\linp{a}$ the grading shift of $M$ given by
\[(M\linp{a})^n=M^{n-a},\qquad n\in\mathbb{Z}.\]

For the reader's convenience, we list the most frequently used notation in the following table.
\par
\ifdim\dimexpr\pagegoal-\pagetotal\relax<6\baselineskip
    \newpage
\fi
\begingroup
\footnotesize
\setlength{\tabcolsep}{5pt}
\setlength{\extrarowheight}{0.35pt}
\setlength{\LTpre}{0.75\baselineskip}
\setlength{\LTpost}{0.5\baselineskip}
\renewcommand{\arraystretch}{1.12}
\newcommand{\RnkSub}[1]{\hyperlink{subsection.#1}{#1}}
\begin{longtable}{@{}>{\raggedright\arraybackslash}p{.215\linewidth}
                     >{\raggedright\arraybackslash}p{\dimexpr.63\linewidth-4\tabcolsep\relax}
                     >{\centering\arraybackslash}p{.155\linewidth}@{}}
\toprule
\textbf{Notation} & \textbf{Description} & \textbf{Subsection} \\
\midrule
\endhead
\midrule
\endfoot
\bottomrule
\endlastfoot
$\mathcal{A}_\gamma$ & $R(\gamma)-\grmod$ & \RnkSub{4.3} \\
$\mathcal{A}_\mu(a)$ & $\mu$-semistable objects of slope $a$ and the zero object & \RnkSub{2.2} \\
\addlinespace[1.8pt]
$\mathcal{B}_\gamma$ & Classes of simple perverse summands of shifts of $\mathcal{L}_\gamma$ & \RnkSub{4.1} \\
$B_\mu(\gamma)$ & $\{\alpha\in\mathbb{N} Q_0\mid 0<\alpha<\gamma,\ \mu(\alpha)>\mu(\gamma)\}$ & \RnkSub{6.1} \\
$b_{\mathbf{i}}$ & $\dim\widetilde{\mathcal{F}}_{d_{\mathbf{i}}}$ & \RnkSub{4.4} \\
\addlinespace[1.8pt]
$C_\gamma$ & $K_{(\gamma)}[D_\gamma]=\mathbb{Q}_{\mathbb{E}_\gamma}[D_\gamma]=\IC(\mathbb{E}_\gamma,\mathbb{Q})$ & \RnkSub{4.1} \\
$c_\gamma$ & $\Theta-\mu(\gamma)\rho$ & \RnkSub{3.1} \\
$c^\mu_\gamma$ & $\Theta-\mu(\gamma)\rho$ with the slope function indicated & \RnkSub{6.1} \\
\addlinespace[1.8pt]
$d_{\mathbf{i}}$ & $(e_{i_1},\dots,e_{i_m})$ for $\mathbf{i}=(i_1,\dots,i_m)$ & \RnkSub{4.1} \\
$D_\gamma$ & $\dim\mathbb{E}_\gamma=\sum_{\alpha\in Q_1}\gamma_{s(\alpha)}\gamma_{t(\alpha)}$ & \RnkSub{4.1} \\
$\mathscr{D}_\mu(\gamma)$ & Ordered factorizations $d$ of $\gamma$ with $\mu(\gamma^1+\dots+\gamma^r)>\mu(\gamma)$ for $1\leqslant r<\ell(d)$ & \RnkSub{3.1} \\
$D_T$ & Division ring $\End_{\overline{\mathcal{P}}_\gamma}(\pi T)$ & \RnkSub{6.3} \\
\addlinespace[1.8pt]
$e(\mathbf{i})$ & Idempotent $\iota_{\mathbf{i}}\circ\pi_{\mathbf{i}}$ in $R(\gamma)$ & \RnkSub{4.3} \\
$e(\lambda,\nu)$ & $\sum_{\wt\mathbf{i}=\lambda,\,\wt\mathbf{j}=\nu}e(\mathbf{ij})$ & \RnkSub{4.7} \\
$\mathbb{E}_\gamma$ & Variety of representations of $Q$ of dimension vector $\gamma$ & \RnkSub{2.3} \\
$\mathbb{E}^\mu_\gamma$ & $\mu$-semistable locus in $\mathbb{E}_\gamma$ & \RnkSub{2.5} \\
$\Ext^n_{G_\gamma}(X,Y)$ & $\Hom_{D^b_{G_\gamma}(\mathbb{E}_\gamma)}(X,Y[n])$ & \RnkSub{4.3} \\
$\Ext^\bullet_{G_\gamma}(X,Y)$ & $\bigoplus_{n\in\mathbb{Z}}\Ext^n_{G_\gamma}(X,Y)$ & \RnkSub{4.3} \\
\addlinespace[1.8pt]
$F_{\mu,\nu}$ & Projection $\mathcal{I}_\mu^\bullet(\gamma)\to\mathcal{I}_\nu^\bullet(\gamma)$ for $B_\nu(\gamma)\subseteq B_\mu(\gamma)$ & \RnkSub{6.1} \\
$\mathcal{F}_d(M)$ & Variety of flags of subrepresentations of $M$ of type $d$ & \RnkSub{3.1} \\
$\widetilde{\mathcal{F}}_d$ & $\{(M,U_\bullet)\mid M\in\mathbb{E}_\gamma,\ U_\bullet\in\mathcal{F}_d(M)\}$ & \RnkSub{3.2} \\
$\Fl_d(V_\gamma)$ & Variety of $Q_0$-graded flags in $V_\gamma$ of type $d$ & \RnkSub{3.2} \\
$\Fl(V)$ & Complete flag variety of $V$ & \RnkSub{4.1} \\
$f_{\nu,\mu}$ & Comparison map $P^\nu_\bullet(\gamma)\to P^\mu_\bullet(\gamma)$ for $\mathbb{E}^\mu_\gamma\subseteq\mathbb{E}^\nu_\gamma$ & \RnkSub{6.2} \\
\addlinespace[1.8pt]
$G_\gamma$ & Base change group $\prod_{i\in Q_0}\GL_{\gamma_i}(k)$ & \RnkSub{2.3} \\
$G\times_H Y$ & $(G\times Y)/H$ for $h\cdot(g,y)=(gh^{-1},hy)$ & \RnkSub{4.5} \\
\addlinespace[1.8pt]
$\mathcal{H}(\mathcal{A})$ & Ringel--Hall algebra $\bigoplus_\gamma\mathcal{H}(\mathcal{A})_\gamma$ & \RnkSub{2.4} \\
$\mathcal{H}(\mathcal{A})_\gamma$ & $G_\gamma$-invariant constructible functions on $\mathbb{E}_\gamma$ & \RnkSub{2.3} \\
$H_{\alpha,\gamma}$ & Wall $\gamma^\perp\cap\alpha^\perp$ for $0<\alpha<\gamma$, $\alpha\notin\mathbb{Q}\gamma$ & \RnkSub{6.1} \\
$H_c^k(X,\mathbb{Q})$ & Cohomology with compact support & \RnkSub{4.4} \\
$H^k_G(X,\mathbb{Q})$ & Equivariant cohomology $H^k(X\times_G EG,\mathbb{Q})$ & \RnkSub{4.5} \\
$H_k^{G_\gamma,\mathrm{BM}}(X,\mathbb{Q})$ & Equivariant Borel--Moore homology & \RnkSub{4.4} \\
$H_s^{\mathrm{BM}}(Z_{p,N},\mathbb{Q})$ & Borel--Moore homology $H_c^s(Z_{p,N},\mathbb{Q})^\vee$ & \RnkSub{4.6} \\
$h_{d,r}$ & Map $\widetilde{\mathcal{F}}_d\to\widetilde{\mathcal{F}}_{\partial_r d}$ forgetting $U_r$ & \RnkSub{3.2} \\
$h_{d,r,M}$ & Restriction of $h_{d,r}$ to $\mathcal{F}_d(M)$ & \RnkSub{3.2} \\
\addlinespace[1.8pt]
$\mathbf{i}=(i_1,\dots,i_m)$ & Word on the vertex set $Q_0$ & \RnkSub{4.1} \\
$\mathbf{ij}$ & Concatenation of the words $\mathbf{i}$ and $\mathbf{j}$ & \RnkSub{4.7} \\
$\mathcal{I}_\mu^\bullet(\gamma)$ & Reineke complex of dimension vector $\gamma$ & \RnkSub{3.2} \\
$\mathcal{I}_\mu^p(\gamma)$ & $\bigoplus_{d\in\mathscr{D}_\mu(\gamma),\,\ell(d)=p+1}K_d$ & \RnkSub{3.2} \\
$I_\mu(\gamma)$ & Ideal generated by $e(\lambda,\gamma-\lambda)$ for $0<\lambda<\gamma$ with $c_\gamma(\lambda)>0$ & \RnkSub{4.7} \\
$\IC_b$ & Simple equivariant perverse sheaf representing $b\in\mathcal{B}_\gamma$ & \RnkSub{4.1} \\
\addlinespace[1.8pt]
$j_\beta$ & Open embedding $\mathcal{O}_\beta\hookrightarrow\mathbb{E}_\beta$ & \RnkSub{5.1} \\
$j_{\mu,\gamma}$ & Open embedding $\mathbb{E}^\mu_\gamma\hookrightarrow\mathbb{E}_\gamma$ & \RnkSub{3.5} \\
$j_N$ & Open embedding $X^\mu_{\mathbf{i},N}\hookrightarrow Z_{0,N}$ & \RnkSub{4.6} \\
\addlinespace[1.8pt]
$K_d$ & $q_{d*}\mathbb{Q}_{\widetilde{\mathcal{F}}_d}$ & \RnkSub{3.2} \\
$\mathcal{K}_\mu^\bullet(\gamma)$ & Shifted Reineke complex, $\mathcal{K}^p_\mu(\gamma)=\mathcal{I}_\mu^p(\gamma)[D_\gamma]$ & \RnkSub{4.2} \\
\addlinespace[1.8pt]
$\ell(d)$ & Length of the ordered factorization $d$ & \RnkSub{3.1} \\
$L(\beta)$ & Self-dual simple cuspidal $R(\beta)$-module & \RnkSub{5.2} \\
$\mathcal{L}_{\mathbf{i}}$ & Lusztig complex $K_{d_{\mathbf{i}}}[\dim\widetilde{\mathcal{F}}_{d_{\mathbf{i}}}]$ & \RnkSub{4.1} \\
$\mathcal{L}_\gamma$ & Normalized Lusztig complex $\bigoplus_{\wt\mathbf{i}=\gamma}\mathcal{L}_{\mathbf{i}}$ & \RnkSub{4.1} \\
$\mathscr{L}_d^\bullet$ & Compatible $^\circ q_{d*}$-acyclic resolution of $\mathbb{Q}_{\widetilde{\mathcal{F}}_d}$ & \RnkSub{3.3} \\
$\mathscr{L}_r$ & Line bundle on $\mathcal{F}_{d_{\mathbf{i}}}(M_\beta)$ with fiber $U_r/U_{r-1}$ & \RnkSub{5.2} \\
\addlinespace[1.8pt]
$m^p_{b,a}$ & Multiplicity of $\IC_b[a]$ in $\mathcal{K}^p_\mu(\gamma)$ & \RnkSub{4.2} \\
$M_\beta$ & Exceptional representation of dimension vector $\beta$ & \RnkSub{5.1} \\
$M(\beta)$ & $Y_\beta(j_{\beta,!}\mathbb{Q}_{\mathcal{O}_\beta}[D_\beta])$ & \RnkSub{5.1} \\
$M_\mu(\gamma)$ & Graded left $R(\gamma)$-module $Y_\gamma(\mathcal{S}_{\mu,\gamma})$ & \RnkSub{4.3} \\
\addlinespace[1.8pt]
$n_{b,a}(\mathbf{i})$ & Multiplicity of $\IC_b[a]$ in $\mathcal{L}_{\mathbf{i}}$ & \RnkSub{4.1} \\
\addlinespace[1.8pt]
$\mathcal{O}_\beta$ & Open orbit $G_\beta M_\beta$ in $\mathbb{E}_\beta$ & \RnkSub{5.1} \\
\addlinespace[1.8pt]
$p_d$ & Projection $\widetilde{\mathcal{F}}_d\to\Fl_d(V_\gamma)$, $(M,U_\bullet)\mapsto U_\bullet$ & \RnkSub{3.2} \\
$P_\mu(M)$ & Projective variety of $\mu$-destabilizing subobjects of $M$ & \RnkSub{3.1} \\
$P_A$ & $\{V\in P_\mu(M)\mid A\subseteq V\}$ for the first HN factor $A$ & \RnkSub{3.1} \\
$P_b$ & Canonical projective module $Y_\gamma(\IC_b)$ & \RnkSub{4.3} \\
$P^\mu_p(\gamma)$ & Graded projective module $Y_\gamma(\mathcal{K}^p_\mu(\gamma))$ & \RnkSub{4.3} \\
$P^\mu_0(\gamma)$ & $Y_\gamma(C_\gamma)$, independent of $\mu$ & \RnkSub{4.3} \\
$P^\mu_\bullet(\gamma)$ & Graded projective complex $(P^\mu_p(\gamma),\partial_p)$ & \RnkSub{4.3} \\
$P_\bullet^{\min}$ & Minimal complex of a bounded chain complex $P_\bullet$ & \RnkSub{6.3} \\
$\mathcal{P}_\gamma$ & $R(\gamma)-\grproj$ & \RnkSub{4.3} \\
$\overline{\mathcal{P}}_\gamma$ & Quotient $\mathcal{P}_\gamma/\mathrm{rad}_{\mathcal{P}_\gamma}$ & \RnkSub{6.3} \\
\addlinespace[1.8pt]
$q_d$ & Projection $\widetilde{\mathcal{F}}_d\to\mathbb{E}_\gamma$, $(M,U_\bullet)\mapsto M$ & \RnkSub{3.2} \\
$\mathbb{Q}_X$ & Constant sheaf on $X$ with coefficients in $\mathbb{Q}$ & \RnkSub{3.2} \\
$\mathcal{Q}_\gamma$ & Lusztig category $\add\{\mathcal{L}_\gamma[a]\mid a\in\mathbb{Z}\}$ & \RnkSub{4.1} \\
\addlinespace[1.8pt]
$R(\gamma)$ & KLR algebra $\Ext^\bullet_{G_\gamma}(\mathcal{L}_\gamma,\mathcal{L}_\gamma)$ & \RnkSub{4.3} \\
$\Res_{\lambda,\nu}L$ & Restriction with underlying graded space $e(\lambda,\nu)L$ & \RnkSub{4.7} \\
\addlinespace[1.8pt]
$S_{\alpha,I}$ & Stratum in $W-W^\mu$ with $\udv M_1=\alpha$ and $M_1\in C_I$ & \RnkSub{4.5} \\
$S_\mu(\gamma)$ & Face quotient $R(\gamma)/I_\mu(\gamma)$ & \RnkSub{4.7} \\
$\mathcal{S}_{\mu,\gamma}$ & Extension by zero $j_{\mu,\gamma,!}\mathbb{Q}_{\mathbb{E}^\mu_\gamma}[D_\gamma]$ & \RnkSub{4.2} \\
\addlinespace[1.8pt]
$\Tot\mathcal{I}_\mu^\bullet(\gamma)$ & Total Reineke complex $(T^n,\diff^n)$ & \RnkSub{3.3} \\
$\Tot\mathcal{K}_\mu^\bullet(\gamma)$ & $(\Tot\mathcal{I}_\mu^\bullet(\gamma))[D_\gamma]$ & \RnkSub{4.2} \\
\addlinespace[1.8pt]
$u_{d,r}$ & Morphism $K_{\partial_r d}\to K_d$ induced by $h_{d,r}$ & \RnkSub{3.2} \\
$\overline{u}_{d,r}$ & $^\circ q_{\partial_r d*}(\lambda_{h_{d,r}})$ on the Godement resolutions & \RnkSub{3.3} \\
$\widetilde{u}_{d,r}$ & $\overline{u}_{d,r}$, precomposed with $\varepsilon_{\mathbb{E}_\gamma}$ if $\ell(d)=2$ & \RnkSub{3.3} \\
$U_N$ & Space of tuples of injections $\mathbb{C}^{\gamma_i}\hookrightarrow\mathbb{C}^N$ & \RnkSub{4.4} \\
\addlinespace[1.8pt]
$V_\gamma$ & $Q_0$-graded space $\bigoplus_{i\in Q_0}\mathbb{C}^{\gamma_i}$ & \RnkSub{3.2} \\
$V_I$ & $\Span_{\mathbb{C}}\{v_r\mid r\in I\}$ in the chosen graded basis & \RnkSub{4.5} \\
$V_p(T)$ & $\Hom_{\overline{\mathcal{P}}_\gamma}(\pi T,\pi P_p)$, a right $D_T$-vector space & \RnkSub{6.3} \\
$V_\bullet(T)$ & Complex $(V_p(T),d_p(T))$ & \RnkSub{6.3} \\
\addlinespace[1.8pt]
$W_\bullet^0$ & Standard graded flag of type $d_{\mathbf{i}}$ & \RnkSub{4.5} \\
$W$ & $\{M\in\mathbb{E}_\gamma\mid W_\bullet^0\in\mathcal{F}_{d_{\mathbf{i}}}(M)\}$ & \RnkSub{4.5} \\
$W^\mu$ & $W\cap\mathbb{E}^\mu_\gamma$ & \RnkSub{4.5} \\
$\wt\mathbf{i}$ & Weight $\sum_{r=1}^m e_{i_r}$ of the word $\mathbf{i}$ & \RnkSub{4.1} \\
\addlinespace[1.8pt]
$X\times_G EG$ & Borel construction $(X\times EG)/G$ & \RnkSub{4.5} \\
$X^\mu_{\mathbf{i}}$ & $q_{d_{\mathbf{i}}}^{-1}(\mathbb{E}^\mu_\gamma)$ & \RnkSub{4.5} \\
$X^\mu_{\mathbf{i},N}$ & $X^\mu_{\mathbf{i}}\times_{G_\gamma}U_N$ & \RnkSub{4.6} \\
\addlinespace[1.8pt]
$Y_\gamma(X)$ & $\Ext^\bullet_{G_\gamma}(X,\mathcal{L}_\gamma)$, a graded left $R(\gamma)$-module & \RnkSub{4.3} \\
$Y_\gamma(u)$ & $Y_\gamma(Y)\to Y_\gamma(X)$, $f\mapsto f\circ u$ for $u:X\to Y$ & \RnkSub{4.3} \\
\addlinespace[1.8pt]
$Z_{d,\mathbf{i}}$ & $\widetilde{\mathcal{F}}_d\times_{\mathbb{E}_\gamma}\widetilde{\mathcal{F}}_{d_{\mathbf{i}}}$ & \RnkSub{4.4} \\
$Z_{p,N}$ & $\bigsqcup_{d\in\mathscr{D}_\mu(\gamma),\,\ell(d)=p+1}Z_{d,\mathbf{i}}\times_{G_\gamma}U_N$ & \RnkSub{4.6} \\
\addlinespace[1.8pt]
$\Delta(\beta)$ & Real root module, the graded projective cover of $L(\beta)$ over $S_\nu(\beta)$ & \RnkSub{5.2} \\
$\varepsilon_X$ & Natural monomorphism $\mathbb{Q}_X\hookrightarrow\mathscr{J}_X^0$ & \RnkSub{3.3} \\
$\varepsilon_M^\bullet$ & Augmentation $\mathbb{Q}[0]\to C^\bullet(P_\mu(M))$ & \RnkSub{3.4} \\
$\eta_r$ & Adjunction unit $\mathbb{Q}_{\widetilde{\mathcal{F}}_{\partial_r d}}\to h_{d,r*}\mathbb{Q}_{\widetilde{\mathcal{F}}_d}$ & \RnkSub{3.2} \\
$\eta$ & Counit $\mathcal{S}_{\mu,\gamma}\to C_\gamma$ for $(j_{\mu,\gamma,!},j_{\mu,\gamma}^*)$ & \RnkSub{4.3} \\
$\eta_\mu$ & Counit $\mathcal{S}_{\mu,\gamma}\to C_\gamma$ for the slope function $\mu$ & \RnkSub{6.2} \\
$\iota_{\mathbf{i}}$ & Inclusion $\mathcal{L}_{\mathbf{i}}\hookrightarrow\mathcal{L}_\gamma$ & \RnkSub{4.3} \\
$\iota^\mu_{\mathbf{i}}$ & Open embedding $X^\mu_{\mathbf{i}}\hookrightarrow\widetilde{\mathcal{F}}_{d_{\mathbf{i}}}$ & \RnkSub{4.5} \\
$\lambda_h$ & Natural lift $\mathscr{J}_Y^\bullet\to{}^\circ h_*\mathscr{J}_X^\bullet$ for $h:X\to Y$ & \RnkSub{3.3} \\
$\pi_{\mathbf{i}}$ & Projection $\mathcal{L}_\gamma\twoheadrightarrow\mathcal{L}_{\mathbf{i}}$ & \RnkSub{4.3} \\
$\pi$ & Quotient functor $\mathcal{P}_\gamma\to\overline{\mathcal{P}}_\gamma$ & \RnkSub{6.3} \\
$\varphi^n_{\mathbf{i}}$ & $e(\mathbf{i})M_\mu(\gamma)^n\xrightarrow{\sim}H^{n+b_{\mathbf{i}}-D_\gamma}_{G_\gamma}(X^\mu_{\mathbf{i}},\mathbb{Q})$ & \RnkSub{4.6} \\
$\chi(X)$ & Topological Euler characteristic of $X$ & \RnkSub{2.4} \\
$\psi^k_{N,X}$ & $H^k_{G_\gamma}(X,\mathbb{Q})\xrightarrow{\sim}H^k(X\times_{G_\gamma}U_N,\mathbb{Q})$ for $k\leqslant 2c_N-2$ & \RnkSub{4.5} \\
\end{longtable}
\endgroup
\section{HN filtrations and Reineke inversion}
In this section, we briefly review some basic notions and results in the representation theory of quivers. For details, we refer the reader to \cite{BT2012} and \cite{Rei2003}. 

\subsection{Quivers and representations}
We first fix our conventions for quivers.
\begin{definition}
    A \emph{quiver} is a quadruple $Q=(Q_0,Q_1,s,t)$, where $Q_0$ and $Q_1$ are two finite sets, called the sets of \emph{vertices} and \emph{arrows}, respectively, and $s,t:Q_1\rightarrow Q_0$ are two maps, known as the \emph{source} and \emph{target} maps, respectively.
\end{definition}
\begin{definition}
    A \emph{path} of length $l\geqslant1$ in a quiver $Q$ is defined to be a sequence $a_1,\dots,a_l$ of arrows in $Q$ such that $t(a_i)=s(a_{i+1})$ for $1\leqslant i\leqslant l-1$. We denote this path by $a_l\dots a_1$, and write $s(a_l\dots a_1)=s(a_1),t(a_l\dots a_1)=t(a_l)$. At each vertex $i\in Q_0$, there is also a trivial path $e_i$ of length $0$, and we write $s(e_i)=t(e_i)=i$. A path $a_l\dots a_1$ with $l\geqslant1$ is called a \emph{cycle} if $s(a_1)=t(a_l)$. A quiver with no cycles is said to be \emph{acyclic}. All quivers considered in this paper are assumed to be acyclic.
\end{definition}
Let $k$ be a field. We denote the \emph{path algebra} of $Q$ over $k$ by $kQ$. As a $k$-vector space, $kQ$ has a basis consisting of all paths in $Q$. For paths $p$ and $q$, the product $qp$ is the concatenation of $p$ followed by $q$ if $t(p)=s(q)$, and is zero otherwise. We have the canonical equivalence between the category $\rep_kQ$ of (finite-dimensional) representations of $Q$ over $k$ and the category $\mmod kQ$ of (finite-dimensional) left $kQ$-modules. It is well known that both categories are abelian $k$-categories. See \cite{ASS2006}. We will always identify these categories via this equivalence and write $\mathcal{A}=\rep_kQ$. Its Grothendieck group $K_0(\mathcal{A})$ is isomorphic to $\mathbb{Z}Q_0$ via the dimension vector map $\udv$. We always identify $K_0(\mathcal{A})$ with $\mathbb{Z}Q_0$ via $\udv$. We fix the order $\leqslant$ on $\mathbb{Z}Q_0$ defined such that $\alpha\leqslant\beta$ if and only if $\alpha_i\leqslant\beta_i$ for any $i\in Q_0$.

\subsection{Slope functions and HN filtrations}
Let us fix two linear forms $\Theta,\rho:K_0(\mathcal{A})\cong\mathbb{Z}Q_0\rightarrow\mathbb{R}$ such that $\rho(\gamma)>0$ for any $0\neq\gamma\in\mathbb{N}Q_0$. Then we obtain a function
\begin{align*}
    \mu:\mathbb{N}Q_0-\{0\}&\rightarrow\mathbb{R}\\
    \gamma=(\gamma_i)_{i\in Q_0}&\mapsto\dfrac{\Theta(\gamma)}{\rho(\gamma)},
\end{align*}
called the \emph{slope function} associated to the pair $(\Theta,\rho)$. For $0\neq M\in\mathcal{A}$, we always write
\[\Theta(M)=\Theta(\udv M),\rho(M)=\rho(\udv M),\mu(M)=\mu(\udv M).\]
\begin{definition}\label{semistable object}
    Let $\mu$ be defined as above. An object $0\neq M\in\mathcal{A}$ is said to be
    \begin{enumerate}
        \item $\mu$-\emph{semistable} if $\mu(U)\leqslant\mu(M)$ for any $0\neq U\subseteq M$;
        \item $\mu$-\emph{stable} if $\mu(U)<\mu(M)$ for any $0\neq U\subsetneqq M$;
        \item $\mu$-\emph{unstable} if $M$ is not $\mu$-semistable.
    \end{enumerate}
\end{definition}
For any $a\in\mathbb{R}$, we denote by $\mathcal{A}_\mu(a)$ the full subcategory of $\mathcal{A}$ consisting of the zero object and all $\mu$-semistable objects of slope $a$. We recall the following three standard facts about slopes and stability. Our convention is a bit different from Reineke's, but the following results can be verified in a similar way.
\begin{lemma}[{\cite[Lemma 2.2]{Rei2003}}]\label{slope inequalities}
    Let $0\rightarrow L\rightarrow M\rightarrow N\rightarrow 0$ be a short exact sequence in $\mathcal{A}$ with $L,M,N\neq0$. Then
    \begin{enumerate}
        \item $\mu(L)\leqslant\mu(M)\iff\mu(M)\leqslant\mu(N)\iff\mu(L)\leqslant\mu(N)$;
        \item $\min(\mu(L),\mu(N))\leqslant\mu(M)\leqslant\max(\mu(L),\mu(N))$;
        \item if $\mu(L)=\mu(M)=\mu(N)$, then $M$ is $\mu$-semistable if and only if $L$ and $N$ are both $\mu$-semistable.
    \end{enumerate}
\end{lemma}
\begin{lemma}
Let $0\neq M\in\mathcal{A}$.
\begin{enumerate}
    \item If $M$ is $\mu$-stable, then $M$ is indecomposable.
    \item If $M$ is simple, then $M$ is $\mu$-stable.
\end{enumerate}
\end{lemma}
\begin{lemma}[{\cite[Lemma 2.3]{Rei2003}}]\label{semistable objects of a fixed slope}
    \begin{enumerate}
        \item For any $a\in\mathbb{R}$, $\mathcal{A}_\mu(a)$ is an abelian subcategory of $\mathcal{A}$. It is of finite length and its simple objects are precisely the $\mu$-stable objects of slope $a$.
        \item Let $a,b\in\mathbb{R}$ with $a>b$. Then for any $M\in\mathcal{A}_\mu(a)$ and $N\in\mathcal{A}_\mu(b)$, we have $\Hom_{\mathcal{A}}(M,N)=0$.
    \end{enumerate}
\end{lemma}
We now introduce the concept of HN filtrations.
\begin{definition}\label{HN filtration}
    For $0\neq M\in\mathcal{A}$, a filtration
    \[0=M_0\subsetneqq M_1\subsetneqq\dots\subsetneqq M_s=M\]
    is called a \emph{Harder--Narasimhan filtration} or an \emph{HN filtration} for short, if $A_i:=M_i/M_{i-1}$ is $\mu$-semistable, $1\leqslant i\leqslant s$, with
    \[\mu(A_1)>\mu(A_2)>\dots>\mu(A_s).\]
\end{definition}
Every nonzero object $M$ in $\mathcal{A}$ admits a unique HN filtration by subobjects of $M$; see \cite[Proposition 2.5]{Rei2003}. The tuple of dimension vectors $(\udv A_1,\dots,\udv A_s)$ is called the \emph{HN type} of $M$.
\subsection{Representation varieties and constructible functions}
Given $\gamma\in\mathbb{N}Q_0$, we define
\[\mathbb{E}_\gamma=\bigoplus_{\alpha\in Q_1}\Hom_k(k^{\gamma_{s(\alpha)}},k^{\gamma_{t(\alpha)}}).\]
One can easily check that a point in $\mathbb{E}_\gamma$ uniquely defines a representation of $Q$ over $k$ with dimension vector $\gamma$, and the isomorphism classes in $\mathcal{A}$ with dimension vector $\gamma$ are in bijection with the orbits of $\mathbb{E}_\gamma$ under the action of
\[G_\gamma=\prod_{i\in Q_0}\GL_{\gamma_i}(k)\]
defined as
\[(g_i)_{i\in Q_0}\cdot(f_\alpha)_{\alpha\in Q_1}=(g_{t(\alpha)}\circ f_\alpha\circ g_{s(\alpha)}^{-1})_{\alpha\in Q_1}.\]
We always identify the orbit space $\mathcal{M}_\gamma=\mathbb{E}_\gamma/G_\gamma$ with the set of isomorphism classes of objects in $\mathcal{A}$ with dimension vector $\gamma$ via this bijection. Thus the set $\Iso(\mathcal{A})$ admits a partition
\[\Iso(\mathcal{A})=\bigsqcup_{\gamma\in\mathbb{N}Q_0}\mathcal{M}_\gamma.\]

Note that $\mathbb{E}_\gamma$ is an affine space over $k$ and $G_\gamma$ has the structure of an algebraic group. We equip $\mathbb{E}_\gamma$ with the Zariski topology. Recall that a subset $A$ of a topological space $X$ is said to be \emph{constructible} if $A$ can be written as a finite union of locally closed subsets in $X$, and a rational-valued function $f:X\rightarrow\mathbb{Q}$ is said to be \emph{constructible} if $f$ takes only finitely many values in $\mathbb{Q}$ and the inverse image of each value is constructible.

For a rational-valued function $f:\mathbb{E}_\gamma\rightarrow\mathbb{Q}$ and $g\in G_\gamma$, we set
\begin{equation}
    \begin{split}
        g\cdot f:\mathbb{E}_\gamma&\rightarrow\mathbb{Q}\\
    M&\mapsto f(g^{-1}\cdot M).
    \end{split}
\end{equation}
It defines a $G_\gamma$-action on the space of rational-valued functions on $\mathbb{E}_\gamma$. One can show that if $f:\mathbb{E}_\gamma\rightarrow\mathbb{Q}$ is constructible, then for any $g\in G_\gamma$, the function $g\cdot f$ is also constructible. We define
\begin{equation}\label{invariant constructible functions}
    \mathcal{H}(\mathcal{A})_\gamma=\{f:\mathbb{E}_\gamma\rightarrow\mathbb{Q}\text{ constructible}|g\cdot f=f,\text{ for any } g\in G_\gamma\}.
\end{equation}
It is a $\mathbb{Q}$-vector space. An element in $\mathcal{H}(\mathcal{A})_\gamma$ is a $G_\gamma$-invariant constructible function on $\mathbb{E}_\gamma$. Note that $G_\gamma$-invariant rational-valued functions on $\mathbb{E}_\gamma$ are in bijection with rational-valued functions on $\mathcal{M}_\gamma$. One can check that if we equip $\mathcal{M}_\gamma$ with the quotient topology induced by the map $\pi_\gamma:\mathbb{E}_\gamma\rightarrow\mathcal{M}_\gamma$, then a rational-valued function on $\mathcal{M}_\gamma$ is constructible if and only if the corresponding $G_\gamma$-invariant rational-valued function on $\mathbb{E}_\gamma$ is constructible. Hence $\mathcal{H}(\mathcal{A})_\gamma$ is the $\mathbb{Q}$-vector space consisting of constructible functions on $\mathcal{M}_\gamma$.

\subsection{Ringel--Hall algebras}
From now on, we work over $k=\mathbb{C}$ and write $\mathcal{A}=\rep_{\mathbb{C}}Q$. Set
\[\mathcal{H}(\mathcal{A})=\bigoplus_{\gamma\in\mathbb{N}Q_0}\mathcal{H}(\mathcal{A})_\gamma,\]
where $\mathcal{H}(\mathcal{A})_\gamma$ is the space of $G_\gamma$-invariant constructible functions on $\mathbb{E}_\gamma$ defined in (\ref{invariant constructible functions}). It is a $\mathbb{Q}$-vector space.

For any $f=(f_\gamma)_{\gamma\in\mathbb{N}Q_0}\in\mathcal{H}(\mathcal{A})$ and $M\in\Iso(\mathcal{A})$, we always write $f(M)=f_{\udv M}(M)$, so we can view $f$ as a function on $\Iso(\mathcal{A})$. The characteristic function supported on a single point $M\in\Iso(\mathcal{A})$ is denoted by $u_M$. It is constructible since $M$ corresponds to a locally closed $G_\gamma$-orbit in $\mathbb{E}_\gamma$.

Conversely, any rational-valued function $f$ on $\Iso(\mathcal{A})$ is determined by its restrictions $f_\gamma=f|_{\mathcal{M}_\gamma}$ to the sets $\mathcal{M}_\gamma$, where $\gamma\in\mathbb{N}Q_0$. We say such an $f$ is \emph{constructible} if $f$ can be written as a finite sum of $f_\gamma\in\mathcal{H}(\mathcal{A})_\gamma,\gamma\in\mathbb{N}Q_0$. Thus $\mathcal{H}(\mathcal{A})$ is the $\mathbb{Q}$-vector space consisting of constructible functions on $\Iso(\mathcal{A})$.

Now we define a multiplication on $\mathcal{H}(\mathcal{A})$ to make it an associative $\mathbb{Q}$-algebra. Given $M\in\mathcal{A}$ and $\beta\in\mathbb{N}Q_0$ such that $\beta\leqslant\udv M$, let $\Gr_\beta(M)$ be the Grassmannian variety of subrepresentations of $M$ with dimension vector $\beta$. It is a complex variety. For any complex variety $X$, we denote by $\chi(X)$ its topological Euler characteristic and by $\mathscr{F}$ the set of constructible subsets of $X$. Then $\mathscr{F}$ is an algebra on $X$, that is, a subset of the power set of $X$ closed under finite unions and complements. The topological Euler characteristic $\chi$ defines a finitely additive measure on $(X,\mathscr{F})$, and hence gives an integration
\[\int_Xh(x)\diff\chi(x)=\int_X h\diff\chi:=\sum_{c\in\mathbb{Q}}c\chi(h^{-1}(c)),\]
where $h$ is constructible on $X$.
\begin{theorem}[{\cite[Theorem 4.2]{BT2012}}]
    The operation
    \begin{equation}\label{Hall multiplication}
        (f*g)(M)=\sum_{0\leqslant\beta\leqslant\udv M}\int_{\Gr_\beta(M)}f(U)g(M/U)\diff\chi(U)
    \end{equation}
    defines an associative multiplication on $\mathcal{H}(\mathcal{A})$ with the identity element $u_0$. The resulting associative $\mathbb{Q}$-algebra $(\mathcal{H}(\mathcal{A}),*,u_0)$ is called the \emph{Ringel--Hall algebra} of $\mathcal{A}$.
\end{theorem}
\subsection{Characteristic functions}
In $\mathcal{H}(\mathcal{A})$, we define some important functions, using the same notation as in \cite{BT2012}.

For $\gamma\in\mathbb{N}Q_0$, we define $\kappa_\gamma:\Iso(\mathcal{A})\rightarrow\mathbb{Q}$ to be the characteristic function supported on $\mathcal{M}_\gamma$. It is obviously constructible, so we have $\kappa_\gamma\in\mathcal{H}(\mathcal{A})$. For fixed $\Theta,\rho$ and $\mu$ as in Subsection 2.2, we set $\mathbb{E}_\gamma^\mu$ to be the $\mu$-semistable locus of $\mathbb{E}_\gamma$ for any $0\neq\gamma\in\mathbb{N}Q_0$. We write $\mathcal{M}^\mu_\gamma=\mathbb{E}^\mu_\gamma/G_\gamma$ for the orbit space. The following lemma guarantees that the characteristic function $\delta^\mu_\gamma:\Iso(\mathcal{A})\rightarrow\mathbb{Q}$ supported on $\mathcal{M}^\mu_\gamma$ is constructible.
\begin{lemma}[{\cite[Lemma 5.3]{BT2012}}]
    The subset $\mathbb{E}^\mu_\gamma$ is $G_\gamma$-invariant and open in $\mathbb{E}_\gamma$.
\end{lemma}

\begin{theorem}[{\cite[Theorem 5.4]{BT2012}}]\label{reciprocity}
For any $0\neq\gamma\in \mathbb{N}Q_0$, we have
    \begin{align}
    \kappa_\gamma&=\sum_{n=1}^\infty\sum_{\begin{subarray}{c}
        \gamma^1+\dots+\gamma^n=\gamma\\
        \gamma^1,\dots,\gamma^n\in\mathbb{N}Q_0-\{0\}\\
        \mu(\gamma^1)>\dots>\mu(\gamma^n)
        \end{subarray}}\delta^\mu_{\gamma^1}*\dots*\delta^\mu_{\gamma^n},\label{HN identity}\\
    \delta^\mu_\gamma&=\sum_{n=1}^\infty\sum_{\begin{subarray}{c}
        \gamma^1+\dots+\gamma^n=\gamma\\
        \gamma^1,\dots,\gamma^n\in\mathbb{N}Q_0-\{0\}\\
        \mu(\gamma^1+\dots+\gamma^i)>\mu(\gamma),1\leqslant i\leqslant n-1
        \end{subarray}}(-1)^{n-1}\kappa_{\gamma^1}*\dots*\kappa_{\gamma^n}.\label{Reineke inversion}
    \end{align}
    (\ref{HN identity}) is called the \emph{HN identity} and (\ref{Reineke inversion}) is called the \emph{Reineke inversion formula}. The sums on the right-hand sides of both identities are finite.
\end{theorem}
Our first goal in this paper is to categorify the Reineke inversion formula (\ref{Reineke inversion}). We will give the explicit construction in Section 3.
\section{Categorification of Reineke inversion}
Let us first explain in what sense we categorify (\ref{Reineke inversion}). Fix $0\neq\gamma\in\mathbb{N}Q_0$. The decategorification map we use is the group homomorphism
\begin{align*}
    \chi_\st:K_0\big(D^b_{G_\gamma}(\mathbb{E}_\gamma)\big)
    &\rightarrow\mathcal{H}(\mathcal{A})_\gamma\\*
    [K]&\longmapsto\bigg(M\longmapsto
    \sum_{i\in\mathbb{Z}}(-1)^i\dim_{\mathbb{Q}}H^i(K_M)\bigg),
\end{align*}
given by taking the Euler characteristic of each stalk. Let $j_{\mu,\gamma}:\mathbb{E}_\gamma^\mu\hookrightarrow\mathbb{E}_\gamma$ be the open embedding. For each $d=(\gamma^1,\dots,\gamma^n)$ occurring in (\ref{Reineke inversion}), we will use varieties of flags to construct an object $K_d$ in $D^b_{G_\gamma}(\mathbb{E}_\gamma)$. We then have
\[\chi_\st\big([j_{\mu,\gamma,!}\mathbb{Q}_{\mathbb{E}_\gamma^\mu}]\big)=\delta^\mu_\gamma,\qquad\chi_\st([K_d])=\kappa_{\gamma^1}*\dots*\kappa_{\gamma^n}.\]
The term of degree $n-1$ of the \emph{Reineke complex} $\mathcal{I}_\mu^\bullet(\gamma)$ is the direct sum of the $K_d$ over all such $n$-tuples $d$. Its differentials are induced by the maps forgetting an intermediate term of a flag. We will show that there is a natural isomorphism in $D^b_{G_\gamma}(\mathbb{E}_\gamma)$
\[\Tot\mathcal{I}_\mu^\bullet(\gamma)\cong j_{\mu,\gamma,!}\mathbb{Q}_{\mathbb{E}_\gamma^\mu}.\]
Applying $\chi_\st$ to the classes of both sides and using the filtration of the total complex by columns, we recover (\ref{Reineke inversion}). Indeed, $K_d$ occurs with shift $[1-n]$ in the associated graded complex, which accounts for the sign $(-1)^{n-1}$.

For a flag $0=U_0\subsetneqq U_1\subsetneqq\dots\subsetneqq U_n=M$ with $\udv M=\gamma$ and $\udv(U_i/U_{i-1})=\gamma^i$, the condition $\mu(\gamma^1+\dots+\gamma^i)>\mu(\gamma)$ in (\ref{Reineke inversion}) is precisely $\mu(U_i)>\mu(M)$ for $1\leqslant i<n$. This leads us to the notion of a destabilizing flag.
\subsection{Destabilizing flags}
Let $\mathcal{A}=\rep_{\mathbb{C}}Q$ for some finite acyclic quiver $Q$. We keep $\Theta,\rho$ and $\mu$ from Subsection 2.2.
\begin{definition}\label{destabilizing subobject}
    Let $0\neq M\in\mathcal{A}$. A nonzero subobject $U$ of $M$ is called \emph{$\mu$-destabilizing} if $\mu(U)>\mu(M)$.
\end{definition}
Given $0\neq M\in\mathcal{A}$, we write $P_\mu(M)$ for the set consisting of $\mu$-destabilizing subobjects of $M$. It has the structure of a projective complex variety:
\[P_\mu(M)=\bigsqcup_{\substack{0<\alpha\leqslant\udv M\\\mu(\alpha)>\mu(M)}}\Gr_\alpha(M).\]

It follows immediately from Definition \ref{destabilizing subobject} and Definition \ref{semistable object} that $0\neq M\in\mathcal{A}$ is $\mu$-semistable if and only if $P_\mu(M)=\varnothing$. Let $0\neq M\in\mathcal{A}$ be $\mu$-unstable. Let $A$ be the first $\mu$-HN factor of $M$. We have $\mu(A)>\mu(M)$ and so $A\in P_\mu(M)$. One can check that
\[P_A=\{V\in P_\mu(M)|A\subseteq V\}\]
is a closed subvariety of $P_\mu(M)$, and $A$ is the least element of $P_A$ under inclusion.
\begin{lemma}\label{least element}
    If $U\in P_\mu(M)$, then $U+A\in P_A$. Moreover, $U+A$ is the least element of $\{V\in P_A|U\subseteq V\}$.
\end{lemma}
\begin{proof}
    Let $\gamma=\udv M$ and set
    \[c_\gamma=\Theta-\mu(\gamma)\rho:\mathbb{Z}Q_0\rightarrow\mathbb{R}.\]
    For $V\in\mathcal{A}$, we write $c_\gamma(V)=c_\gamma(\udv V)$.
    
    Let $U$ be any subobject of $M$. A direct computation shows that $U\in P_\mu(M)$ if and only if $c_\gamma(U)>0$. For the first assertion, it suffices to show that
    \begin{equation}\label{U>0 implies U+A>0}
        c_\gamma(U)>0\implies c_\gamma(U+A)>0.
    \end{equation}

    Let $B\subseteq A$. If $B=0$, then $c_\gamma(B)=0<c_\gamma(A)$. If $B\neq0$, since $A$ is $\mu$-semistable, we have $\mu(B)\leqslant\mu(A)$. Thus,
    \begin{align*}
        c_\gamma(B)&=\Theta(B)-\mu(\gamma)\rho(B)=(\mu(B)-\mu(\gamma))\rho(B)\\
        &\leqslant(\mu(A)-\mu(\gamma))\rho(A)=\Theta(A)-\mu(\gamma)\rho(A)=c_\gamma(A).
    \end{align*}
    In particular, we take $B=U\cap A$, so we have $c_\gamma(U\cap A)\leqslant c_\gamma(A)$. By the dimension formula, we have
    \[\udv(U+A)=\udv U+\udv A-\udv(U\cap A).\]
    Hence by the linearity of $c_\gamma$, we obtain
    \[c_\gamma(U+A)=c_\gamma(U)+c_\gamma(A)-c_\gamma(U\cap A)\geqslant c_\gamma(U).\]
    Therefore (\ref{U>0 implies U+A>0}) holds and the first assertion follows. The second assertion follows from a direct check.
\end{proof}

\begin{definition}
    Let $0\neq M\in\mathcal{A}$. A flag
    \[0=U_0\subsetneqq U_1\subsetneqq\dots\subsetneqq U_{s-1}\subsetneqq U_s=M\]
    is called a \emph{$\mu$-destabilizing flag} of $M$ if $U_j\in P_\mu(M)$ for any $j=1,\dots,s-1$, or equivalently, if
    \[\mu(U_j)>\mu(M),j=1,\dots,s-1.\]
\end{definition}
For a flag $0=U_0\subsetneqq U_1\subsetneqq\dots\subsetneqq U_{s-1}\subsetneqq U_s=M$, put $\gamma^j=\udv(U_j/U_{j-1})$ for $1\leqslant j\leqslant s$. We call the sequence $d=(\gamma^1,\dots,\gamma^s)$ the \emph{dimension vector type} or \emph{type} of the flag. The next lemma follows directly from the definition.
\begin{lemma}
    A flag $0=U_0\subsetneqq U_1\subsetneqq\dots\subsetneqq U_{s-1}\subsetneqq U_s=M$ of type $d=(\gamma^1,\dots,\gamma^s)$ with $\udv M=\gamma>0$ is $\mu$-destabilizing if and only if
    \begin{equation}\label{destabilizing condition}
        \mu(\gamma^1+\dots+\gamma^j)>\mu(\gamma),j=1,\dots,s-1.
    \end{equation}
\end{lemma}
Let $0\neq\gamma\in\mathbb{N}Q_0$. An \emph{ordered factorization} of $\gamma$ is a finite sequence $d=(\gamma^1,\dots,\gamma^s)$, where $\gamma^1,\dots,\gamma^s\in\mathbb{N}Q_0-\{0\}$ and $\gamma^1+\dots+\gamma^s=\gamma$. We call $\ell(d):=s$ the \emph{length} of $d$.

For example, the type of a flag of $0\neq M\in\mathcal{A}$ is an ordered factorization of $\udv M$. Conversely, given an ordered factorization $d$ of $\udv M$, the flags of $M$ with type $d$ form a complex variety, denoted by $\mathcal{F}_d(M)$.

For $0\neq\gamma\in\mathbb{N}Q_0$, we set $\mathscr{D}_\mu(\gamma)$ to be the set of ordered factorizations of $\gamma$ that satisfy (\ref{destabilizing condition}). In particular, the trivial factorization $(\gamma)$ lies in $\mathscr{D}_\mu(\gamma)$. Now we can rewrite (\ref{Reineke inversion}) as
\begin{equation}\label{Reineke inversion, rewritten}
    \delta^\mu_\gamma=\sum_{d\in\mathscr{D}_\mu(\gamma)}(-1)^{\ell(d)-1}\kappa_{\gamma^1}*\dots*\kappa_{\gamma^{\ell(d)}}.
\end{equation}
\subsection{The complex of flags}
Fix $0\neq\gamma\in\mathbb{N}Q_0$. We write $D^b_c(\mathbb{E}_\gamma)$ for the bounded derived category of sheaves on $\mathbb{E}_\gamma$ with constructible cohomology, and write $D^b_{G_\gamma}(\mathbb{E}_\gamma)$ for the bounded $G_\gamma$-equivariant derived category of constructible sheaves on $\mathbb{E}_\gamma$. Set
\[V_\gamma=\bigoplus_{i\in Q_0}\mathbb{C}^{\gamma_i}.\]
For an ordered factorization $d=(\gamma^1,\dots,\gamma^s)$ of $\gamma$, let $\Fl_d(V_\gamma)$ be the set consisting of flags of $V_\gamma$ of type $d$, that is, flags of the form $0=U_0\subsetneqq U_1\subsetneqq\dots\subsetneqq U_{s-1}\subsetneqq U_s=V_\gamma$, such that
\[U_j=\bigoplus_{i\in Q_0}U_{j,i},U_{j,i}\subseteq\mathbb{C}^{\gamma_i},\dim U_{j,i}=\sum_{l=1}^j\gamma^l_i,j=1,\dots,s-1.\]
$\Fl_d(V_\gamma)$ is a projective variety since
\[\Fl_d(V_\gamma)=\prod_{i\in Q_0}\Fl_{(\gamma^1_i,\dots,\gamma^s_i)}(\mathbb{C}^{\gamma_i}).\]
We also define the variety
\[\widetilde{\mathcal{F}}_d=\{(M,U_\bullet)|M\in\mathbb{E}_\gamma,U_\bullet\in\mathcal{F}_d(M)\}.\]
It is a closed subvariety of $\mathbb{E}_\gamma\times\Fl_d(V_\gamma)$. Note that for any $g\in G_\gamma$ and $(M,U_\bullet)\in\widetilde{\mathcal{F}}_d$, we have
\[g\cdot(M,U_\bullet):=(g\cdot M,g\cdot U_\bullet)\in\widetilde{\mathcal{F}}_d.\]
Thus the $G_\gamma$-action on $\mathbb{E}_\gamma\times\Fl_d(V_\gamma)$ preserves $\widetilde{\mathcal{F}}_d$. We have the following two natural projections. They are both $G_\gamma$-equivariant:
\begin{center}
    \begin{tikzcd}
\mathbb{E}_\gamma & \widetilde{\mathcal{F}}_d \arrow[l, "q_d"'] \arrow[r, "p_d"]    & \Fl_d(V_\gamma) \\
M                 & {(M,U_\bullet)} \arrow[l, maps to] \arrow[r, maps to] & U_\bullet.
\end{tikzcd}
\end{center}
Here $p_d$ sends a flag of subrepresentations of $M$ to the underlying flag of $Q_0$-graded subspaces of $V_\gamma$.
\begin{lemma}\label{projections of flag varieties}
    \begin{enumerate}
        \item $q_d$ is proper;
        \item $p_d$ is a vector bundle.
    \end{enumerate}
\end{lemma}
\begin{proof}
    (1) $q_d$ admits a factorization
    \[\widetilde{\mathcal{F}}_d\hookrightarrow\mathbb{E}_\gamma\times\Fl_d(V_\gamma)\twoheadrightarrow\mathbb{E}_\gamma.\]
    The first step is a closed embedding, and the second step is projective since $\Fl_d(V_\gamma)$ is projective, so they are both projective. Thus $q_d$ is projective and hence proper.

    (2) Let $d=(\gamma^1,\dots,\gamma^s)$. For any $U_\bullet\in\Fl_d(V_\gamma)$, we write $U_j=\bigoplus_{i\in Q_0}U_{j,i}$. Given $M=(f_\alpha)_{\alpha\in Q_1}\in\mathbb{E}_\gamma$, we have $(M,U_\bullet)\in\widetilde{\mathcal{F}}_d$ if and only if
    \[f_\alpha(U_{j,s(\alpha)})\subseteq U_{j,t(\alpha)},\alpha\in Q_1,1\leqslant j<s.\]

    On a Zariski open neighborhood $W$ of any point of $\Fl_d(V_\gamma)$, we can choose a basis of each $\mathbb{C}^{\gamma_i}$ adapted to the flag $(U_{j,i})_{0\leqslant j\leqslant s}$ and depending regularly on $U_\bullet\in W$. Indeed, we first choose local bases of the successive quotients of the tautological flag at each vertex and then lift them locally to sections of the corresponding subbundles.

    With respect to these bases, we write $f_\alpha=(f_\alpha^{ab})_{1\leqslant a,b\leqslant s}$, where
    \[f_\alpha^{ab}:\mathbb{C}^{\gamma^b_{s(\alpha)}}\rightarrow\mathbb{C}^{\gamma^a_{t(\alpha)}}.\]
    The above condition is equivalent to $f_\alpha^{ab}=0$ for any $\alpha\in Q_1$ and $a>b$. Thus the remaining blocks give an isomorphism
    \[p_d^{-1}(W)\cong W\times\bigoplus_{\alpha\in Q_1}\bigoplus_{1\leqslant a\leqslant b\leqslant s}\Hom_{\mathbb{C}}\big(\mathbb{C}^{\gamma^b_{s(\alpha)}},\mathbb{C}^{\gamma^a_{t(\alpha)}}\big)\]
    over $W$ which is linear on each fiber. Hence $p_d$ is a vector bundle.
\end{proof}

Let $d=(\gamma^1,\dots,\gamma^s)$ be a nontrivial ordered factorization of $0\neq\gamma\in\mathbb{N}Q_0$. We define
\[\partial_rd=(\gamma^1,\dots,\gamma^{r-1},\gamma^r+\gamma^{r+1},\gamma^{r+2},\dots,\gamma^s),r=1,\dots,s-1.\]
One can easily see that $\partial_rd$ is also an ordered factorization of $\gamma$ with $\ell(\partial_rd)=\ell(d)-1$. Moreover, if $(\gamma)\neq d\in\mathscr{D}_\mu(\gamma)$, then $\partial_rd\in\mathscr{D}_\mu(\gamma)$ for any $r=1,\dots,\ell(d)-1$. We have a map
\begin{align*}
    h_{d,r}:\widetilde{\mathcal{F}}_d&\rightarrow\widetilde{\mathcal{F}}_{\partial_rd}\\
    (M,U_\bullet)&\mapsto(M,(0=U_0\subsetneqq U_1\subsetneqq\dots\subsetneqq U_{r-1}\subsetneqq U_{r+1}\subsetneqq\dots\subsetneqq U_{\ell(d)})).
\end{align*}
It is $G_\gamma$-equivariant since forgetting $U_r$ commutes with the action of $G_\gamma$. Note that $h_{d,r}$ is the restriction of the natural projection
\[\widetilde{\mathcal{F}}_{\partial_r d}\times\prod_{i\in Q_0}\Gr_{\gamma_i^1+\dots+\gamma_i^r}(\mathbb{C}^{\gamma_i})\rightarrow\widetilde{\mathcal{F}}_{\partial_r d}\]
to the closed subvariety defined by the conditions that $U_r$ be a subrepresentation of $M$ and that $U_{r-1}\subseteq U_r\subseteq U_{r+1}$. Thus $h_{d,r}$ is projective, and hence proper, with
\[q_d=q_{\partial_rd}\circ h_{d,r}.\]

Let $d$ be an ordered factorization of $\gamma$. We write $\mathbb{Q}_{\widetilde{\mathcal{F}}_d}$ for the $\mathbb{Q}$-valued constant sheaf on the variety $\widetilde{\mathcal{F}}_d$. We set
\[K_d=q_{d*}\mathbb{Q}_{\widetilde{\mathcal{F}}_d}\in D^b_{G_\gamma}(\mathbb{E}_\gamma).\]
When $d\neq(\gamma)$, let us construct the morphism
\[u_{d,r}:K_{\partial_rd}\rightarrow K_d\]
in $D^b_{G_\gamma}(\mathbb{E}_\gamma)$ induced by the map $h_{d,r}$. We first note that $h_{d,r}^*\mathbb{Q}_{\widetilde{\mathcal{F}}_{\partial_rd}}=\mathbb{Q}_{\widetilde{\mathcal{F}}_d}$. The adjoint pair $(h_{d,r}^*,h_{d,r*})$ gives a morphism
\[\eta_r:\mathbb{Q}_{\widetilde{\mathcal{F}}_{\partial_rd}}\rightarrow h_{d,r*}\mathbb{Q}_{\widetilde{\mathcal{F}}_d},\]
which corresponds to the identity morphism on $h_{d,r}^*\mathbb{Q}_{\widetilde{\mathcal{F}}_{\partial_rd}}=\mathbb{Q}_{\widetilde{\mathcal{F}}_d}$. Thus we can define
\[u_{d,r}=q_{\partial_rd*}(\eta_r):K_{\partial_rd}=q_{\partial_rd*}\mathbb{Q}_{\widetilde{\mathcal{F}}_{\partial_rd}}\rightarrow q_{\partial_rd*}h_{d,r*}\mathbb{Q}_{\widetilde{\mathcal{F}}_d}\cong q_{d*}\mathbb{Q}_{\widetilde{\mathcal{F}}_d}=K_d.\]
For any $M\in\mathbb{E}_\gamma$, we set
\[h_{d,r,M}:=h_{d,r}|_{\mathcal{F}_d(M)}:\mathcal{F}_d(M)\rightarrow\mathcal{F}_{\partial_r d}(M).\]
By proper base change, the map induced by $u_{d,r}$ on the $k$-th cohomology of the stalk at $M$ is the pullback along $h_{d,r,M}$, that is,
\[H^k(u_{d,r,M})=h_{d,r,M}^*:H^k(\mathcal{F}_{\partial_r d}(M),\mathbb{Q})\rightarrow H^k(\mathcal{F}_d(M),\mathbb{Q}),k\in\mathbb{Z}.\]
\begin{definition}\label{Reineke complex}
    The \emph{Reineke complex} $\mathcal{I}_\mu^\bullet(\gamma)=(\mathcal{I}_\mu^p(\gamma),\partial^p)\in C^b(D^b_{G_\gamma}(\mathbb{E}_\gamma))$ of dimension vector $0\neq\gamma\in\mathbb{N}Q_0$ is defined as follows:
    \begin{itemize}
        \item The homogeneous component $\mathcal{I}_\mu^p(\gamma)$ is defined as
        \[\mathcal{I}_\mu^p(\gamma)=\bigoplus_{d\in\mathscr{D}_\mu(\gamma),\ell(d)=p+1}K_d,0\leqslant p\leqslant\dim\gamma-1,\]
        while $\mathcal{I}_\mu^p(\gamma)=0$ for $p\leqslant-1$ or $p\geqslant\dim\gamma$.
        \item The differential $\partial^p$ is defined to be such that
        \[\pr_d\circ\partial^p=\sum_{r=1}^{p+1}(-1)^{r-1}u_{d,r}\circ\pr_{\partial_rd}:\mathcal{I}^p_\mu(\gamma)\rightarrow K_d\]
        for each $d\in\mathscr{D}_\mu(\gamma)$ with $\ell(d)=p+2$.
    \end{itemize}
\end{definition}
A direct calculation shows that $\partial^{p+1}\circ\partial^p=0$ for any $p\in\mathbb{Z}$ and hence $\mathcal{I}_\mu^\bullet(\gamma)$ is indeed a complex.
\subsection{Total Reineke complex}
For each $p\in\mathbb{Z}$, we can choose different representatives of $\mathcal{I}_\mu^p(\gamma)\in D^b_{G_\gamma}(\mathbb{E}_\gamma)$. However, choosing a representative for each term alone does not give a bicomplex, since the equality $\partial^{p+1}\circ\partial^p=0$ must hold at the level of complexes. In this subsection, we will construct such a bicomplex and take its total complex $\Tot\mathcal{I}_\mu^\bullet(\gamma)$. More precisely, we have to choose representatives of the morphisms $u_{d,r}$ as well.

Let $d=(\gamma^1,\dots,\gamma^s)\in\mathscr{D}_\mu(\gamma)$. For $1\leqslant i<j\leqslant s-1$, we have
\[\partial_{j-1}\partial_i d=\partial_i\partial_j d,h_{\partial_i d,j-1}\circ h_{d,i}=h_{\partial_j d,i}\circ h_{d,j}.\]
Indeed, both maps are given by forgetting $U_i$ and $U_j$. We will choose the representatives of the $u_{d,r}$ in such a way that the corresponding equalities hold for morphisms of complexes.

We first recall the Godement resolution and its functoriality. For details, we refer the reader to \cite[Definition 1.4.6 and Lemmas 1.4.7 and 1.4.10]{HM2017}. We work with sheaves of $\mathbb{Q}$-vector spaces on complex varieties with respect to the classical topology.

Let $X$ be a topological space. For a sheaf $\mathscr{F}$ on $X$, we define a sheaf $\mathscr{G}_X(\mathscr{F})$ by
\[\mathscr{G}_X(\mathscr{F})(V)=\prod_{x\in V}\mathscr{F}_x\]
for any open subset $V$ of $X$. The restriction maps are the natural projections. Thus $\mathscr{G}_X(\mathscr{F})$ is flasque. The maps
\begin{align*}
    \mathscr{F}(V)&\rightarrow\mathscr{G}_X(\mathscr{F})(V)=\prod_{x\in V}\mathscr{F}_x\\*
    s&\mapsto(s_x)_{x\in V}
\end{align*}
for all open subsets of $X$ together give a natural monomorphism $\mathscr{F}\rightarrow\mathscr{G}_X(\mathscr{F})$. When $\mathscr{F}=\mathbb{Q}_X$, we denote this monomorphism by $\varepsilon_X$. Set $\mathscr{B}_X^0=\mathbb{Q}_X$. For any $q\geqslant 0$, we define inductively
\[\mathscr{J}_X^q=\mathscr{G}_X(\mathscr{B}_X^q),\mathscr{B}_X^{q+1}=\Coker(\mathscr{B}_X^q\rightarrow\mathscr{J}_X^q).\]
Taking $\delta_X^q$ to be the composition
$\mathscr{J}_X^q\twoheadrightarrow\mathscr{B}_X^{q+1}\hookrightarrow\mathscr{J}_X^{q+1}$, we obtain a flasque resolution
\[0\rightarrow\mathbb{Q}_X\xrightarrow{\varepsilon_X}\mathscr{J}_X^0\xrightarrow{\delta_X^0}\mathscr{J}_X^1\xrightarrow{\delta_X^1}\mathscr{J}_X^2\rightarrow\dots.\]
We call it the \emph{Godement resolution} of $\mathbb{Q}_X$. By abusing of notation, we also write $\varepsilon_X$ for the induced morphism of complexes $\mathbb{Q}_X[0]\rightarrow\mathscr{J}^\bullet_X$.

\begin{lemma}\label{lifting}
    Let $h:X\rightarrow Y$ be a continuous map. There is a natural morphism of complexes
    \[\lambda_h:\mathscr{J}_Y^\bullet\rightarrow{}^\circ h_*\mathscr{J}_X^\bullet\]
    lifting the natural morphism $\mathbb{Q}_Y\rightarrow{}^\circ h_*\mathbb{Q}_X$. Moreover, such a lifting is unique up to homotopy.
\end{lemma}
\begin{proof}
    Let $\beta_h^0:h^*\mathbb{Q}_Y\xrightarrow{\sim}\mathbb{Q}_X$ be the natural isomorphism. Suppose that $\beta_h^q:h^*\mathscr{B}_Y^q\rightarrow\mathscr{B}_X^q$ is defined. For any open subset $V$ of $Y$, we define
    \begin{align*}
        \lambda_h^q(V):\prod_{y\in V}(\mathscr{B}_Y^q)_y
        &\rightarrow\prod_{x\in h^{-1}(V)}(\mathscr{B}_X^q)_x\\*
        (a_y)_{y\in V}&\longmapsto
        \big((\beta_h^q)_x(a_{h(x)})\big)_{x\in h^{-1}(V)}.
    \end{align*}
    In particular, $\lambda_h^0(V)$ sends a function $a:V\rightarrow\mathbb{Q}$ to $a\circ h$. The adjoint morphism $h^*\mathscr{J}_Y^q\rightarrow\mathscr{J}_X^q$ restricts to $\beta_h^q$ on $h^*\mathscr{B}_Y^q$. Since $h^*$ is exact, taking cokernels gives $\beta_h^{q+1}$. By the definition of $\delta_X^q$, we have
    \[{}^\circ h_*(\delta_X^q)\circ\lambda_h^q
        =\lambda_h^{q+1}\circ\delta_Y^q.\]

    It remains to prove the uniqueness up to homotopy. For any $x\in X$, let $i_x:\{x\}\hookrightarrow X$ be the natural inclusion. Since the stalk functor is exact and every $\mathbb{Q}$-vector space is injective, the sheaf
    \[\mathscr{J}_X^q=\prod_{x\in X}{}^\circ i_{x*}(\mathscr{B}_X^q)_x\]
    is injective for any $q\geqslant0$. Thus $\mathscr{J}_X^\bullet$ is an injective resolution of $\mathbb{Q}_X$.

    Since $h^*$ is exact, the natural morphism
    \[h^*\mathbb{Q}_Y[0]\xrightarrow{h^*\varepsilon_Y}h^*\mathscr{J}_Y^\bullet\]
    is a quasi-isomorphism. Any two morphisms of complexes
    \[h^*\mathscr{J}_Y^\bullet\rightarrow\mathscr{J}_X^\bullet\]
    lifting the natural isomorphism $h^*\mathbb{Q}_Y\cong\mathbb{Q}_X$ agree after precomposition with $h^*\varepsilon_Y$. Since $\mathscr{J}_X^\bullet$ is bounded below and consists of injective sheaves, these two morphisms are homotopic by \cite[Remark 13.18.5]{Stacks}. The assertion follows by adjunction.
\end{proof}
For any two continuous maps $X\xrightarrow{h}Y\xrightarrow{g}Z$, we obtain the following equality by induction on $q$, using the construction in the proof of Lemma \ref{lifting}:
\begin{equation}\label{functoriality of Godement resolution}
    \lambda_{g\circ h}={}^\circ g_*(\lambda_h)\circ\lambda_g.
\end{equation}
The same construction gives $\lambda_{\id_X}=\id_{\mathscr{J}_X^\bullet}$.

Now we return to the Reineke complex. For any $d\in\mathscr{D}_\mu(\gamma)$, we set
\[A_d^\bullet={}^\circ q_{d*}\mathscr{J}_{\widetilde{\mathcal{F}}_d}^\bullet.\]
Since a flasque sheaf is acyclic on any open subset, each $\mathscr{J}_{\widetilde{\mathcal{F}}_d}^q$ is $^\circ q_{d*}$-acyclic. Thus $A_d^\bullet$ represents $K_d$ in $D^b_c(\mathbb{E}_\gamma)$, by forgetting the $G_\gamma$-equivariant structure of $K_d$. For $1\leqslant r\leqslant\ell(d)-1$, we obtain a morphism of complexes
\[\overline{u}_{d,r}={}^\circ q_{\partial_r d*}(\lambda_{h_{d,r}}):A_{\partial_r d}^\bullet\rightarrow A_d^\bullet.\]
Indeed, $q_d=q_{\partial_r d}\circ h_{d,r}$. Since $^\circ(h_{d,r})_*$ sends flasque sheaves to flasque sheaves, the two direct images can be computed successively using the above resolution. By construction, after forgetting the $G_\gamma$-equivariant structures, $\lambda_{h_{d,r}}$ represents the adjunction morphism $\eta_r$ in Subsection 3.2. Hence $\overline{u}_{d,r}$ represents $u_{d,r}$, also after forgetting the $G_\gamma$-equivariant structures. In particular, $\widetilde{\mathcal{F}}_{(\gamma)}=\mathbb{E}_\gamma$ and $q_{(\gamma)}=\id_{\mathbb{E}_\gamma}$.

From now on, we take $A_{(\gamma)}^\bullet=\mathbb{Q}_{\mathbb{E}_\gamma}[0]$ and set
\[\widetilde{u}_{d,r}=\begin{cases}
    \overline{u}_{d,1}\circ\varepsilon_{\mathbb{E}_\gamma},&\ell(d)=2,r=1,\\
    \overline{u}_{d,r},&\text{otherwise},
\end{cases}\]
By (\ref{functoriality of Godement resolution}), we have
\begin{equation}\label{compatibility of forgetting flags}
    \widetilde{u}_{d,i}\circ\widetilde{u}_{\partial_i d,j-1}=\widetilde{u}_{d,j}\circ\widetilde{u}_{\partial_j d,i},1\leqslant i<j\leqslant\ell(d)-1.
\end{equation}

Let $p,q\in\mathbb{Z}$. We set
\[C^{p,q}=\bigoplus_{\substack{d\in\mathscr{D}_\mu(\gamma)\\\ell(d)=p+1}}A_d^q,\]
where $A_d^q=0$ for $q<0$. Let $\diff_v^{p,q}:C^{p,q}\rightarrow C^{p,q+1}$ be the direct sum of the differentials of $A_d^\bullet$. We define $\diff_h^{p,q}:C^{p,q}\rightarrow C^{p+1,q}$ by
\[(\diff_h^{p,q}x)_d=\sum_{r=1}^{p+1}(-1)^{r-1}\widetilde{u}_{d,r}^q(x_{\partial_r d}),\ell(d)=p+2,\]
where $x=(x_e)_e$ is a local section of $C^{p,q}$. Thus, after forgetting the $G_\gamma$-equivariant structures, $C^{p,\bullet}$ represents $\mathcal{I}_\mu^p(\gamma)$ and $\diff_h^{p,\bullet}$ represents $\partial^p$.

By (\ref{compatibility of forgetting flags}), the two terms in $\diff_h^{p+1,q}\circ\diff_h^{p,q}$ corresponding to forgetting $U_i$ and $U_j$ in different orders cancel each other. Moreover, each $\widetilde{u}_{d,r}$ is a morphism of complexes. Hence
\[\diff_h^2=\diff_v^2=0,\diff_h\circ\diff_v=\diff_v\circ\diff_h.\]
We can now take the total complex of this bicomplex.

\begin{definition}\label{total Reineke complex}
    The \emph{total Reineke complex} $\Tot\mathcal{I}_\mu^\bullet(\gamma)=(T^n,\diff^n)$ is defined as follows.
    \begin{enumerate}
        \item For any $n\in\mathbb{Z}$, the component of degree $n$ is
        \begin{equation}\label{component of total Reineke complex}
            T^n=\bigoplus_{p+q=n}C^{p,q}
            =\bigoplus_{d\in\mathscr{D}_\mu(\gamma)}
            A_d^{n-\ell(d)+1}.
        \end{equation}
        \item The differential $\diff^n:T^n\rightarrow T^{n+1}$ is given by
        \[\diff^n|_{C^{p,q}}=\diff_h^{p,q}+(-1)^p\diff_v^{p,q},p+q=n.\]
    \end{enumerate}
\end{definition}
In particular, $T^0=\mathbb{Q}_{\mathbb{E}_\gamma}$ and $T^n=0$ for $n<0$. For a local section $x=(x_d)_d$ of $T^n$ and $d=(\gamma^1,\dots,\gamma^s)\in\mathscr{D}_\mu(\gamma)$, we have
\[(\diff^n x)_d=(-1)^{s-1}\diff_{A_d}^{n-s+1}(x_d)+\sum_{r=1}^{s-1}(-1)^{r-1}\widetilde{u}_{d,r}^{n-s+2}(x_{\partial_r d}).\]
A direct calculation shows that $\diff^{n+1}\circ\diff^n=0$ for any $n\in\mathbb{Z}$.

Set $m=\dim\gamma=\sum_{i\in Q_0}\gamma_i$. For $0\leqslant a\leqslant m$, we set
\[F^aT^n=\bigoplus_{\substack{p+q=n\\p\geqslant a}}C^{p,q}.\]
This gives a filtration $0=F^mT^\bullet\subseteq\dots\subseteq F^0T^\bullet=T^\bullet$ by subcomplexes. The quotient $F^aT^\bullet/F^{a+1}T^\bullet$ consists of the $a$-th column with differential $(-1)^a\diff_v$. Hence
\begin{equation}\label{filtration of total Reineke complex}
    F^aT^\bullet/F^{a+1}T^\bullet=C^{a,\bullet}[-a]\cong\mathcal{I}_\mu^a(\gamma)[-a],\qquad 0\leqslant a<m,
\end{equation}
where the last isomorphism is taken in $D^b_c(\mathbb{E}_\gamma)$. In particular, $T^\bullet$ has bounded constructible cohomology.

Before we state the following proposition, let us explain the compatibility conditions on the acyclic resolutions.

For each $d\in\mathscr{D}_\mu(\gamma)$, let
\[e_d:\mathbb{Q}_{\widetilde{\mathcal{F}}_d}[0]\rightarrow\mathscr{L}_d^\bullet\]
be a $^\circ q_{d*}$-acyclic resolution. For any $1\leqslant r\leqslant\ell(d)-1$, let
\[b_{d,r}:h_{d,r}^*\mathscr{L}_{\partial_r d}^\bullet\rightarrow\mathscr{L}_d^\bullet\]
be a morphism of complexes. We require that
\[b_{d,r}\circ h_{d,r}^*(e_{\partial_r d})=e_d\]
and
\[b_{d,i}\circ h_{d,i}^*(b_{\partial_i d,j-1})=b_{d,j}\circ h_{d,j}^*(b_{\partial_j d,i})\]
for any $1\leqslant i<j\leqslant\ell(d)-1$. Here both equalities hold as morphisms of complexes under the natural identifications of the inverse images.

Now consider the simplicial spaces associated with the $G_\gamma$-actions on $\widetilde{\mathcal{F}}_d$ and $\mathbb{E}_\gamma$. In this case, we take $e_d$ and $b_{d,r}$ as above in the category of complexes of simplicial sheaves. In each simplicial degree $k$, we require
\[(e_d)_k:\mathbb{Q}_{G_\gamma^k\times\widetilde{\mathcal{F}}_d}[0]\rightarrow(\mathscr{L}_d^\bullet)_k\]
to be a $^\circ(\id_{G_\gamma^k}\times q_d)_*$-acyclic resolution and the morphisms
\[(b_{d,r})_k:(\id_{G_\gamma^k}\times h_{d,r})^*(\mathscr{L}_{\partial_r d}^\bullet)_k\rightarrow(\mathscr{L}_d^\bullet)_k\]
to satisfy the above compatibility conditions.

\begin{proposition}\label{equivariant total Reineke complex}
    The total Reineke complex $\Tot\mathcal{I}_\mu^\bullet(\gamma)$ defines an object in $D^b_{G_\gamma}(\mathbb{E}_\gamma)$. Its isomorphism class is independent of the choice of a system of acyclic resolutions satisfying the above compatibility conditions.
\end{proposition}
\begin{proof}
    Let us first compare the total complexes on $\mathbb{E}_\gamma$, that is, in simplicial degree zero.

    For a sheaf $\mathscr{F}$ on $X$, denote by $\mathscr{J}_X^\bullet(\mathscr{F})$ the Godement resolution obtained by taking $\mathscr{B}_X^0=\mathscr{F}$ above. For a complex $\mathscr{F}^\bullet$ of sheaves on $X$ bounded below, we apply the above construction termwise and take the total complex $\Tot\mathscr{J}_X^\bullet(\mathscr{F}^\bullet)$, as in \cite[Definition 1.4.8]{HM2017}. By \cite[Lemma 1.4.7 and Corollary 1.4.9]{HM2017}, we have natural quasi-isomorphisms
    \[\mathscr{J}_{\widetilde{\mathcal{F}}_d}^\bullet\rightarrow\Tot\mathscr{J}_{\widetilde{\mathcal{F}}_d}^\bullet(\mathscr{L}_d^\bullet)\leftarrow\mathscr{L}_d^\bullet.\]
    The first map is induced by $e_d$ and the second one is given by resolving each term of $\mathscr{L}_d^\bullet$. For the middle complexes, the map associated to $h_{d,r}$ is the composition of the natural morphism in \cite[Lemma 1.4.10]{HM2017} with the morphism induced by $b_{d,r}$. By naturality, both maps in the above diagram commute with the maps induced by forgetting subobjects. As in (\ref{functoriality of Godement resolution}), the natural morphisms in \cite[Lemma 1.4.10]{HM2017} are compatible with composition. By naturality and the above compatibility conditions on the $b_{d,r}$, the morphisms induced on the direct images of the middle complexes also satisfy (\ref{compatibility of forgetting flags}).

    All three complexes are bounded below and consist of $^\circ q_{d*}$-acyclic sheaves. Thus both maps remain quasi-isomorphisms after applying $^\circ q_{d*}$. For $d=(\gamma)$, we replace all three complexes by $\mathbb{Q}_{\mathbb{E}_\gamma}[0]$ and both maps by the identity. For $\ell(d)=2$, we precompose the maps from the zeroth column with the corresponding augmentations, in particular $e_{(\gamma)}$ for $\mathscr{L}_{(\gamma)}^\bullet$. Since both comparison maps preserve the augmentations, they still commute with the first horizontal differential. The induced maps on the successive quotients in (\ref{filtration of total Reineke complex}) are quasi-isomorphisms. Since the filtration is finite, so are the maps on the total complexes.

    To carry out the above construction in $D^b_{G_\gamma}(\mathbb{E}_\gamma)$, we use the simplicial description of the equivariant derived category in \cite[Part I, Appendix B]{BL1994}. In simplicial degree $k$, we apply the same construction to
    \[\id_{G_\gamma^k}\times q_d:G_\gamma^k\times\widetilde{\mathcal{F}}_d\rightarrow G_\gamma^k\times\mathbb{E}_\gamma\]
    and the maps $\id_{G_\gamma^k}\times h_{d,r}$. By (\ref{functoriality of Godement resolution}), the face and degeneracy maps induce compatible morphisms of complexes. The squares formed by these maps and the projections $\id_{G_\gamma^k}\times q_d$ are Cartesian. Since $q_d$ is proper, the proper base change theorem implies that the induced morphisms on each column are quasi-isomorphisms after pullback. By the finite filtration (\ref{filtration of total Reineke complex}), the same holds for the total complexes. Thus the cohomology sheaves are Cartesian. In each simplicial degree, they are pullbacks of those in simplicial degree zero and hence are constructible and vanish outside the same finite range. Thus $\Tot\mathcal{I}_\mu^\bullet(\gamma)$ defines an object in $D^b_{G_\gamma}(\mathbb{E}_\gamma)$.

    Finally, we show that the two comparison maps are compatible with the face and degeneracy maps. For $d=(\gamma)$, both comparison maps are identities after the replacement of the zeroth column. We may therefore assume that $\ell(d)\geqslant2$. For any face or degeneracy map
    \[h:X=G_\gamma^l\times\widetilde{\mathcal{F}}_d\rightarrow Y=G_\gamma^k\times\widetilde{\mathcal{F}}_d,\]
    the naturality of the morphism in \cite[Lemma 1.4.10]{HM2017} gives the following commutative diagram
    \begin{center}
        \begin{tikzcd}[column sep=large,row sep=large]
        \mathscr{J}_Y^\bullet\arrow[r]\arrow[d,"\lambda_h"']&\Tot\mathscr{J}_Y^\bullet((\mathscr{L}_d^\bullet)_k)\arrow[d]&(\mathscr{L}_d^\bullet)_k\arrow[l]\arrow[d]\\
        {}^\circ h_*\mathscr{J}_X^\bullet\arrow[r]&{}^\circ h_*\Tot\mathscr{J}_X^\bullet((\mathscr{L}_d^\bullet)_l)&{}^\circ h_*((\mathscr{L}_d^\bullet)_l)\arrow[l]
        \end{tikzcd}
    \end{center}
    where the middle vertical map is induced by the same structure morphism via \cite[Lemma 1.4.10]{HM2017} and the right vertical map is adjoint to the structure morphism
    \[h^*(\mathscr{L}_d^\bullet)_k\rightarrow(\mathscr{L}_d^\bullet)_l.\]
    Thus the two comparison maps on the total complexes commute with the face and degeneracy maps. Since they are quasi-isomorphisms in each simplicial degree, the assertion follows.
\end{proof}
We end this subsection by providing another description of the columns $C^{p,\bullet}$. For $p\geqslant 1$, define the variety
\[Y_{p-1}=\{(M;U_1,\dots,U_p)|M\in\mathbb{E}_\gamma,U_1\subseteq\dots\subseteq U_p,U_i\in P_\mu(M)\}.\]
By forgetting or repeating a subobject, we obtain a simplicial variety $Y_\bullet$ augmented over $\mathbb{E}_\gamma$. We apply the ordinary direct image functors termwise to the Godement resolutions along the projections $Y_{p-1}\rightarrow\mathbb{E}_\gamma$ and normalize in the flag direction. As above, we put $\mathbb{Q}_{\mathbb{E}_\gamma}[0]$ in degree $0$ and the term corresponding to $Y_{p-1}$ in degree $p$. For the normalization of cosimplicial objects and sheaves on simplicial spaces, see \cite[\S2.1 and \S2.2]{DH2024}.

For $1\leqslant i<p$, we have $U_i=U_{i+1}$ if and only if $\udv U_i=\udv U_{i+1}$. Thus the degeneracy map repeating $U_i$ identifies $Y_{p-2}$ with an open and closed subvariety of $Y_{p-1}$. The induced map on direct images is the projection onto the corresponding direct summand. Taking the common kernel of these projections leaves precisely the summands corresponding to strict flags. Since
\[\{(M;U_1,\dots,U_p)\in Y_{p-1}\mid U_1\subsetneqq\dots\subsetneqq U_p\}=\bigsqcup_{\substack{d\in\mathscr{D}_\mu(\gamma)\\\ell(d)=p+1}}\widetilde{\mathcal{F}}_d,\]
we obtain $C^{p,\bullet}$ in degree $p$. The alternating sum of the maps induced by forgetting $U_1,\dots,U_p$ is exactly $\diff_h^{p-1,\bullet}$. For $p=1$, we precompose the map induced by $Y_0\rightarrow\mathbb{E}_\gamma$ with $\varepsilon_{\mathbb{E}_\gamma}$, as in the definition of $\widetilde{u}_{d,1}$.
\subsection{The augmentation map}
Let $0\neq\gamma\in\mathbb{N}Q_0$ and $M\in\mathbb{E}_\gamma$. We keep the notation of Subsection 3.3 and write $P=P_\mu(M)$ for simplicity. In this subsection, we study the stalk of the total Reineke complex at $M$. For this purpose, we first define the augmentation map associated to $P$.

Let $S$ be a closed subvariety of $P$, with the partial order given by inclusion. For any $p\geqslant 0$, we set
\begin{align*}
    N_pS&=\{(U_1,\dots,U_{p+1})\in S^{p+1}\mid U_1\subseteq\dots\subseteq U_{p+1}\},\\*
    N_p^\circ S&=\{(U_1,\dots,U_{p+1})\in S^{p+1}\mid U_1\subsetneqq\dots\subsetneqq U_{p+1}\}.
\end{align*}
In particular, $N_0^\circ S=N_0S=S$. The variety $N_pP$ is the fiber of $Y_p\rightarrow\mathbb{E}_\gamma$ at $M$. As in Subsection 3.3, $N_p^\circ S$ is both open and closed in $N_pS$. In particular, it is projective. Since each strict inclusion increases the dimension by at least one, $N_p^\circ S=\varnothing$ for $p\geqslant\dim\gamma-1$.

For a continuous map $h:X\rightarrow Y$, we denote by
\[h^*=\Gamma(Y,\lambda_h):\Gamma(Y,\mathscr{J}_Y^\bullet)\rightarrow\Gamma(X,\mathscr{J}_X^\bullet)\]
the morphism of complexes induced by $h$. For $p,q\geqslant 0$, we define the $\mathbb{Q}$-vector space
\[B^{p,q}(S)=\Gamma(N_p^\circ S,\mathscr{J}_{N_p^\circ S}^q).\]
Let $h_r:N_{p+1}^\circ S\rightarrow N_p^\circ S$ be the map given by forgetting $U_r$, $1\leqslant r\leqslant p+2$. We define the two differentials on $B^{p,q}(S)$ by
\begin{align*}
    \diff_h^{p,q}=\sum_{r=1}^{p+2}(-1)^{r-1}(h_r^*)^q:B^{p,q}(S)&\rightarrow B^{p+1,q}(S),\\*
    \diff_v^{p,q}=\Gamma(N_p^\circ S,\delta_{N_p^\circ S}^q):B^{p,q}(S)&\rightarrow B^{p,q+1}(S).
\end{align*}
By (\ref{functoriality of Godement resolution}), we obtain a bicomplex of $\mathbb{Q}$-vector spaces. We denote its total complex by $C^\bullet(S)$, that is,
\[C^n(S)=\bigoplus_{p+q=n}B^{p,q}(S),\diff^{p+q}|_{B^{p,q}(S)}=\diff_h^{p,q}+(-1)^p\diff_v^{p,q}.\]

Since $C^0(S)=\Gamma(S,\mathscr{J}_S^0)=\prod_{U\in S}\mathbb{Q}$, we have a natural map
\begin{align*}
    \iota_S^0:\mathbb{Q}&\rightarrow C^0(S)\\*
    a&\mapsto(a)_{U\in S}.
\end{align*}
It is the composition
\[\mathbb{Q}\rightarrow\Gamma(S,\mathbb{Q}_S)\xrightarrow{\Gamma(S,\varepsilon_S)}\Gamma(S,\mathscr{J}_S^0),\]
where the first map sends $a$ to the constant section with value $a$. Thus $\diff_v^{0,0}\circ\iota_S^0=0$. On the other hand, for any $(U_1,U_2)\in N_1^\circ S$, we have
\[(\diff_h^{0,0}\iota_S^0(a))(U_1,U_2)=\iota_S^0(a)(U_2)-\iota_S^0(a)(U_1)=0.\]
Hence $\diff^0\circ\iota_S^0=0$.

\begin{definition}\label{augmentation map}
    The morphism of complexes $\iota_S^\bullet:\mathbb{Q}[0]\rightarrow C^\bullet(S)$ given by $\iota_S^0$ as above and $\iota_S^n=0$ for $n\neq 0$ is called the \emph{augmentation map} of $S$. For $S=P_\mu(M)$, we write
    \[\varepsilon_M^\bullet=\iota_{P_\mu(M)}^\bullet:\mathbb{Q}[0]\rightarrow C^\bullet(P_\mu(M)).\]
\end{definition}

Let us explain how $\varepsilon_M^\bullet$ arises from the differential $\diff^0:T^0\rightarrow T^1$ in Definition \ref{total Reineke complex}. For any open subset $V$ of $\mathbb{E}_\gamma$, we have
\begin{align*}
    \diff^0(V):\mathbb{Q}_{\mathbb{E}_\gamma}(V)&\rightarrow\bigoplus_{\substack{d\in\mathscr{D}_\mu(\gamma)\\\ell(d)=2}}\prod_{(L;U)\in q_d^{-1}(V)}\mathbb{Q}\\*
    f&\longmapsto\big((f(L))_{(L;U)\in q_d^{-1}(V)}\big)_d.
\end{align*}
Indeed, for $\ell(d)=2$, we have $h_{d,1}=q_d$ and the corresponding component of $\diff^0$ is $\lambda_{q_d}^0\circ\varepsilon_{\mathbb{E}_\gamma}$. If $M\in V$, restricting the functions on the right-hand side to the fibers at $M$ gives
\[(f(M))_{U\in P}=\varepsilon_M^0(f(M)).\]

\begin{lemma}\label{stalk of total Reineke complex}
    For any $M\in\mathbb{E}_\gamma$, we have
    \[\left(\Tot\mathcal{I}_\mu^\bullet(\gamma)\right)_M\cong\cone(\varepsilon_M^\bullet)[-1]\]
    in the derived category of $\mathbb{Q}$-vector spaces.
\end{lemma}
\begin{proof}
    For any nontrivial $d\in\mathscr{D}_\mu(\gamma)$, the inclusion of the fiber $\mathcal{F}_d(M)\hookrightarrow\widetilde{\mathcal{F}}_d$ induces a morphism of complexes
    \[(A_d^\bullet)_M\rightarrow\Gamma(\mathcal{F}_d(M),\mathscr{J}_{\mathcal{F}_d(M)}^\bullet).\]
    More precisely, a germ represented by a section over $q_d^{-1}(V)$, where $V$ is an open neighborhood of $M$, is sent to its pullback along $\mathcal{F}_d(M)\hookrightarrow q_d^{-1}(V)$. By compatibility with the augmentations, this map of Godement complexes represents the base change morphism at $M$. Since $q_d$ is proper, this morphism is a quasi-isomorphism by the proper base change theorem. For $d=(\gamma)$, we take the identity on $\mathbb{Q}[0]$. By (\ref{functoriality of Godement resolution}), the above morphisms commute with the maps induced by forgetting subobjects. Since there are only finitely many columns, they induce a quasi-isomorphism on the total complexes.

    A point in $N_p^\circ P$ gives a flag
    \[0\subsetneqq U_1\subsetneqq\dots\subsetneqq U_{p+1}\subsetneqq M.\]
    Hence
    \[N_p^\circ P=\bigsqcup_{\substack{d\in\mathscr{D}_\mu(\gamma)\\\ell(d)=p+2}}\mathcal{F}_d(M).\]
    In particular, for any $n\in\mathbb{Z}$, we have
    \[C^n(P)=\bigoplus_{\substack{d\in\mathscr{D}_\mu(\gamma)\\2\leqslant\ell(d)\leqslant n+2}}\Gamma(\mathcal{F}_d(M),\mathscr{J}_{\mathcal{F}_d(M)}^{n-\ell(d)+2}).\]
    Comparing this with (\ref{component of total Reineke complex}), we see that the total complex obtained by taking the above fibers has $n$-th component
    \[(\mathbb{Q}[0])^n\oplus C^{n-1}(P).\]
    Its first differential is $\varepsilon_M^0$. Since $B^{p,q}(P)$ occurs in column $p+1$ of complex obtained on the fibers, the differential on this summand is $\diff_h+(-1)^{p+1}\diff_v$. Multiplying each $B^{p,q}(P)$ by $(-1)^p$ and keeping the identity on $\mathbb{Q}[0]$, we obtain the differential
    \[(a,x)\longmapsto(0,\varepsilon_M^n(a)-\diff_{C(P)}^{n-1}(x)).\]
    With the convention $\diff_{\cone(f)}(b,a)=(\diff b+f(a),-\diff a)$, the map $(a,x)\mapsto(-x,a)$ identifies this complex with $\cone(\varepsilon_M^\bullet)[-1]$.
\end{proof}
We now study the augmentation map for a $\mu$-unstable object $M$. We first consider the case where $S$ has a least or a greatest element. See also \cite[Lemma 3.2.4]{DH2024}.
\begin{lemma}\label{augmentation with a least or greatest element}
    If $S$ has a least element or a greatest element, then $\iota_S^\bullet$ is a quasi-isomorphism.
\end{lemma}
\begin{proof}
    Suppose that $S$ has a least element $W$. Set $N_{-1}S=\{\pt\}$. For $p\geqslant 0$, we define
    \begin{align*}
        s_p:N_{p-1}S&\rightarrow N_pS\\*
        (U_1,\dots,U_p)&\mapsto(W,U_1,\dots,U_p),
    \end{align*}
    where $s_0$ sends the point to $W$. Here we use weakly increasing sequences since $U_1$ may be equal to $W$.

    As in Subsection 3.3, we extend sections on $N_p^\circ S$ by zero to $N_pS$. In this way, we identify $B^{p,q}(S)$ with the sections of $\mathscr{J}_{N_pS}^q$ which vanish on the degenerate chains. Under this identification, $\diff_h^{p,q}$ is the restriction of the alternating sum of the pullbacks for weakly increasing chains. Since $s_p$ sends a degenerate chain to a degenerate chain, $s_p^*$ induces a map
    \[H^{p,q}:B^{p,q}(S)\rightarrow B^{p-1,q}(S),\]
    where $B^{-1,\bullet}(S)=\Gamma(N_{-1}S,\mathscr{J}_{N_{-1}S}^\bullet)=\mathbb{Q}[0]$. We take $\diff_h^{-1,0}=\iota_S^0$ and $\diff_h^{-1,q}=0$ for $q>0$.

    Forgetting the first term of $(W,U_1,\dots,U_p)$ gives back the original chain. Forgetting its $(i+1)$-th term amounts to forgetting $U_i$ first and then inserting $W$. Thus, for each fixed $q$, we have
    \[H^{p+1,q}\circ\diff_h^{p,q}+\diff_h^{p-1,q}\circ H^{p,q}=\id_{B^{p,q}(S)},\qquad p\geqslant 0.\]
    Moreover, $H^{0,0}\circ\iota_S^0=\id_{\mathbb{Q}}$. Hence each augmented row is exact. Since the augmented bicomplex has only finitely many nonzero columns, taking horizontal cohomology first shows that its total complex is acyclic. By the convention in the proof of Lemma \ref{stalk of total Reineke complex}, this total complex is precisely $\cone(\iota_S^\bullet)$. Thus $\iota_S^\bullet$ is a quasi-isomorphism. The case when $S$ has a greatest element is similar and we omit the proof.
\end{proof}
\begin{proposition}\label{augmentation for an unstable object}
    Let $M\in\mathbb{E}_\gamma$ be $\mu$-unstable. Then the augmentation map
    \[\varepsilon_M^\bullet:\mathbb{Q}[0]\rightarrow C^\bullet(P_\mu(M))\]
    is a quasi-isomorphism.
\end{proposition}
\begin{proof}
    Let $A$ be the first nonzero term in the HN filtration of $M$. Recall from Subsection 3.1 that
    \[P_A=\{V\in P\mid A\subseteq V\}.\]
    Since $A$ is the least element of $P_A$, $\iota_{P_A}^\bullet$ is a quasi-isomorphism by Lemma \ref{augmentation with a least or greatest element}. For any $U\in P$, it follows from (\ref{U>0 implies U+A>0}) that $U+A\in P_A$. However, the dimension of $U\cap A$ may vary with $U$, so the correspondence $U\mapsto U+A$ need not give a morphism of varieties. To compare $C^\bullet(P)$ and $C^\bullet(P_A)$, we consider pairs of flags.

    For $p,q\geqslant 0$, we set
    \[Z_{p,q}=\{(U_\bullet,V_\bullet)\in N_p^\circ P\times N_q^\circ P_A| U_{p+1}\subseteq V_1\}.\]
    Note that we allow $U_{p+1}=V_1$. Since $Z_{p,q}$ is a closed subvariety of $N_p^\circ P\times N_q^\circ P_A$, both projections
    \[N_p^\circ P\xleftarrow{\pi_{p,q}}Z_{p,q}\xrightarrow{\pi'_{p,q}}N_q^\circ P_A\]
    are proper.

    Put $D^{p,q,r}=\Gamma(Z_{p,q},\mathscr{J}_{Z_{p,q}}^r)$ when $p,q,r\geqslant0$ and $D^{p,q,r}=0$ otherwise. Let $\diff_1$ and $\diff_2$ be the alternating sums of the pullbacks induced by forgetting a term in $U_\bullet$ and $V_\bullet$, respectively. Let $\diff_3$ be the differential induced by the Godement resolution. Thus $(D^{p,q,r},\diff^p_1,\diff^q_2,\diff^r_3)_{p,q,r\in\mathbb{Z}}$ is a triple complex of $\mathbb{Q}$-vector spaces. We denote by $D^\bullet$ the total complex with differential
    \[\diff|_{D^{p,q,r}}=\diff_1+(-1)^p\diff_2+(-1)^{p+q}\diff_3.\]
    The projections induce two morphisms of complexes
    \[C^\bullet(P)\xrightarrow{\alpha}D^\bullet\xleftarrow{\beta}C^\bullet(P_A),\]
    where the restrictions of $\alpha$ and $\beta$ are given by
    \begin{align*}
        (\pi_{p,0}^*)^r:B^{p,r}(P)&\rightarrow D^{p,0,r},\\
        (\pi'^*_{0,q})^r:B^{q,r}(P_A)&\rightarrow D^{0,q,r},
    \end{align*}
    respectively. For example, $\diff_2\circ\pi_{p,0}^*=0$ since forgetting either $V_1$ or $V_2$ and then projecting to $U_\bullet$ gives the same map.

    We first show that $\alpha$ is a quasi-isomorphism. Fix $p\geqslant 0$ and consider the morphism of complexes of sheaves on $N_p^\circ P$ given by $\lambda_{\pi_{p,0}}$ in degree $q=0$,
    \begin{equation}\label{augmentation for the first projection}
        \mathscr{J}_{N_p^\circ P}^\bullet\rightarrow\Tot_{q,r}\big({}^\circ\pi_{p,q*}\mathscr{J}_{Z_{p,q}}^r\big).
    \end{equation}
    For any $U_\bullet\in N_p^\circ P$, set
    \[S_{U_\bullet}=\{V\in P_A\mid U_{p+1}\subseteq V\}.\]
    Then $\pi_{p,q}^{-1}(U_\bullet)=N_q^\circ S_{U_\bullet}$. As in the proof of Lemma \ref{stalk of total Reineke complex}, the restriction maps to the fibers are quasi-isomorphisms for each $q$ by proper base change. By (\ref{functoriality of Godement resolution}), these maps commute with the maps induced by forgetting the $V_i$. Since there are only finitely many nonzero columns, they induce the right vertical quasi-isomorphism in the following commutative diagram
    \begin{center}
        \begin{tikzcd}[column sep=large,row sep=large]
        (\mathscr{J}_{N_p^\circ P}^\bullet)_{U_\bullet}\arrow[r]& \left(\Tot_{q,r}\big({}^\circ\pi_{p,q*}\mathscr{J}_{Z_{p,q}}^r\big)\right)_{U_\bullet}\arrow[d,"\sim"]\\
        \mathbb{Q}[0]\arrow[u,"{(\varepsilon_{N_p^\circ P})_{U_\bullet}}"]\arrow[r,"\iota_{S_{U_\bullet}}^\bullet"']& C^\bullet(S_{U_\bullet}).
        \end{tikzcd}
    \end{center}
    Here the upper horizontal map is the stalk of (\ref{augmentation for the first projection}) at $U_\bullet$. Indeed, both compositions from $\mathbb{Q}[0]$ to $C^\bullet(S_{U_\bullet})$ send $a\in\mathbb{Q}$ to $(a)_{V\in S_{U_\bullet}}$.

    Since $U_{p+1}+A$ is the least element of $S_{U_\bullet}$, the lower horizontal map is a quasi-isomorphism by Lemma \ref{augmentation with a least or greatest element}. Since both vertical maps are quasi-isomorphisms, so is the upper horizontal map.

    Thus (\ref{augmentation for the first projection}) is a quasi-isomorphism. Both sides are bounded below complexes of flasque sheaves. Taking global sections, we obtain a quasi-isomorphism
    \[B^{p,\bullet}(P)\rightarrow\Tot_{q,r}D^{p,q,r}.\]
    Since $N_p^\circ P=\varnothing$ for $p\geqslant\dim\gamma-1$, the filtrations of $C^\bullet(P)$ and $D^\bullet$ by $p$ are finite. Since $\alpha$ induces a quasi-isomorphism on each successive quotient, it is itself a quasi-isomorphism.

    Similarly, for any fixed $V_\bullet\in N_q^\circ P_A$, set
    \[S'_{V_\bullet}=\{U\in P\mid U\subseteq V_1\}.\]
    Then $(\pi'_{p,q})^{-1}(V_\bullet)=N_p^\circ S'_{V_\bullet}$ and $V_1$ is the greatest element of $S'_{V_\bullet}$. Interchanging the two flag directions and applying the same argument, we see that $\beta$ is a quasi-isomorphism. The two orders of totalization are identified by multiplication by $(-1)^{pq}$ on $D^{p,q,r}$.

    Finally, both $\alpha\circ\varepsilon_M^\bullet$ and $\beta\circ\iota_{P_A}^\bullet$ send $a\in\mathbb{Q}$ to the constant function with value $a$ on $Z_{0,0}$. Hence
    \[\alpha\circ\varepsilon_M^\bullet=\beta\circ\iota_{P_A}^\bullet.\]
    Since $\alpha$, $\beta$ and $\iota_{P_A}^\bullet$ are quasi-isomorphisms, so is $\varepsilon_M^\bullet$.
\end{proof}
As a direct consequence, we obtain the following corollary.
\begin{corollary}\label{stalk at a semistable or unstable object}
    For any $M\in\mathbb{E}_\gamma$, we have
    \[\big(\Tot\mathcal{I}_\mu^\bullet(\gamma)\big)_M\cong\begin{cases}
            \mathbb{Q}[0],&\text{if $M$ is $\mu$-semistable},\\
            0,&\text{if $M$ is $\mu$-unstable}.\end{cases}\]
\end{corollary}
\begin{proof}
    If $M$ is $\mu$-semistable, then $P_\mu(M)=\varnothing$ and hence $C^\bullet(P_\mu(M))=0$. If $M$ is $\mu$-unstable, then $\varepsilon_M^\bullet$ is a quasi-isomorphism by Proposition \ref{augmentation for an unstable object}. Both assertions follow from Lemma \ref{stalk of total Reineke complex}.
\end{proof}
\subsection{A categorical proof of Reineke inversion}
For $0\neq\gamma\in\mathbb{N}Q_0$, let $j_{\mu,\gamma}:\mathbb{E}_\gamma^\mu\hookrightarrow\mathbb{E}_\gamma$ be the open embedding. The following theorem categorifies (\ref{Reineke inversion, rewritten}).
\begin{theorem}\label{categorification of Reineke inversion}
    Let $Q$ be a finite acyclic quiver and $\mu$ a slope function. For any $0\neq\gamma\in\mathbb{N}Q_0$, we have a natural isomorphism
    \[\Tot\mathcal{I}_\mu^\bullet(\gamma)\cong j_{\mu,\gamma,!}\mathbb{Q}_{\mathbb{E}_\gamma^\mu}\]
    in $D^b_{G_\gamma}(\mathbb{E}_\gamma)$.
\end{theorem}
\begin{proof}
    Write $j=j_{\mu,\gamma}$ and $T^\bullet=\Tot\mathcal{I}_\mu^\bullet(\gamma)$ for simplicity. For any $d\in\mathscr{D}_\mu(\gamma)$ with $\ell(d)\geqslant 2$, we have $q_d^{-1}(\mathbb{E}_\gamma^\mu)=\varnothing$. Indeed, if $(M,U_\bullet)\in\widetilde{\mathcal{F}}_d$, then $\mu(U_1)>\mu(M)$. Thus, for any $k\geqslant 0$, we have
    \[(\id_{G_\gamma^k}\times q_d)^{-1}(G_\gamma^k\times\mathbb{E}_\gamma^\mu)=\varnothing.\]
    Hence in simplicial degree $k$, the restriction of the total complex to $G_\gamma^k\times\mathbb{E}_\gamma^\mu$ consists only of the zeroth column $\mathbb{Q}_{G_\gamma^k\times\mathbb{E}_\gamma^\mu}[0]$. Since these identifications are compatible with the face and degeneracy maps, we have
    \[j^*T^\bullet\cong\mathbb{Q}_{\mathbb{E}_\gamma^\mu}[0]\]
    in $D^b_{G_\gamma}(\mathbb{E}_\gamma^\mu)$.

    Consider the natural morphism
    \[j_!\mathbb{Q}_{\mathbb{E}_\gamma^\mu}\xrightarrow{\sim}j_!j^*T^\bullet\rightarrow T^\bullet\]
    given by the adjoint pair $(j_!,j^*)$. Its restriction to $\mathbb{E}_\gamma^\mu$ is the identity. If $M$ is $\mu$-unstable, then $(j_!\mathbb{Q}_{\mathbb{E}_\gamma^\mu})_M=0$ since $j_!$ is the extension by zero, and $(T^\bullet)_M\cong 0$ by Corollary \ref{stalk at a semistable or unstable object}. Hence the above morphism induces an isomorphism on each stalk. Since the forgetful functor from $D^b_{G_\gamma}(\mathbb{E}_\gamma)$ to $D^b_c(\mathbb{E}_\gamma)$ reflects isomorphisms, the assertion follows.
\end{proof}
\begin{corollary}\label{Euler characteristics of destabilizing flags}
    For any $0\neq\gamma\in\mathbb{N}Q_0$ and $M\in\mathbb{E}_\gamma$, we have
    \[\sum_{d\in\mathscr{D}_\mu(\gamma)}(-1)^{\ell(d)-1}\chi(\mathcal{F}_d(M))=\begin{cases}
            1,&\text{if $M$ is $\mu$-semistable},\\
            0,&\text{if $M$ is $\mu$-unstable}.\end{cases}\]
\end{corollary}
\begin{proof}
    For $K\in D^b_{G_\gamma}(\mathbb{E}_\gamma)$, we write
    \[\chi(K_M)=\sum_{k\in\mathbb{Z}}(-1)^k\dim_{\mathbb{Q}}H^k(K_M).\]
    Since $q_d$ is proper for any $d\in\mathscr{D}_\mu(\gamma)$, the proper base change theorem gives
    \[H^k((K_d)_M)\cong H^k(\mathcal{F}_d(M),\mathbb{Q}),\qquad k\in\mathbb{Z}.\]
    Hence $\chi((K_d)_M)=\chi(\mathcal{F}_d(M))$. By Theorem \ref{categorification of Reineke inversion} and the additivity of the Euler characteristic with respect to the finite filtration in (\ref{filtration of total Reineke complex}), we obtain
    \begin{align*}
        \delta^\mu_\gamma(M)
        &=\chi\big((\Tot\mathcal{I}_\mu^\bullet(\gamma))_M\big)\\*
        &=\sum_{p=0}^{\dim\gamma-1}(-1)^p\chi\big((\mathcal{I}_\mu^p(\gamma))_M\big)\\*
        &=\sum_{d\in\mathscr{D}_\mu(\gamma)}(-1)^{\ell(d)-1}\chi(\mathcal{F}_d(M)).\qedhere
    \end{align*}
\end{proof}
For any $M\in\mathbb{E}_\gamma$ and any ordered factorization $d=(\gamma^1,\dots,\gamma^s)$ of $\gamma$, it follows from \cite[\S4.2]{BT2012} that
\begin{align*}
    (\kappa_{\gamma^1}*\dots*\kappa_{\gamma^s})(M)&=\int_{0=U_0\subsetneqq\dots\subsetneqq U_s=M}\prod_{j=1}^s\kappa_{\gamma^j}(U_j/U_{j-1})\diff\chi(U_\bullet)\\
    &=\chi(\mathcal{F}_d(M)),
\end{align*}
where the last equality follows from the fact that the integrand is precisely the characteristic function of $\mathcal{F}_d(M)$.

Substituting this equality into Corollary \ref{Euler characteristics of destabilizing flags}, we obtain (\ref{Reineke inversion, rewritten}) immediately. Thus we have obtained a categorical proof of Reineke inversion.
\section{Canonical bases and the KLR algebra}
In this section, we first express the alternating sum of the terms of the shifted Reineke complex in Lusztig's canonical basis. We then show that for any $0\neq\gamma\in\mathbb{N}Q_0$ and any slope function $\mu$, the associated chain complex of graded projective modules gives a graded projective resolution over the KLR algebra.
\subsection{Lusztig category and the canonical basis}
We first recall some basic notions and properties in the theory of Lusztig's canonical bases. For details, we refer the reader to \cite{Lus1991} and \cite{Sch2009}.

Let $\mathbf{i}=(i_1,\dots,i_m)$ be a \emph{word} on $Q_0$, that is, a finite sequence with elements in $Q_0$. We define its \emph{weight} to be
\[\wt\mathbf{i}=\sum_{r=1}^m e_{i_r}\in\mathbb{N}Q_0.\]
Fix $0\neq\gamma\in\mathbb{N}Q_0$. A word $\mathbf{i}=(i_1,\dots,i_m)$ on $Q_0$ with weight $\gamma$ gives an ordered factorization
\[d_{\mathbf{i}}=(e_{i_1},\dots,e_{i_m}).\]
\begin{definition}
    Let $0\neq\gamma\in\mathbb{N}Q_0$ and $\mathbf{i}=(i_1,\dots,i_m)$ be a word on $Q_0$ with weight $\gamma$. We define the \emph{Lusztig complex} associated to $\mathbf{i}$ to be
    \[\mathcal{L}_{\mathbf{i}}=K_{d_{\mathbf{i}}}[\dim\widetilde{\mathcal{F}}_{d_{\mathbf{i}}}]\in D^b_{G_\gamma}(\mathbb{E}_\gamma).\]
    We also define the \emph{normalized Lusztig complex} of weight $\gamma$ to be
    \[\mathcal{L}_\gamma=\bigoplus_{\wt\mathbf{i}=\gamma}\mathcal{L}_{\mathbf{i}}\in D^b_{G_\gamma}(\mathbb{E}_\gamma).\]
\end{definition}
We define the following subcategory of $D^b_{G_\gamma}(\mathbb{E}_\gamma)$:
\[\mathcal{Q}_\gamma=\add\{\mathcal{L}_\gamma[a]|a\in\mathbb{Z}\}.\]
We call it the \emph{Lusztig category} of weight $\gamma$. The following result is a consequence of the equivariant decomposition theorem \cite[Theorem 5.3]{BL1994}. See also \cite[\S 2.2]{Lus1991} and \cite[\S 1.4]{Sch2009}.
\begin{lemma}[Decomposition Theorem]\label{decomposition theorem}
    Let $0\neq\gamma\in\mathbb{N}Q_0$ and $\mathbf{i}$ be a word on $Q_0$ with weight $\gamma$. We have
    \[\mathcal{L}_{\mathbf{i}}\cong\bigoplus_{b\in\mathcal{B}_\gamma,a\in\mathbb{Z}}\IC_b[a]^{\oplus n_{b,a}(\mathbf{i})},\]
    where
    \begin{itemize}
        \item $\mathcal{B}_\gamma$ is the set of isomorphism classes of simple $G_\gamma$-equivariant perverse sheaves $P$ on $\mathbb{E}_\gamma$ such that $P[a]$ is a direct summand of $\mathcal{L}_\gamma$ for some $a\in\mathbb{Z}$;
        \item $\IC_b$ is a representative of $b\in\mathcal{B}_\gamma$;
        \item There are only finitely many nonzero multiplicities $n_{b,a}(\mathbf{i})\in\mathbb{N}$.
    \end{itemize}
    As a consequence, the Lusztig category $\mathcal{Q}_\gamma$ can be characterized as
    \[\mathcal{Q}_\gamma=\add\{\IC_b[a]|b\in\mathcal{B}_\gamma,a\in\mathbb{Z}\}.\]
\end{lemma}
Let $K_0^\oplus(\mathcal{Q}_\gamma)$ be the \emph{split Grothendieck group} of $\mathcal{Q}_\gamma$, that is, the $\mathbb{Z}[v,v^{-1}]$-module generated by isomorphism classes of objects in $\mathcal{Q}_\gamma$ with relations
\[[X]+[Y]=[X\oplus Y],v[X]=[X[1]],X,Y\in\mathcal{Q}_\gamma.\]
By Lemma \ref{decomposition theorem}, we obtain
\[K_0^{\oplus}(\mathcal{Q}_\gamma)=\mathbb{Z}[v,v^{-1}]\{[\IC_b]|b\in\mathcal{B}_\gamma\}.\]
Let $U^-$ be the negative part of the quantum group $U$ associated to $Q$. If we grade $U^-$ by $\mathbb{N}Q_0$ by setting $\deg F_i=e_i$ for any $i\in Q_0$, then Lusztig's theorem \cite{Lus1991} gives
\[K_0^\oplus(\mathcal{Q}_\gamma)\cong({}_{\mathbb{Z}[v,v^{-1}]}U^-)_\gamma.\]
Under this isomorphism, the classes $[\IC_b],b\in\mathcal{B}_\gamma$, form the \emph{canonical basis} of the $\gamma$-component of the integral form of $U^-$.

We now express the results of Section 3 in terms of the canonical basis. For this purpose, we first show that $K_d$ belongs to $\mathcal{Q}_\gamma$.
\begin{proposition}\label{Kd in Lusztig category}
    Let $d=(\gamma^1,\dots,\gamma^s)$ be an ordered factorization of $0\neq\gamma\in\mathbb{N}Q_0$. There exists a word $\mathbf{i}=\mathbf{i}^1\cdots\mathbf{i}^s$ such that $\wt\mathbf{i}^r=\gamma^r,1\leqslant r\leqslant s$, and $K_d$ is a direct summand of $K_{d_{\mathbf{i}}}$. In particular, $K_d\in\mathcal{Q}_\gamma$.
\end{proposition}
\begin{proof}
    Since $Q$ is acyclic, we may fix a total order on $Q_0$, and we write $Q_0=\{1,\dots,l\}$, such that $t(\alpha)<s(\alpha)$ for any $\alpha\in Q_1$. For $1\leqslant r\leqslant s$, we pick
    \[\mathbf{i}^r=(1,\dots,1,\dots,l,\dots,l),\]
    where $m$ occurs $\gamma^r_m$ times, $1\leqslant m\leqslant l$. One can easily check that $\wt\mathbf{i}^r=\gamma^r$. Now let us show that $K_d$ is a direct summand of $K_{d_{\mathbf{i}}}$ for $\mathbf{i}=\mathbf{i}^1\cdots\mathbf{i}^s$.

    Set $n_0=0$ and $n_r=\sum_{j=1}^r\dim\gamma^j$ for $1\leqslant r\leqslant s$. Consider the map
    \begin{align*}
        h:\widetilde{\mathcal{F}}_{d_{\mathbf{i}}}&\rightarrow\widetilde{\mathcal{F}}_d\\
        (M,W_\bullet)&\longmapsto(M,(W_{n_r})_{0\leqslant r\leqslant s}).
    \end{align*}
    It is $G_\gamma$-equivariant and we have
    \[q_{d_{\mathbf{i}}}=q_d\circ h.\]

    For each $1\leqslant r\leqslant s$, a refinement of $U_{r-1}\subseteq U_r$ amounts to a flag of type $d_{\mathbf{i}^r}$ in $U_r/U_{r-1}$. By the choice of $\mathbf{i}^r$, whenever the subspace at the source of an arrow is nonzero, the subspace at its target is already the whole space. Thus any such graded flag is a flag of subrepresentations. In particular,
    \[h^{-1}(M,U_\bullet)\cong\prod_{r=1}^s\prod_{i\in Q_0}\Fl(U_{r,i}/U_{r-1,i}),\]
    where $\Fl(V)$ denotes the variety of complete flags of $V$. Applying the same construction to the tautological subquotient bundles on $\widetilde{\mathcal{F}}_d$, we see that $h$ is a composition of $G_\gamma$-equivariant projective bundles. By the projective bundle formula, $\mathbb{Q}_{\widetilde{\mathcal{F}}_d}$ is a direct summand of $h_*\mathbb{Q}_{\widetilde{\mathcal{F}}_{d_{\mathbf{i}}}}$. Applying $q_{d*}$, we obtain the assertion since $K_{d_{\mathbf{i}}}$ is a shift of $\mathcal{L}_{\mathbf{i}}$.
\end{proof}
Now let us consider the trivial factorization $(\gamma)$ of $0\neq\gamma\in\mathbb{N}Q_0$. Write
\[D_\gamma=\dim\mathbb{E}_\gamma=\sum_{\alpha\in Q_1}\gamma_{s(\alpha)}\gamma_{t(\alpha)}.\]
We set
\[C_\gamma=K_{(\gamma)}[D_\gamma]=\mathbb{Q}_{\mathbb{E}_\gamma}[D_\gamma]=\IC(\mathbb{E}_\gamma,\mathbb{Q})\in\mathcal{Q}_\gamma.\]
$C_\gamma$ is a simple perverse sheaf, and hence corresponds to a canonical basis element. It will be useful in the following subsections.
\subsection{The class of the extension by zero}
Let $0\neq\gamma\in\mathbb{N}Q_0$. We fix the linear forms $\Theta$ and $\rho$ and hence the slope function $\mu$. We set
\[\mathcal{S}_{\mu,\gamma}=j_{\mu,\gamma,!}\mathbb{Q}_{\mathbb{E}_\gamma^\mu}[D_\gamma]\in D^b_{G_\gamma}(\mathbb{E}_\gamma).\]
For any $p\in\mathbb{Z}$, we define
\[\mathcal{K}^p_\mu(\gamma)=\mathcal{I}^p_\mu(\gamma)[D_\gamma]\in D^b_{G_\gamma}
(\mathbb{E}_\gamma),\]
and thus we obtain the \emph{shifted Reineke complex} $\mathcal{K}^\bullet_\mu(\gamma)\in C^b(D^b_{G_\gamma}(\mathbb{E}_\gamma))$. By Theorem \ref{categorification of Reineke inversion}, we have the isomorphism in $D^b_{G_\gamma}(\mathbb{E}_\gamma)$:
\[\mathcal{S}_{\mu,\gamma}\cong\Tot\mathcal{K}^\bullet_\mu(\gamma):=\Tot\mathcal{I}^\bullet_\mu(\gamma)[D_\gamma].\]
By Proposition \ref{Kd in Lusztig category}, $\mathcal{K}^p_\mu(\gamma)\in\mathcal{Q}_\gamma$. By Lemma \ref{decomposition theorem}, we can write
\[\mathcal{K}^p_\mu(\gamma)\cong\bigoplus_{b\in\mathcal{B}_\gamma,a\in\mathbb{Z}}\IC_b[a]^{\oplus m^p_{b,a}},\]
where only finitely many $m^p_{b,a}$ are nonzero. Thus in $K_0^\oplus(\mathcal{Q}_\gamma)$ we have
\begin{equation}\label{alternative sum}
    \sum_{p=0}^{\dim\gamma-1}(-1)^p[\mathcal{K}^p_\mu(\gamma)]=\sum_{b\in\mathcal{B}_\gamma}\left(\sum_{p=0}^{\dim\gamma-1}\sum_{a\in\mathbb{Z}}(-1)^pm^p_{b,a}v^a\right)[\IC_b].
\end{equation}
The natural map $K_0^\oplus(\mathcal{Q}_\gamma)\rightarrow K_0(D^b_{G_\gamma}(\mathbb{E}_\gamma))$ sends $[X]$ to $\udv X$ and multiplication by $v$ to multiplication by $-1$.
\begin{proposition}
    \[\udv\mathcal{S}_{\mu,\gamma}=\sum_{\substack{b\in\mathcal{B}_\gamma\\0\leqslant p\leqslant\dim\gamma-1\\
    a\in\mathbb{Z}}}(-1)^{p+a}m^p_{b,a}\udv\IC_b.\]
\end{proposition}
\begin{proof}
    The column filtration in (\ref{filtration of total Reineke complex}) is preserved by the face and degeneracy maps in the proof of Proposition \ref{equivariant total Reineke complex}. Shifting by $D_\gamma$, we obtain a finite filtration of $\mathcal{S}_{\mu,\gamma}$ with successive quotients $\mathcal{K}^p_\mu(\gamma)[-p]$ in the equivariant derived category. Hence
    \[\udv\mathcal{S}_{\mu,\gamma}=\sum_{p=0}^{\dim\gamma-1}(-1)^p\udv\mathcal{K}^p_\mu(\gamma).\]
    The assertion follows by applying the above map to (\ref{alternative sum}).
\end{proof}
\subsection{Complexes of graded projective left modules over the KLR algebra}
For any $X,Y\in D^b_{G_\gamma}(\mathbb{E}_\gamma)$, we define their $n$-th extension group to be
\[\Ext^n_{G_\gamma}(X,Y)=\Hom_{D^b_{G_\gamma}(\mathbb{E}_\gamma)}(X,Y[n]),n\in\mathbb{Z}.\]
It is a $\mathbb{Q}$-vector space. We also have a graded vector space
\[\Ext^\bullet_{G_\gamma}(X,Y)=\bigoplus_{n\in\mathbb{Z}}\Ext^n_{G_\gamma}(X,Y).\]
The graded vector space $\Ext^\bullet_{G_\gamma}(X,X)$ admits a multiplicative structure defined by the composition of morphisms. It makes $\Ext^\bullet_{G_\gamma}(X,X)$ a $\mathbb{Q}$-algebra, with identity element $1=\id_X$. For any $Y\in D^b_{G_\gamma}(\mathbb{E}_\gamma)$, $\Ext^\bullet_{G_\gamma}(Y,X)$ is a graded left $\Ext^\bullet_{G_\gamma}(X,X)$-module. The structure of a module is also defined by the composition of morphisms.
\begin{definition}
    Let $0\neq\gamma\in\mathbb{N}Q_0$. Let $\mathcal{L}_\gamma$ be the normalized Lusztig complex of weight $\gamma$. We define the \emph{Khovanov--Lauda--Rouquier algebra}, or \emph{KLR algebra} for short, over $\mathbb{Q}$ associated to $\gamma$ to be
    \[R(\gamma)=\Ext^\bullet_{G_\gamma}(\mathcal{L}_\gamma,\mathcal{L}_\gamma).\]
\end{definition}
Let $\mathbf{i}$ be a word on $Q_0$ with $\wt\mathbf{i}=\gamma$. We set
\[e(\mathbf{i})=(\mathcal{L}_\gamma\xrightarrow{\pi_{\mathbf{i}}}\mathcal{L}_{\mathbf{i}}\xrightarrow{\iota_{\mathbf{i}}}\mathcal{L}_\gamma)\in\Ext^0_{G_\gamma}(\mathcal{L}_\gamma,\mathcal{L}_\gamma),\]
where $\iota_{\mathbf{i}}$ is the canonical embedding and $\pi_{\mathbf{i}}$ is the canonical projection. The following lemma is easy to check.
\begin{lemma}\label{complete set of idempotents}
    The set
    \[\{e(\mathbf{i})|\wt\mathbf{i}=\gamma\}\]
    is a complete set of pairwise orthogonal idempotents in $R(\gamma)$, that is,
    \[e(\mathbf{i})e(\mathbf{j})=\delta_{\mathbf{ij}}e(\mathbf{i}),\sum_{\wt\mathbf{i}=\gamma}e(\mathbf{i})=1=\id_{\mathcal{L}_\gamma}.\]
\end{lemma}
For $X\in D^b_{G_\gamma}(\mathbb{E}_\gamma)$, we consider the left $R(\gamma)$-module
\[Y_\gamma(X)=\Ext^\bullet_{G_\gamma}(X,\mathcal{L}_\gamma).\]
Let $u:X\rightarrow Y$ be a morphism in $D^b_{G_\gamma}(\mathbb{E}_\gamma)$. We have a homogeneous homomorphism of graded left $R(\gamma)$-modules of degree $0$:
\begin{align*}
    Y_\gamma(u):Y_\gamma(Y)&\rightarrow Y_\gamma(X)\\
    f&\mapsto f\circ u.
\end{align*}
Thus we have defined a contravariant functor
\[Y_\gamma:D^b_{G_\gamma}(\mathbb{E}_\gamma)^\op\rightarrow R(\gamma)-\grmod=:\mathcal{A}_\gamma.\]
\begin{proposition}[{\cite[Theorem 2.21]{Mak2014}}]\label{contravariant equivalance}
    The restriction of the above functor to $\mathcal{Q}_\gamma$
    \[Y_\gamma:\mathcal{Q}_\gamma^\op\rightarrow R(\gamma)-\grproj=:\mathcal{P}_\gamma\]
    is a contravariant equivalence between $\mathcal{Q}_\gamma$ and $\mathcal{P}_\gamma$.
    Moreover, for $X\in D^b_{G_\gamma}(\mathbb{E}_\gamma)$ and $Y\in\mathcal{Q}_\gamma$, the map
    \[\Hom_{D^b_{G_\gamma}(\mathbb{E}_\gamma)}(X,Y)\longrightarrow\Hom_{\mathcal{A}_\gamma}(Y_\gamma(Y),Y_\gamma(X)),\qquad u\longmapsto Y_\gamma(u)\]
    is an isomorphism.
\end{proposition}
\begin{proof}
    Let $X\in D^b_{G_\gamma}(\mathbb{E}_\gamma)$ and let $\mathbf{i},\mathbf{j}$ be two words on $Q_0$ of weight $\gamma$. Since $\pi_{\mathbf{i}}\circ\iota_{\mathbf{i}}=\id_{\mathcal{L}_{\mathbf{i}}}$ and $\iota_{\mathbf{i}}\circ\pi_{\mathbf{i}}=e(\mathbf{i})$, we have the following isomorphisms for any $n\in\mathbb{Z}$.
    \begin{align*}
        (e(\mathbf{i})Y_\gamma(X))^n&\xrightarrow{\sim}\Ext^n_{G_\gamma}(X,\mathcal{L}_{\mathbf{i}}),&Y_\gamma(\mathcal{L}_{\mathbf{i}})^n&\xrightarrow{\sim}(R(\gamma)e(\mathbf{i}))^n,\\
        f&\mapsto\pi_{\mathbf{i}}[n]\circ f,&f&\mapsto f\circ\pi_{\mathbf{i}}.
    \end{align*}
    The inverse maps are given by $g\mapsto\iota_{\mathbf{i}}[n]\circ g$ and $g\mapsto g\circ\iota_{\mathbf{i}}$, respectively. The second isomorphism is compatible with the left action of $R(\gamma)$. Thus we have
    \begin{align*}
        e(\mathbf{i})Y_\gamma(X)&\cong\Ext^\bullet_{G_\gamma}(X,\mathcal{L}_{\mathbf{i}}),\\
        Y_\gamma(\mathcal{L}_{\mathbf{i}})&\cong R(\gamma)e(\mathbf{i}),\\
        e(\mathbf{j})R(\gamma)e(\mathbf{i})&\cong e(\mathbf{j})Y_\gamma(\mathcal{L}_{\mathbf{i}})\cong\Ext^\bullet_{G_\gamma}(\mathcal{L}_{\mathbf{i}},\mathcal{L}_{\mathbf{j}}).
    \end{align*}

    For any $a,n\in\mathbb{Z}$, we have
    \begin{align*}
        Y_\gamma(\mathcal{L}_\gamma[a])^n&\xrightarrow{\sim}R(\gamma)^{n-a},\\*
        f&\mapsto f[-a].
    \end{align*}

    Since $\mathcal{Q}_\gamma=\add\{\mathcal{L}_\gamma[a]\mid a\in\mathbb{Z}\}$, $Y_\gamma$ takes $\mathcal{Q}_\gamma$ to $\mathcal{P}_\gamma$. When $Y=\mathcal{L}_\gamma[a]$, the inverse of the map in the second assertion is given by
    \[\varphi\longmapsto\varphi(\id_{\mathcal{L}_\gamma[a]})\in Y_\gamma(X)^a.\]
    The general case follows by taking finite direct sums and direct summands in $Y$. In particular, $Y_\gamma$ is fully faithful on $\mathcal{Q}_\gamma$.

    Finally, let $P\in \mathcal{P}_\gamma$. Pick
    \[X=\bigoplus_{j=1}^t\mathcal{L}_\gamma[a_j]\]
    such that $P$ is a direct summand of $Y_\gamma(X)$. Let $\varphi\in\End_{\mathcal{P}_\gamma}(Y_\gamma(X))$ be the corresponding idempotent. By the full faithfulness of $Y_\gamma$, there exists $u\in\End_{\mathcal{Q}_\gamma}(X)$ such that
    \[Y_\gamma(u)=\varphi,Y_\gamma(u^2)=\varphi^2=\varphi=Y_\gamma(u).\]
    Hence $u^2=u$.

    By Lemma \ref{decomposition theorem}, $X$ is a finite direct sum of shifts of simple perverse sheaves. Since the endomorphism ring of each such summand is a division ring, the full subcategory consisting of finite direct sums of such objects is Krull--Schmidt. Hence $u$ splits by \cite[Corollary~4.4]{Kra2015}. Thus we may write
    \[X=X_1\oplus X_2,\qquad u=\id_{X_1}\oplus 0.\]
    Hence $X_1\in\mathcal{Q}_\gamma$ and
    \[P\cong\im\varphi=\im Y_\gamma(u)\cong Y_\gamma(X_1).\]
    This completes the proof.
\end{proof}
For $b\in\mathcal{B}_\gamma$, we call $P_b=Y_\gamma(\IC_b)\in\mathcal{P}_\gamma$ the \emph{canonical projective module} corresponding to $b$. Since $\IC_b$ is simple, the algebra $\End_{D^b_{G_\gamma}(\mathbb{E}_\gamma)}(\IC_b)$ admits no nontrivial idempotent, and hence $P_b$ is indecomposable. Proposition \ref{contravariant equivalance} gives
\begin{corollary}\label{complete set of indecomposable projective}
    The set of isomorphism classes of finitely generated indecomposable graded projective left $R(\gamma)$-modules is
    \[\{P_b\linp{a}|b\in\mathcal{B}_\gamma,a\in\mathbb{Z}\}.\]
\end{corollary}
\begin{proof}
    Let $b\in\mathcal{B}_\gamma$. We have
    \begin{align*}
        Y_\gamma(\IC_b[a])^n&=\Hom_{\mathcal{Q}_\gamma}(\IC_b[a],\mathcal{L}_\gamma[n])\\
        &\cong\Hom_{\mathcal{Q}_\gamma}(\IC_b,\mathcal{L}_\gamma[n-a])\\
        &=P_b^{n-a}=(P_b\linp{a})^n.
    \end{align*}
    The above isomorphism is given by $f\mapsto f[-a]$ and is compatible with the left action of $R(\gamma)$. Thus $Y_\gamma(\IC_b[a])\cong P_b\linp{a}$. Since $P_b$ is indecomposable, so is $P_b\linp{a}$.

    Conversely, let $P\in\mathcal{P}_\gamma$ be indecomposable. By Proposition \ref{contravariant equivalance}, we can pick an indecomposable object $X\in\mathcal{Q}_\gamma$ such that $P\cong Y_\gamma(X)$. By Lemma \ref{decomposition theorem} and the Krull--Schmidt property of $\mathcal{Q}_\gamma$, we have $X\cong\IC_b[a]$ for some $b\in\mathcal{B}_\gamma$ and $a\in\mathbb{Z}$. Hence
    \[P\cong Y_\gamma(X)\cong Y_\gamma(\IC_b[a])\cong P_b\linp{a}.\]
    Moreover,
    \[P_b\linp{a}\cong P_{b'}\linp{a'}\iff\IC_b[a]\cong\IC_{b'}[a']\iff b=b'\text{ and }a=a',\]
    where the last equivalence follows by taking perverse cohomology.
\end{proof}
Now let us fix the linear forms $\Theta$ and $\rho$, and hence the slope function $\mu$. For $p\in\mathbb{Z}$, we set $P^\mu_p(\gamma)=Y_\gamma(\mathcal{K}^p_\mu(\gamma))$. By Proposition \ref{contravariant equivalance} and the proof of Corollary \ref{complete set of indecomposable projective}, we have
\[P^\mu_p(\gamma)\cong\bigoplus_{b\in\mathcal{B}_\gamma,a\in\mathbb{Z}}\big(P_b\linp{a}\big)^{\oplus m^p_{b,a}}\in\mathcal{P}_\gamma.\]
In particular, we have
\[P^\mu_0(\gamma)=Y_\gamma(\mathcal{K}^0_\mu(\gamma))=Y_\gamma(C_\gamma).\]
It is independent of the choice of the slope function $\mu$. We also set
\[M_\mu(\gamma)=Y_\gamma(\mathcal{S}_{\mu,\gamma})\in \mathcal{A}_\gamma.\]
For $p\in\mathbb{Z}$, we define
\[\partial_p:P^\mu_p(\gamma)\rightarrow P^\mu_{p-1}(\gamma)\]
as follows. Recall the differential $\partial^{p-1}:\mathcal{I}^{p-1}_\mu(\gamma)\rightarrow\mathcal{I}^p_\mu(\gamma)$ in the Reineke complex $\mathcal{I}^\bullet_\mu(\gamma)$ defined in Definition \ref{Reineke complex}. Its shift $\partial^{p-1}[D_\gamma]:\mathcal{K}^{p-1}_\mu(\gamma)\rightarrow\mathcal{K}^p_\mu(\gamma)$ is the differential of the shifted Reineke complex $\mathcal{K}^\bullet_\mu(\gamma)$. We pick
\[\partial_p=Y_\gamma(\partial^{p-1}[D_\gamma]).\]
Thus
\[\partial_p\circ\partial_{p+1}=Y_\gamma(\partial^{p-1}[D_\gamma])\circ Y_\gamma(\partial^p[D_\gamma])=Y_\gamma((\partial^p\circ\partial^{p-1})[D_\gamma])=0.\]
So $P^\mu_\bullet(\gamma)=(P^\mu_p(\gamma),\partial_p)$ is a chain complex in $\mathcal{P}_\gamma$.

The following lemma follows from the construction in Section 3.
\begin{lemma}\label{differential expression}
    Let $0\leqslant p\leqslant\dim\gamma-1$ and $f=(f_d)_{d\in\mathscr{D}_\mu(\gamma),\ell(d)=p+1}\in P^\mu_p(\gamma)$. For any $d'\in\mathscr{D}_\mu(\gamma)$ with $\ell(d')=p$, we have
    \[(\partial_pf)_{d'}=\sum_{\substack{d\in\mathscr{D}_\mu(\gamma),\ell(d)=p+1\\
    1\leqslant r\leqslant p,\partial_rd=d'}}(-1)^{r-1}f_d\circ u_{d,r}[D_\gamma].\]
\end{lemma}
Let $\eta:\mathcal{S}_{\mu,\gamma}=j_{\mu,\gamma,!}j_{\mu,\gamma}^*C_\gamma\rightarrow C_\gamma$ be the counit. Since $j_{\mu,\gamma}^*\mathcal{K}^1_\mu(\gamma)=0$ by proper base change, $\partial^0[D_\gamma]\circ\eta=0$ by adjunction. Thus $Y_\gamma(\eta)\circ\partial_1=0$. In Theorem \ref{general projective resolution}, we will show that the complex augmented by $Y_\gamma(\eta)$ is a graded projective resolution of $M_\mu(\gamma)$.
\subsection{An affine paving and purity}
Fix an ordered factorization $d$ of $\gamma$ and a word $\mathbf{i}$ of weight $\gamma$. We set
\[b_{\mathbf{i}}=\dim\widetilde{\mathcal{F}}_{d_{\mathbf{i}}},\qquad Z_{d,\mathbf{i}}=\widetilde{\mathcal{F}}_d\times_{\mathbb{E}_\gamma}\widetilde{\mathcal{F}}_{d_{\mathbf{i}}}.\]
We will realize the word components of the terms of $P^\mu_\bullet(\gamma)$ by the Borel--Moore homology of the above varieties. To prove exactness, we will only need purity for the cohomology with compact support of their finite-dimensional approximations.

For $N\geqslant\max_{i\in Q_0}\gamma_i$, we set
\[U_N=\prod_{i\in Q_0}\{u_i\in\Hom_{\mathbb{C}}(\mathbb{C}^{\gamma_i},\mathbb{C}^N)|\Ker u_i=0\},\quad c_N=\min_{\gamma_i>0}(N-\gamma_i+1).\]
The group $G_\gamma$ acts freely on $U_N$ by $(g_i)_i\cdot(u_i)_i=(u_i\circ g_i^{-1})_i$. The map $U_N\rightarrow U_N/G_\gamma$ is a Zariski locally trivial principal bundle over a product of Grassmannians. Put $l=\dim(U_N/G_\gamma)$.

By Lemma \ref{projections of flag varieties}, $q_d$ and $q_{d_{\mathbf{i}}}$ are proper and their sources are smooth. By adjunction, proper base change and Verdier duality as in \cite[Theorem~8.6.7]{CG2010} and \cite[proof of Theorem~2.12]{Mak2014}, we have
\begin{equation}\label{Ext and Borel-Moore homology}
    \begin{aligned}
    e(\mathbf{i})Y_\gamma(K_d[D_\gamma])^q
    &\cong\Ext^{q+b_{\mathbf{i}}-D_\gamma}_{G_\gamma}(K_d,K_{d_{\mathbf{i}}})\\
    &\cong H^{G_\gamma,\mathrm{BM}}_{D_\gamma+b_{\mathbf{i}}-q}(Z_{d,\mathbf{i}},\mathbb{Q})\\
    &\cong H_c^{D_\gamma+b_{\mathbf{i}}+2l-q}(Z_{d,\mathbf{i}}\times_{G_\gamma}U_N,\mathbb{Q})^\vee
    \end{aligned}
\end{equation}
for any fixed $q\in\mathbb{Z}$ and $N$ sufficiently large. Indeed, the extraordinary pullback of $\mathbb{Q}_{\widetilde{\mathcal{F}}_{d_{\mathbf{i}}}}[2b_{\mathbf{i}}]$ along the second projection is the dualizing complex of $Z_{d,\mathbf{i}}$. For the last isomorphism, we use the finite-dimensional approximation of equivariant Borel--Moore homology and duality. See \cite{BM1960}, \cite[\S 2.6]{CG2010} and \cite[\S 17.1]{AF2024}. All the isomorphisms in (\ref{Ext and Borel-Moore homology}) are taken over $\mathbb{Q}$.

We use two consequences of the exactness of $\gr^W_j$ in the category of rational mixed Hodge structures. See \cite[Theorem 2.3.5 and (2.3.8)]{Del1971}. Purity of a fixed weight is preserved under subquotients and extensions. Moreover, a morphism between pure Hodge structures of different weights is zero.
\begin{proposition}\label{purity of compactly supported cohomology}
    For any $N\geqslant\max_i\gamma_i$, $Z_{d,\mathbf{i}}\times_{G_\gamma}U_N$ admits an affine paving. In particular, $H_c^s(Z_{d,\mathbf{i}}\times_{G_\gamma}U_N,\mathbb{Q})$ is pure of weight $s$ for any $s\in\mathbb{Z}$.
\end{proposition}
\begin{proof}
    Write $U=U_N$. Consider the natural projection
    \begin{align*}
        \pi:Z_{d,\mathbf{i}}\times_{G_\gamma}U&\rightarrow\Fl_{d_{\mathbf{i}}}(V_\gamma)\times_{G_\gamma}U\\
        [(M,U_\bullet,W_\bullet),u]&\mapsto[W_\bullet,u].
    \end{align*}
    Since $W_\bullet$ induces a complete flag at each vertex, we have
    \[\Fl_{d_{\mathbf{i}}}(V_\gamma)\times_{G_\gamma}U\cong\prod_{\substack{i\in Q_0\\\gamma_i>0}}\Fl(1,\dots,\gamma_i;\mathbb{C}^N),\]
    where the $i$-th factor consists of flags of subspaces of $\mathbb{C}^N$ of dimensions $1,\dots,\gamma_i$. The above isomorphism sends $[W_\bullet,u]$ to the flags obtained by applying $u_i$ to the complete flag of $\mathbb{C}^{\gamma_i}$ for each $i$.

    Fix the standard flag $W_\bullet^0$ of type $d_{\mathbf{i}}$ in $V_\gamma$. Let $C$ be a product of Schubert cells in the above product of flag varieties. By the column echelon form in \cite[\S 10.8]{AF2024}, for any $c\in C$, we can pick $u(c)\in U$ depending regularly on $c$ such that $c=[W_\bullet^0,u(c)]$. Thus
    \[C\times\{(M,U_\bullet)\in\widetilde{\mathcal{F}}_d|W_\bullet^0\in\mathcal{F}_{d_{\mathbf{i}}}(M)\}\cong\pi^{-1}(C)\]
    via $(c,M,U_\bullet)\mapsto[(M,U_\bullet,W_\bullet^0),u(c)]$. Indeed, $c\mapsto(W_\bullet^0,u(c))$ gives a section of the principal $G_\gamma$-bundle over $C$.

    Now let $C'$ be a product of Schubert cells in $\Fl_d(V_\gamma)$ with respect to $W_\bullet^0$. Let $U_\bullet^0$ be the coordinate flag in $C'$. Again by the column echelon form, for any $U_\bullet\in C'$, we can pick $g(U_\bullet)\in G_\gamma$ depending regularly on $U_\bullet$ such that
    \[g(U_\bullet)\cdot W_\bullet^0=W_\bullet^0,\qquad g(U_\bullet)\cdot U_\bullet^0=U_\bullet.\]
    Under the above trivialization, the locus defined by $U_\bullet\in C'$ is isomorphic to
    \[C\times C'\times\{M\in\mathbb{E}_\gamma|U_\bullet^0\in\mathcal{F}_d(M),W_\bullet^0\in\mathcal{F}_{d_{\mathbf{i}}}(M)\}\]
    via the map $(c,M,U_\bullet)\mapsto(c,U_\bullet,g(U_\bullet)^{-1}\cdot M)$. The last factor is a vector subspace of $\mathbb{E}_\gamma$ since the conditions on the arrow maps of $M$ are linear. Thus the above product is an affine space.

    We order the cells $C$ so that the union of the first $r$ cells is closed for any $r$, and do the same for the cells $C'$ over each $C$. Under the above trivialization, the condition that $U_\bullet$ belongs to the union of the first $r$ cells $C'$ defines a closed subvariety of $\pi^{-1}(C)$. Since $C$ is open in the closed union of $C$ and the preceding cells, adjoining the inverse images of all the preceding cells gives a closed subvariety of $Z_{d,\mathbf{i}}\times_{G_\gamma}U$. Thus we obtain a filtration by closed subvarieties
    \[\varnothing=T_0\subseteq T_1\subseteq\dots\subseteq T_s=Z_{d,\mathbf{i}}\times_{G_\gamma}U,\qquad T_r-T_{r-1}\cong\mathbb{C}^{m_r}.\]

    By \cite[\S 2.1.2]{Dav2024} and the K\"unneth formula, $H_c^j(\mathbb{C}^{m_r},\mathbb{Q})$ vanishes unless $j=2m_r$, in which case it is pure of weight $j$. Since the sequence
    \[H_c^j(T_r-T_{r-1},\mathbb{Q})\longrightarrow H_c^j(T_r,\mathbb{Q})\longrightarrow H_c^j(T_{r-1},\mathbb{Q})\]
    is exact in the category of mixed Hodge structures, the second assertion follows by induction on $r$.
\end{proof}
\subsection{Equivariant cohomology}
In this subsection, we briefly review the notion and some basic properties of equivariant cohomology. Given a word $\mathbf{i}$ on $Q_0$ of weight $\gamma$, let $X^\mu_{\mathbf{i}}=q_{d_{\mathbf{i}}}^{-1}(\mathbb{E}^\mu_\gamma)$ be the open subvariety of $\widetilde{\mathcal{F}}_{d_{\mathbf{i}}}$ and let $\iota^\mu_{\mathbf{i}}:X^\mu_{\mathbf{i}}\hookrightarrow\widetilde{\mathcal{F}}_{d_{\mathbf{i}}}$ be the open embedding. We will show that the map on $G_\gamma$-equivariant cohomology induced by $\iota^\mu_{\mathbf{i}}$ is surjective in each degree. In the next subsection, we will use this result to show that $P^\mu_\bullet(\gamma)$ is a graded projective resolution of $M_\mu(\gamma)$.

Let $G$ be a complex linear algebraic group acting on a complex variety $X$. For a universal principal $G$-bundle $EG\rightarrow BG$, we set
\[H^k_G(X,\mathbb{Q})=H^k(X\times_G EG,\mathbb{Q}),\qquad X\times_G EG=(X\times EG)/G,\]
where $G$ acts diagonally. We use functoriality and invariance under $G$-equivariant homotopy equivalences. See \cite[\S\S 2.1--2.2 and \S\S 3.2--3.3]{AF2024}.
Let $H$ be a closed subgroup of $G$ and let $Y$ be a variety with $H$ acting on it. We write $G\times_H Y=(G\times Y)/H$, where $h\cdot(g,y)=(gh^{-1},hy)$ for any $h\in H$.
\begin{lemma}[{\cite[\S3.3]{AF2024}}]\label{change of groups}
    \begin{enumerate}
        \item For any $k\in\mathbb{Z}$, we have a natural isomorphism
        \[H^k_G(G\times_H Y,\mathbb{Q})\xrightarrow{\sim}H^k_H(Y,\mathbb{Q}).\]
        \item If $G/H$ is contractible, then for any variety $X$ with $G$ acting on it, the restriction map
        \[H^k_G(X,\mathbb{Q})\rightarrow H^k_H(X,\mathbb{Q})\]
        is an isomorphism for any $k\in\mathbb{Z}$.
    \end{enumerate}
\end{lemma}
Let $V$ be a finite-dimensional complex representation of $G$. Then $V\times_G EG$ is a vector bundle over $BG$. We define the $i$-th $G$-\emph{equivariant Chern class} of $V$ to be
\[c^G_i(V)=c_i(V\times_G EG)\in H^{2i}(BG,\mathbb{Q})\cong H^{2i}_G(\pt,\mathbb{Q}).\]
\begin{lemma}[{\cite[Examples 2.3.3--2.3.4, \S3.1 and \S3.4]{AF2024}}]\label{equivariant cohomology of a torus}
    Let $T$ be an algebraic torus.
    \begin{enumerate}
        \item Suppose that $T=(\mathbb{C}^\times)^m$. For $1\leqslant j\leqslant m$, let $V_j=\mathbb{C}$ with the action $(x_1,\dots,x_m)\cdot v=x_jv$. Then
        \[H^\bullet_T(\pt,\mathbb{Q})\cong\mathbb{Q}[t_1,\dots,t_m],\qquad t_j=c_1^T(V_j),\quad\deg t_j=2.\]
        \item Suppose that $T=T_0\times T'$ acts on $X$ and $T_0\cong\mathbb{C}^\times$ acts trivially on $X$. Then we have an isomorphism of graded algebras
        \[H^\bullet_T(X,\mathbb{Q})\cong H^\bullet_{T'}(X,\mathbb{Q})\otimes_{\mathbb{Q}}H^\bullet_{T_0}(\pt,\mathbb{Q})\cong H^\bullet_{T'}(X,\mathbb{Q})[t],\]
        where $t$ is the first $T_0$-equivariant Chern class of the standard character of $T_0$.
    \end{enumerate}
\end{lemma}

Recall $U_N$ and $c_N$ in the preceding subsection. The following isomorphism is natural in the $G_\gamma$-variety $X$.
\begin{lemma}[{\cite[\S2.2 and \S2.4]{AF2024}}]\label{finite dimensional approximation}
    We have $\widetilde{H}^j(U_N,\mathbb{Q})=0$ for $0\leqslant j\leqslant 2c_N-2$. For any $k\leqslant 2c_N-2$, we have a natural isomorphism
    \[\psi^k_{N,X}:H^k_{G_\gamma}(X,\mathbb{Q})\xrightarrow{\sim}H^k(X\times_{G_\gamma}U_N,\mathbb{Q}).\]
\end{lemma}
We now turn to the map induced by $\iota^\mu_{\mathbf{i}}$. We first recall some facts about HN filtrations and flag varieties. By Lemmas \ref{slope inequalities} and \ref{semistable objects of a fixed slope} (2), the same argument as in the proof of \cite[Proposition 2.5]{Rei2003} gives the following lemma.
\begin{lemma}\label{first term of the HN filtration}
    Let $0\neq M\in\mathcal{A}$ and let $M_1$ be the first nonzero term in the HN filtration of $M$.
    \begin{enumerate}
        \item Among all nonzero subobjects of $M$ of maximal slope, $M_1$ is the unique one of maximal dimension.
        \item For any $0\neq U\subseteq M$, we have $U=M_1$ if and only if $U$ is $\mu$-semistable and $\mu(N')<\mu(U)$ for any $0\neq N'\subseteq M/U$. In this case, $\Hom_{\mathcal{A}}(U,M/U)=0$.
    \end{enumerate}
\end{lemma}
Fix a word $\mathbf{i}=(i_1,\dots,i_m)$ on $Q_0$ of weight $\gamma$. Take a basis $v_1,\dots,v_m$ of $V_\gamma$ such that $v_r$ belongs to the $i_r$-th homogeneous component for $1\leqslant r\leqslant m$. Let $W_\bullet^0$ be the flag given by $W_r^0=\Span_{\mathbb{C}}\{v_1,\dots,v_r\}$ for $0\leqslant r\leqslant m$. For $0<\alpha<\gamma$, we write
\[\Gr_\alpha(V_\gamma)=\prod_{i\in Q_0}\Gr_{\alpha_i}(\mathbb{C}^{\gamma_i}).\]
For any $I\subseteq\{1,\dots,m\}$, put $V_I=\Span_{\mathbb{C}}\{v_r\mid r\in I\}$ and $I^c=\{1,\dots,m\}-I$.
\begin{lemma}[{\cite[\S9.1 and \S10.8]{AF2024}}]\label{Schubert cells for graded subspaces}
    For any $I$ with $\sum_{r\in I}e_{i_r}=\alpha$, set
    \[C_I=\{U\in\Gr_\alpha(V_\gamma)\mid\dim(U\cap W_r^0)=|I\cap\{1,\dots,r\}|,\ 1\leqslant r\leqslant m\}.\]
    Then $\Gr_\alpha(V_\gamma)=\bigsqcup_I C_I$ and $\overline{C_I}-C_I$ is a union of cells of smaller dimension. Moreover, each $U\in C_I$ can be written uniquely as
    \[U=\Span_{\mathbb{C}}\left\{v_r+\sum_{\substack{s\in I^c,\ s<r\\i_s=i_r}}z_{sr}v_s\ \middle|\ r\in I\right\},\]
    where the $z_{sr}$ give affine coordinates on $C_I$.
\end{lemma}
Let $T$ be an algebraic torus. We write $e_T(E)$ for the equivariant Euler class of a $T$-equivariant complex vector bundle $E$, that is, the top equivariant Chern class of $E$. In the following two lemmas, one can replace $T$ by its maximal compact subgroup since the quotient is contractible.
\begin{lemma}[{\cite[\S\S3.5--3.6]{AF2024}, \cite[Proposition 1.9]{AB1983}, \cite[(6)]{FY2018}}]\label{equivariant Thom Gysin sequence}
    Let $T$ act holomorphically on a complex manifold $\Omega$ and let $S$ be a $T$-invariant closed complex submanifold of $\Omega$ of codimension $c$. Let $i:S\hookrightarrow\Omega$ and $j:\Omega-S\hookrightarrow\Omega$ be the natural embeddings. Then we have an exact sequence
    \[\dots\rightarrow H^{k-2c}_T(S)\xrightarrow{i_!}H^k_T(\Omega)\xrightarrow{j^*}H^k_T(\Omega-S)\rightarrow H^{k+1-2c}_T(S)\xrightarrow{i_!}H^{k+1}_T(\Omega)\rightarrow\dots,\]
    where the coefficients are in $\mathbb{Q}$ and $i^*i_!(x)=e_T(N_{S/\Omega})\smile x$. In particular, if multiplication by $e_T(N_{S/\Omega})$ is injective on $H^\bullet_T(S,\mathbb{Q})$, then $j^*$ is surjective for any $k\in\mathbb{Z}$.
\end{lemma}
\begin{lemma}[{\cite[\S13, pp.~605--606]{AB1983}}]\label{equivariant Euler class}
    Let $T=T_0\times T'$ act on $D$ such that $T_0\cong\mathbb{C}^\times$ acts trivially on $D$. Let $E$ be a $T$-equivariant complex vector bundle of rank $c$ over $D$. If every $s\in T_0$ acts on each fiber of $E$ by multiplication by $s^{-1}$, then under the identification in Lemma \ref{equivariant cohomology of a torus} (2), we have
    \[e_T(E)=(-t)^c+\sum_{j=0}^{c-1}a_jt^j,\qquad a_j\in H^{2(c-j)}_{T'}(D,\mathbb{Q}).\]
    In particular, multiplication by $e_T(E)$ is injective on $H^\bullet_T(D,\mathbb{Q})$.
\end{lemma}
Now we are ready to prove the main result of this subsection.
\begin{theorem}\label{surjectivity of restriction}
    Let $0\neq\gamma\in\mathbb{N}Q_0$ and $\mu$ be a slope function. For any word $\mathbf{i}$ on $Q_0$ of weight $\gamma$ and any $k\in\mathbb{Z}$, the map
    \[\mathrm{res}=(\iota^\mu_{\mathbf{i}})^*:H^k_{G_\gamma}(\widetilde{\mathcal{F}}_{d_{\mathbf{i}}},\mathbb{Q})\longrightarrow H^k_{G_\gamma}(X^\mu_{\mathbf{i}},\mathbb{Q})\]
    is surjective.
\end{theorem}
\begin{proof}
    Let $W_\bullet^0$ be the flag given by $W_r^0=\Span_{\mathbb{C}}\{v_1,\dots,v_r\}$ for $0\leqslant r\leqslant m$. Set $B=\Stab_{G_\gamma}(W_\bullet^0)$ and let $T$ be the diagonal subgroup of $B$ with respect to the basis $v_1,\dots,v_m$. Set
    \[W=\{M\in\mathbb{E}_\gamma\mid W_\bullet^0\in\mathcal{F}_{d_{\mathbf{i}}}(M)\},\qquad W^\mu=W\cap\mathbb{E}^\mu_\gamma.\]
    Since the conditions on the arrow maps of $M$ are linear, $W$ is a vector subspace of $\mathbb{E}_\gamma$. As in the proof of Lemma \ref{projections of flag varieties} (2), by choosing local bases adapted to the flags, we have an isomorphism
    \begin{align*}
        G_\gamma\times_B W&\xrightarrow{\sim}\widetilde{\mathcal{F}}_{d_{\mathbf{i}}}\\
        [g,M]&\mapsto(g\cdot M,g\cdot W_\bullet^0),
    \end{align*}
    which restricts to an isomorphism $G_\gamma\times_B W^\mu\xrightarrow{\sim}X^\mu_{\mathbf{i}}$. Since $B/T$ is contractible, by Lemma \ref{change of groups}, we have the following commutative diagram
    \[\begin{tikzcd}[column sep=large]
        H^k_{G_\gamma}(\widetilde{\mathcal{F}}_{d_{\mathbf{i}}},\mathbb{Q})\arrow[r,"\mathrm{res}"]\arrow[d,"\sim"']&H^k_{G_\gamma}(X^\mu_{\mathbf{i}},\mathbb{Q})\arrow[d,"\sim"]\\
        H^k_T(W,\mathbb{Q})\arrow[r]&H^k_T(W^\mu,\mathbb{Q}).
    \end{tikzcd}\]
    Thus it suffices to show that the lower horizontal map is surjective.

    For $M\in W-W^\mu$, let $M_1$ be the first nonzero term in the HN filtration of $M$. For any $0<\alpha<\gamma$ with $\mu(\alpha)>\mu(\gamma)$ and any $I$ with $\sum_{r\in I}e_{i_r}=\alpha$, set
    \[S_{\alpha,I}=\{M\in W-W^\mu\mid\udv M_1=\alpha,\ M_1\in C_I\},\]
    where we identify $M_1$ with its underlying graded subspace when writing $M_1\in C_I$. Then $W-W^\mu=\bigsqcup_{\alpha,I}S_{\alpha,I}$ and each $S_{\alpha,I}$ is $T$-invariant. We order the dimension vectors $\alpha$ by decreasing lexicographic order of $(\mu(\alpha),\dim\alpha)$. For each $\alpha$, we order the cells $C_I$ by increasing dimension. In both cases, ties are broken arbitrarily.

    We remove the nonempty $S_{\alpha,I}$ from $W$ in the above order. Suppose that the remaining subset $\Omega$ is open in $W$ and that $S=S_{\alpha,I}$ is the next one to be removed. Consider the projection
    \[\pi:Z=\{(M,U)\in\Omega\times\overline{C_I}\mid U\text{ is a subrepresentation of }M\}\rightarrow\Omega.\]
    Since $Z$ is closed in $\Omega\times\overline{C_I}$ and $\overline{C_I}$ is projective, $\pi$ is proper. For any $(M,U)\in Z$, we have $\mu(U)=\mu(\alpha)>\mu(\gamma)$. By Lemma \ref{first term of the HN filtration} (1),
    \[(\mu(M_1),\dim M_1)\geqslant_{\mathrm{lex}}(\mu(U),\dim U).\]
    If the inequality is strict, then $M$ has already been removed, a contradiction. Thus $U=M_1$ by the same lemma. If $U\in\overline{C_I}-C_I$, then by Lemma \ref{Schubert cells for graded subspaces}, $M$ has also been removed. Hence $U\in C_I$. Conversely, $(M,M_1)\in Z$ for any $M\in S$. Thus $\pi$ is injective with image $S$. In particular, $S$ is closed in $\Omega$ and $\Omega-S$ is open in $W$. Since we start with $\Omega=W$, the assertion holds at each step.

    We now show that $S$ is smooth. With respect to $V_\gamma=V_I\oplus V_{I^c}$, let $W_{ab}$ be the subspace of $W$ consisting of the representations whose arrow maps are zero outside the $(a,b)$-block, $1\leqslant a,b\leqslant2$. Since the condition $W_\bullet^0\in\mathcal{F}_{d_{\mathbf{i}}}(M)$ only requires certain entries of the arrow maps to be zero, we have $W=\bigoplus_{a,b=1}^2W_{ab}$. By Lemma \ref{Schubert cells for graded subspaces}, for any $U\in C_I$, we can write
    \[U=g_zV_I,\qquad g_z=\begin{pmatrix}1&0\\z&1\end{pmatrix},\qquad z:V_I\rightarrow V_{I^c},\]
    where $z$ is given by the coordinates $z_{sr}$ of $U$. Since $z_{sr}=0$ unless $s<r$ and $i_s=i_r$, we have $g_z\in B$. Thus $g_z^{-1}\cdot M\in W$ for $M\in W$. Moreover, $U$ is a subrepresentation of $M$ if and only if
    \[g_z^{-1}\cdot M=\begin{pmatrix}L&u\\0&N\end{pmatrix},\qquad L\in W_{11},\quad u\in W_{12},\quad N\in W_{22}.\]
    Here and below, we regard $L$ and $N$ as representations on $V_I$ and $V_{I^c}$ , respectively, by retaining only the corresponding diagonal blocks. In this case, $U\cong L$ and $M/U\cong N$. Set
    \[D=\left\{(L,N)\in W_{11}\oplus W_{22}\ \middle|\ \begin{array}{l}
        L\text{ is }\mu\text{-semistable},\\
        \mu(N')<\mu(\alpha)\text{ for any }0\neq N'\subseteq N
    \end{array}\right\}.\]
    For any fixed dimension vector, the existence of a subrepresentation of this dimension vector is a closed condition by the same argument as for the properness of $\pi$. Since there are only finitely many possible dimension vectors, $D$ is open in $W_{11}\oplus W_{22}$.

    By Lemma \ref{first term of the HN filtration} (2), $U=M_1$ if and only if $(L,N)\in D$, independently of $u$. Hence we have an isomorphism
    \begin{align*}
        C_I\times D\times W_{12}&\xrightarrow{\sim}Z\\
        (z,(L,N),u)&\mapsto\left(g_z\cdot\begin{pmatrix}L&u\\0&N\end{pmatrix},g_zV_I\right).
    \end{align*}
    Indeed, the representation on the right belongs to $S$ and hence to $\Omega$. The inverse map is given by taking the coordinates of $U$ and the three blocks of $g_z^{-1}\cdot M$. In particular, $Z$ is smooth. Let $(M,U)\in Z$. An element of $\Ker(\diff\pi)_{(M,U)}$ gives a first-order deformation of $U$ as a subrepresentation of the fixed representation $M$. Thus by the tangent space formula in \cite[Proposition~6]{CR2008} and Lemma \ref{first term of the HN filtration} (2), we have
    \[\Ker(\diff\pi)_{(M,U)}\subseteq\Hom_{\mathcal{A}}(U,M/U)=0.\]
    Hence by \cite[Proposition~4.22 (b)]{Lee2013} and the holomorphic constant rank theorem, $\pi$ identifies $Z$ with the closed complex submanifold $S$ of $\Omega$. In particular, $\codim_\Omega S=\dim W_{21}-\dim C_I$.

    For $t\in T$, we write $t_I=t|_{V_I}$ and $t_{I^c}=t|_{V_{I^c}}$. Since $tg_zt^{-1}=g_{t_{I^c}zt_I^{-1}}$, the above isomorphism is $T$-equivariant with $t$ acting on $z$ and $u$ by $z\mapsto t_{I^c}zt_I^{-1}$ and $u\mapsto t_Iut_{I^c}^{-1}$, respectively. We identify $D$ with the subspace of $S$ given by $z=0$ and $u=0$. Then
    \[(z,(L,N),u)\mapsto(rz,(L,N),ru),\qquad 0\leqslant r\leqslant1,\]
    gives a $T$-equivariant deformation retraction of $S$ onto $D$. By equivariant homotopy invariance, the restriction map
    \[H^\bullet_T(S,\mathbb{Q})\longrightarrow H^\bullet_T(D,\mathbb{Q})\]
    is an isomorphism of graded algebras.

    Consider the one-dimensional subtorus $T_0=\lambda(\mathbb{C}^\times)$ of $T$ given by
    \[\lambda(s)|_{V_I}=s\,\id_{V_I},\qquad\lambda(s)|_{V_{I^c}}=\id_{V_{I^c}}.\]
    Since $\alpha\neq0$, we can fix $r_0\in I$. Set $T'=\{t\in T\mid tv_{r_0}=v_{r_0}\}$. Then $T=T_0\times T'$ and $T_0$ acts trivially on $D$. For any $x\in D$, we have $T_x\Omega=W$ and the action of $\lambda(s)$ on $T_x\Omega$ is given by
    \[\begin{pmatrix}a&b\\d&f\end{pmatrix}\mapsto\begin{pmatrix}a&sb\\s^{-1}d&f\end{pmatrix}.\]
    Since $D$ is open in $W_{11}\oplus W_{22}$, we have $(T_x\Omega)^{T_0}=T_xD\subseteq T_xS$. Moreover, $W_{12}\subseteq T_xS$ since $u$ can be chosen arbitrarily. Thus $\lambda(s)$ acts on $T_x\Omega/T_xS$ by multiplication by $s^{-1}$.

    By Lemma \ref{equivariant Euler class}, multiplication by $e_T(N_{S/\Omega}|_D)$ is injective on $H^\bullet_T(D,\mathbb{Q})$. Since $e_T(N_{S/\Omega})|_D=e_T(N_{S/\Omega}|_D)$, the same holds for multiplication by $e_T(N_{S/\Omega})$ on $H^\bullet_T(S,\mathbb{Q})$. It follows from Lemma \ref{equivariant Thom Gysin sequence} that
    \[H^k_T(\Omega,\mathbb{Q})\longrightarrow H^k_T(\Omega-S,\mathbb{Q})\]
    is surjective for any $k\in\mathbb{Z}$. Since there are only finitely many nonempty $S_{\alpha,I}$, taking the composition in the above order gives the surjectivity of $H^k_T(W,\mathbb{Q})\rightarrow H^k_T(W^\mu,\mathbb{Q})$. This completes the proof.
\end{proof}
\subsection{A graded projective resolution}

Let $\mathbf{i}$ be a word on $Q_0$ of weight $\gamma$ and $n\in\mathbb{Z}$. Since $\mathcal{L}_{\mathbf{i}}=q_{d_{\mathbf{i}}*}\mathbb{Q}_{\widetilde{\mathcal{F}}_{d_{\mathbf{i}}}}[b_{\mathbf{i}}]$, by adjunction we have a natural isomorphism
\[e(\mathbf{i})P^\mu_0(\gamma)^n\cong H^{n+b_{\mathbf{i}}-D_\gamma}_{G_\gamma}(\widetilde{\mathcal{F}}_{d_{\mathbf{i}}},\mathbb{Q}).\]
Similarly, by the adjoint pair $(j_{\mu,\gamma,!},j_{\mu,\gamma}^*)$ and proper base change, we have
\begin{equation}\label{word component and equivariant cohomology}
    \varphi^n_{\mathbf{i}}:e(\mathbf{i})M_\mu(\gamma)^n\xrightarrow{\sim}H^{n+b_{\mathbf{i}}-D_\gamma}_{G_\gamma}(X^\mu_{\mathbf{i}},\mathbb{Q}).
\end{equation}
Under these two isomorphisms, the map induced by $Y_\gamma(\eta)$ is $(\iota^\mu_{\mathbf{i}})^*$. Indeed, precomposition with the counit $\eta$ corresponds to applying $j_{\mu,\gamma}^*$, which gives restriction to $X^\mu_{\mathbf{i}}$ by proper base change.

\begin{theorem}\label{general projective resolution}
    For any $0\neq\gamma\in\mathbb{N}Q_0$ and any slope function $\mu$, the following sequence is a graded projective resolution of $M_\mu(\gamma)$ over $R(\gamma)$ of length at most $\dim\gamma-1$.
    \begin{equation}\label{projective resolution}
        \dots\longrightarrow P^\mu_2(\gamma)\xrightarrow{\partial_2}P^\mu_1(\gamma)\xrightarrow{\partial_1}P^\mu_0(\gamma)\xrightarrow{Y_\gamma(\eta)}M_\mu(\gamma)\longrightarrow0.
    \end{equation}
\end{theorem}
\begin{proof}
    Fix a word $\mathbf{i}$ of weight $\gamma$. Set $m=\dim\gamma$ and take $U_N$ as in Lemma \ref{finite dimensional approximation}. We set $l=\dim(U_N/G_\gamma)$ and
    \begin{align*}
        Z_{p,N}&=\bigsqcup_{\substack{d\in\mathscr{D}_\mu(\gamma)\\\ell(d)=p+1}}Z_{d,\mathbf{i}}\times_{G_\gamma}U_N,\qquad 0\leqslant p<m,\\
        X^\mu_{\mathbf{i},N}&=X^\mu_{\mathbf{i}}\times_{G_\gamma}U_N\subseteq Z_{0,N}=\widetilde{\mathcal{F}}_{d_{\mathbf{i}}}\times_{G_\gamma}U_N.
    \end{align*}
    For $1\leqslant r\leqslant p$, forgetting $U_r$ in the flag of type $d$ gives a proper map $h_r:Z_{p,N}\rightarrow Z_{p-1,N}$ induced by $h_{d,r}$ on each summand. We keep the flag of type $d_{\mathbf{i}}$ fixed.

    Let $a_p:Z_{p,N}\rightarrow Z_{0,N}$ be the projection and $j_N:X^\mu_{\mathbf{i},N}\hookrightarrow Z_{0,N}$ be the open embedding. Using the functorial resolutions in Subsection 3.3, take the total complex of the columns $a_{p*}\mathbb{Q}_{Z_{p,N}}$ with the alternating sums of the maps induced by the $h_r$. Its restriction to $X^\mu_{\mathbf{i},N}$ is the constant sheaf in degree zero. At a point represented by $(M,W_\bullet,u)$ outside $X^\mu_{\mathbf{i},N}$, the fiber of $a_p$ is the disjoint union of the $\mathcal{F}_d(M)$ with $\ell(d)=p+1$ and $d\in\mathscr{D}_\mu(\gamma)$. By proper base change, the stalk of the total complex is quasi-isomorphic to $\cone(\varepsilon^\bullet_M)[-1]$ by Lemma \ref{stalk of total Reineke complex}, and hence is acyclic by Corollary \ref{stalk at a semistable or unstable object}. Thus by adjunction the total complex is isomorphic to $j_{N,!}\mathbb{Q}_{X^\mu_{\mathbf{i},N}}$.

    Since the $a_p$ are proper, taking cohomology with compact support and filtering by columns gives a spectral sequence
    \[E_1^{p,s}=H_c^s(Z_{p,N},\mathbb{Q})\Longrightarrow H_c^{p+s}(X^\mu_{\mathbf{i},N},\mathbb{Q}),\qquad d_1^{p,s}=\sum_{r=1}^{p+1}(-1)^{r-1}h_r^*.\]
    Here and below the columns outside $0\leqslant p<m$ are zero.

    We explain why the differentials are morphisms of mixed Hodge structures. Compactify $Z_{0,N}$ by replacing $\mathbb{E}_\gamma$ by $\mathbb{P}(\mathbb{E}_\gamma\oplus\mathbb{C})$ in the incidence conditions before forming the associated bundle. The incidence conditions are closed in the fiber product of the associated projective bundle and flag bundles over $U_N/G_\gamma$. This fiber product is projective since $U_N/G_\gamma$ is a product of Grassmannians. Impose the additional flag conditions in the same way to obtain $\overline{Z}_{p,N}$ and set $D_{p,N}=\overline{Z}_{p,N}-Z_{p,N}$. All the $h_r$ extend and the inverse image of $D_{p-1,N}$ is $D_{p,N}$. Thus the columns can be computed by the relative complexes
    \[\cone\big(\mathrm{R}\Gamma(\overline{Z}_{p,N},\mathbb{Q})\longrightarrow\mathrm{R}\Gamma(D_{p,N},\mathbb{Q})\big)[-1].\]
    We use Deligne's construction for this finite diagram of pairs, including the augmentation to column zero. In the construction of proper hypercoverings in \cite[(6.2.4)--(6.2.5)]{Del1974}, the coverings can be chosen compatibly. Indeed, given a finite diagram $Y$ of projective varieties, choose a proper surjection $V_i\rightarrow Y_i$ with $V_i$ smooth and projective for each $i$. At $j$ take $\bigsqcup_{i\rightarrow j}V_i\rightarrow Y_j$, including the identity of $j$. Composition gives the transition maps. At each step we apply this construction to the diagram of matching objects and adjoin the degenerate summands prescribed by \cite[(6.2.4)]{Del1974}.

    Taking the relative complexes in each column as in \cite[\S 6.3 and (8.3.8)--(8.3.9)]{Del1974} and then the alternating face maps gives a DG mixed Hodge complex. By proper cohomological descent the comparison on rational complexes is a quasi-isomorphism in each column. The comparison is compatible with all face maps and hence induces a filtered quasi-isomorphism for the column filtrations. The two spectral sequences are therefore identified from the first page on. Thus \cite[Theorem~8.1.15 (iv), (v)]{Del1974} applies to the above column filtration, as in the proof of \cite[Proposition~8.3.5]{Del1974}.

    By Proposition \ref{purity of compactly supported cohomology}, $E_1^{p,s}$ is pure of weight $s$. Thus $E_r^{p,s}$ is pure of weight $s$ for any $r\geqslant1$ since it is a subquotient of the first page in the category of mixed Hodge structures. Since $s-r+1\neq s$ for $r\geqslant2$, we have
    \[d_r^{p,s}:E_r^{p,s}\longrightarrow E_r^{p+r,s-r+1},\qquad d_r^{p,s}=0\quad(r\geqslant2).\]

    Fix $q\in\mathbb{Z}$ and take $N$ sufficiently large. Set $s=D_\gamma+b_{\mathbf{i}}+2l-q$. By (\ref{Ext and Borel-Moore homology}), we have
    \[e(\mathbf{i})P^\mu_p(\gamma)^q\cong H_s^{\mathrm{BM}}(Z_{p,N},\mathbb{Q})\cong H_c^s(Z_{p,N},\mathbb{Q})^\vee.\]
    Under these isomorphisms, the differential $\partial_p$ is dual to $d_1^{p-1,s}$. Indeed, since $a_p=a_{p-1}\circ h_r$, the morphisms $u_{d,r}$ induce, by proper base change, the map
    \[a_{p-1*}\mathbb{Q}_{Z_{p-1,N}}\longrightarrow a_{p-1*}h_{r*}\mathbb{Q}_{Z_{p,N}}=a_{p*}\mathbb{Q}_{Z_{p,N}}\]
    given by the adjunction unit. Verdier duality takes the unit to the trace $h_{r*}\omega_{Z_{p,N}}\rightarrow\omega_{Z_{p-1,N}}$, where $\omega$ denotes the dualizing complex. On the component from $d$ to $\partial_rd$, precomposition with $u_{d,r}[D_\gamma]$ therefore corresponds to proper pushforward in Borel--Moore homology. This is dual to $h_r^*$ on cohomology with compact support. Now Lemma \ref{differential expression} gives
    \[e(\mathbf{i})H_p(P^\mu_\bullet(\gamma))^q\cong(E_2^{p,s})^\vee=(E_\infty^{p,s})^\vee.\]

    It remains to consider the edge map. For $0\leqslant p<m$, the projection to column zero induces
    \[H_c^{s+p}(X^\mu_{\mathbf{i},N},\mathbb{Q})\longrightarrow H_c^{s+p}(Z_{0,N},\mathbb{Q}).\]
    This is extension by zero since the projection restricts to the identity on $X^\mu_{\mathbf{i},N}$. It is injective if $X^\mu_{\mathbf{i},N}=\varnothing$. Otherwise, both varieties are smooth of dimension $b_{\mathbf{i}}+l$. Thus by Poincar\'e duality the dual map is the restriction
    \[H^{q-p+b_{\mathbf{i}}-D_\gamma}(Z_{0,N},\mathbb{Q})\longrightarrow H^{q-p+b_{\mathbf{i}}-D_\gamma}(X^\mu_{\mathbf{i},N},\mathbb{Q}).\]
    We may take $N$ sufficiently large for Lemma \ref{finite dimensional approximation} to hold in all these degrees since $0\leqslant p<m$. By Theorem \ref{surjectivity of restriction}, the last map is surjective. Hence the edge map is injective.

    Let $F^\bullet$ be the decreasing column filtration on $H_c^{s+p}(X^\mu_{\mathbf{i},N},\mathbb{Q})$. Since $F^1$ is the kernel of the edge map, we have
    \[E_\infty^{p,s}=\gr^p_F H_c^{s+p}(X^\mu_{\mathbf{i},N},\mathbb{Q})=0,\qquad p>0.\]
    For $p=0$ the edge map identifies $H_c^s(X^\mu_{\mathbf{i},N},\mathbb{Q})$ with $E_\infty^{0,s}=E_2^{0,s}=\Ker d_1^{0,s}$. In column zero the Borel--Moore identification is Poincar\'e duality on $Z_{0,N}$. Thus dualizing the edge map and using (\ref{word component and equivariant cohomology}) gives
    \[e(\mathbf{i})H_0(P^\mu_\bullet(\gamma))^q\xrightarrow{\sim}e(\mathbf{i})M_\mu(\gamma)^q\]
    induced by $Y_\gamma(\eta)$. Since $q$ is arbitrary and $\sum_{\wt\mathbf{i}=\gamma}e(\mathbf{i})=1$, the sequence is exact by Lemma \ref{complete set of idempotents}. The assertion follows since each term of $P^\mu_\bullet(\gamma)$ is graded projective and $P^\mu_p(\gamma)=0$ for $p\geqslant m$.
\end{proof}
\subsection{The face quotient of the KLR algebra}
We now describe $M_\mu(\gamma)$ as a graded projective module over a quotient of $R(\gamma)$. The action of the defining ideal on the resolution will also be used in Section 6.

Recall the linear form
\[c_\gamma=\Theta-\mu(\gamma)\rho:\mathbb{Z}Q_0\rightarrow\mathbb{R}\]
defined in the proof of Lemma \ref{least element}. For any $M\in\mathcal{A}$ with $\udv M=\gamma$ and any nonzero subobject $U\subseteq M$, we have
\[U\in P_\mu(M)\iff c_\gamma(\udv U)>0.\]

Let $\lambda,\nu\in\mathbb{N}Q_0-\{0\}$ be such that $\lambda+\nu=\gamma$. We consider the idempotent
\[e(\lambda,\nu)=\sum_{\wt\mathbf{i}=\lambda,\wt\mathbf{j}=\nu}e(\mathbf{ij})\in R(\gamma).\]
Here $\mathbf{ij}$ denotes the concatenation of $\mathbf{i}$ and $\mathbf{j}$. For any $L\in \mathcal{A}_\gamma$, the underlying graded vector space of its \emph{restriction} with respect to $\lambda,\nu$ is given by
\[\Res_{\lambda,\nu}L=e(\lambda,\nu)L=\bigoplus_{\wt\mathbf{i}=\lambda,\wt\mathbf{j}=\nu}e(\mathbf{ij})L.\]
See \cite[Definition~2.11]{MT2017}.
\begin{definition}
    The \emph{face ideal} of $R(\gamma)$ with respect to the slope function $\mu$ is defined to be the two-sided ideal
    \[I_\mu(\gamma)=\sum_{\substack{\lambda+\nu=\gamma\\c_\gamma(\lambda)>0}}R(\gamma)e(\lambda,\nu)R(\gamma).\]
    The \emph{face quotient} with respect to $\mu$ is the quotient algebra
    \[S_\mu(\gamma)=R(\gamma)/I_\mu(\gamma).\]
\end{definition}
We will explain the term ``face quotient'' in Subsection 5.2.
\begin{lemma}\label{equivalent conditions}
    Let $L\in \mathcal{A}_\gamma$. The following are equivalent.
    \begin{enumerate}
        \item The left $R(\gamma)$-action on $L$ factors through $S_\mu(\gamma)$.
        \item $I_\mu(\gamma)L=0$.
        \item $\Res_{\lambda,\gamma-\lambda}L=0$ for any $0\leqslant\lambda\leqslant\gamma$ with $c_\gamma(\lambda)>0$.
        \item For any word $\mathbf{i}=(i_1,\dots,i_m)$ of weight $\gamma$ with $e(\mathbf{i})L\neq0$, we have $c_\gamma(e_{i_1}+\dots+e_{i_k})\leqslant0$ for any $1\leqslant k<m$.
    \end{enumerate}
\end{lemma}
\begin{proof}
    The equivalence of (1), (2) and (3) follows directly from the definitions. Since $\Res_{\lambda,\gamma-\lambda}L$ is the direct sum of $e(\mathbf{i})L$ over all words $\mathbf{i}$ of weight $\gamma$ whose first $\dim\lambda$ letters have weight $\lambda$, (3) and (4) are equivalent.
\end{proof}
Here (3) has the same form as the restriction condition in \cite[Lemma 2.17]{MT2017}. We will apply this criterion in Subsection 5.2.

Now we consider the chain complex $P^\mu_\bullet(\gamma)$ and the graded module $M_\mu(\gamma)$.
\begin{proposition}\label{action of the face ideal}
    We keep the notation as above.
    \begin{enumerate}
        \item $I_\mu(\gamma)M_\mu(\gamma)=0$.
        \item For any $p\geqslant1$, we have $I_\mu(\gamma)P^\mu_p(\gamma)=P^\mu_p(\gamma)$.
    \end{enumerate}
\end{proposition}
\begin{proof}
    (1) Let $\mathbf{i}=(i_1,\dots,i_m)$ be a word of weight $\gamma$ with $e(\mathbf{i})M_\mu(\gamma)\neq0$. By (\ref{word component and equivariant cohomology}), $X^\mu_{\mathbf{i}}\neq\varnothing$. For any $(M,U_\bullet)\in X^\mu_{\mathbf{i}}$ and $1\leqslant k<m$, we have
    \[c_\gamma(e_{i_1}+\dots+e_{i_k})=c_\gamma(\udv U_k)\leqslant0.\]
    Thus (1) follows from Lemma \ref{equivalent conditions}.

    (2) Let $p\geqslant1$ and $d=(\gamma^1,\dots,\gamma^{p+1})\in\mathscr{D}_\mu(\gamma)$. Pick $\mathbf{i}=\mathbf{i}^1\cdots\mathbf{i}^{p+1}$ as in Proposition \ref{Kd in Lusztig category}. Since $c_\gamma(\wt\mathbf{i}^1)=c_\gamma(\gamma^1)>0$, we have $e(\mathbf{i})\in I_\mu(\gamma)$ and hence
    \[I_\mu(\gamma)R(\gamma)e(\mathbf{i})=R(\gamma)e(\mathbf{i}).\]
    The same equality holds for any graded direct summand of a shift of $R(\gamma)e(\mathbf{i})$, by applying the corresponding projection. In particular, it holds for $Y_\gamma(K_d[D_\gamma])$ by Proposition \ref{Kd in Lusztig category} and the proof of Proposition \ref{contravariant equivalance}. Taking the direct sum over $d$ gives (2).
\end{proof}
\begin{corollary}\label{H0}
    Let $P=P^\mu_0(\gamma)=Y_\gamma(C_\gamma)$. We have the following natural isomorphisms.
    \[H_0(P^\mu_\bullet(\gamma))\cong P/I_\mu(\gamma)P\cong S_\mu(\gamma)\otimes_{R(\gamma)}P.\]
\end{corollary}
\begin{proof}
    By Theorem \ref{general projective resolution} and Proposition \ref{action of the face ideal}, we have
    \[I_\mu(\gamma)P\subseteq\Ker Y_\gamma(\eta)=\im\partial_1
      =\partial_1(I_\mu(\gamma)P^\mu_1(\gamma))\subseteq I_\mu(\gamma)P.\]
    Thus $\im\partial_1=I_\mu(\gamma)P$ and the assertion follows.
\end{proof}
\begin{proposition}\label{indecomposable projective module over the face quotient}
    We have a natural isomorphism of graded left $S_\mu(\gamma)$-modules
    \[M_\mu(\gamma)\cong S_\mu(\gamma)\otimes_{R(\gamma)}Y_\gamma(C_\gamma).\]
    In particular, $M_\mu(\gamma)$ is graded projective over $S_\mu(\gamma)$. If $\mathbb{E}^\mu_\gamma\neq\varnothing$, then $M_\mu(\gamma)$ is nonzero and indecomposable as a graded left $S_\mu(\gamma)$-module.
\end{proposition}
\begin{proof}
    By Theorem \ref{general projective resolution} and Corollary \ref{H0}, we have
    \[M_\mu(\gamma)\cong H_0(P^\mu_\bullet(\gamma))\cong S_\mu(\gamma)\otimes_{R(\gamma)}Y_\gamma(C_\gamma).\]
    Since $Y_\gamma(C_\gamma)$ is graded projective over $R(\gamma)$, $M_\mu(\gamma)$ is graded projective over $S_\mu(\gamma)$.

    Suppose now that $\mathbb{E}^\mu_\gamma\neq\varnothing$. Taking $X=\mathcal{S}_{\mu,\gamma}$ and $Y=C_\gamma$ in Proposition \ref{contravariant equivalance} and applying the adjoint pair $(j_{\mu,\gamma,!},j_{\mu,\gamma}^*)$, we obtain
    \begin{align*}
        \Hom_{\mathcal{A}_\gamma}(Y_\gamma(C_\gamma),M_\mu(\gamma))
        &\cong\Hom_{D^b_{G_\gamma}(\mathbb{E}_\gamma)}(\mathcal{S}_{\mu,\gamma},C_\gamma)\\
        &\cong H^0_{G_\gamma}(\mathbb{E}^\mu_\gamma,\mathbb{Q})\cong\mathbb{Q},
    \end{align*}
    where the last isomorphism follows from the fact that $\mathbb{E}^\mu_\gamma$ is a nonempty open subvariety of the irreducible variety $\mathbb{E}_\gamma$ and hence is connected. In particular, $M_\mu(\gamma)\neq0$.

    By adjunction, we have
    \[\End_{S_\mu(\gamma)-\grmod}(M_\mu(\gamma))\cong\Hom_{\mathcal{A}_\gamma}(Y_\gamma(C_\gamma),M_\mu(\gamma))\cong\mathbb{Q}.\]
    Hence every $S_\mu(\gamma)$-linear endomorphism of degree zero of $M_\mu(\gamma)$ is a scalar multiple of the identity. Thus $M_\mu(\gamma)$ is indecomposable as a graded $S_\mu(\gamma)$-module.
\end{proof}

\begin{example}\label{A3 single orbit}
    Let $Q$ be the quiver $1\rightarrow2\rightarrow3$ of type $A_3$ and $\gamma=(1,1,1)$. For $\alpha=(\alpha_1,\alpha_2,\alpha_3)$, we take
    \[\Theta(\alpha)=\alpha_1-\alpha_3,\qquad \rho(\alpha)=\alpha_1+\alpha_2+\alpha_3.\]
    We identify $(x,y)\in\mathbb{E}_\gamma=\mathbb{C}^2$ with the representation $\mathbb{C}\xrightarrow{x}\mathbb{C}\xrightarrow{y}\mathbb{C}$. Since $\mu(\gamma)=0$, we have
    \[\{\alpha\in\mathbb{N}Q_0\mid 0<\alpha\leqslant\gamma,\ \mu(\alpha)>\mu(\gamma)\}=\{e_1,e_1+e_2\}.\]
    A representation $(x,y)$ admits a subrepresentation of dimension vector $e_1$ (resp. $e_1+e_2$) if and only if $x=0$ (resp. $y=0$). Thus
    \[\mathbb{E}^\mu_\gamma=\{(x,y)\in\mathbb{E}_\gamma\mid xy\neq0\}=G_\gamma\cdot(1,1).\]

    Let us write down the graded projective resolution given by Theorem \ref{general projective resolution}. By (\ref{destabilizing condition}), we have
    \[\mathscr{D}_\mu(\gamma)=\{(\gamma),(e_1,e_2+e_3),(e_1+e_2,e_3),(e_1,e_2,e_3)\}.\]
    Set $Z_1=\{x=0\}$, $Z_2=\{y=0\}$ and $o=(0,0)$. For a closed subvariety $Z$ of $\mathbb{E}_\gamma$, we also write $\mathbb{Q}_Z$ for the extension by zero of the constant sheaf on $Z$ to $\mathbb{E}_\gamma$. Since each vertex space is one-dimensional, $\Fl_d(V_\gamma)$ consists of a single point for any ordered factorization $d$ of $\gamma$. Hence
    \[K_{(e_1,e_2+e_3)}=\mathbb{Q}_{Z_1},\qquad K_{(e_1+e_2,e_3)}=\mathbb{Q}_{Z_2},\qquad K_{(e_1,e_2,e_3)}=\mathbb{Q}_{\{o\}}.\]
    For $B\subseteq A$ with $A,B\in\{\mathbb{E}_\gamma,Z_1,Z_2,\{o\}\}$, let $r_{A,B}:\mathbb{Q}_A\rightarrow\mathbb{Q}_B$ be the restriction map. The Reineke complex $\mathcal{I}_\mu^\bullet(\gamma)$ is
    \[\mathbb{Q}_{\mathbb{E}_\gamma}\xrightarrow{\binom{r_{\mathbb{E}_\gamma,Z_1}}{r_{\mathbb{E}_\gamma,Z_2}}}
    \mathbb{Q}_{Z_1}\oplus\mathbb{Q}_{Z_2}\xrightarrow{(-r_{Z_1,\{o\}},\,r_{Z_2,\{o\}})}\mathbb{Q}_{\{o\}}.\]
    Indeed, for $d=(e_1,e_2,e_3)$, we have $\partial_1d=(e_1+e_2,e_3)$ and $\partial_2d=(e_1,e_2+e_3)$. Thus the two components of $\partial^1$ in the above order are $-u_{d,2}$ and $u_{d,1}$, respectively.

    We write $i_1i_2i_3$ for the word $(i_1,i_2,i_3)$. By the same argument, we have
    \[\mathcal{L}_{321}=C_\gamma,\quad \mathcal{L}_{132}=\mathbb{Q}_{Z_1}[1],\quad \mathcal{L}_{213}=\mathbb{Q}_{Z_2}[1],\quad \mathcal{L}_{123}=\mathbb{Q}_{\{o\}}.\]
    Since $D_\gamma=2$, shifting each term by $2$ and applying $Y_\gamma$, we obtain the graded projective resolution
    \begin{equation}\label{A3 projective resolution}
        0\longrightarrow P^\mu_2(\gamma)\xrightarrow{\partial_2}P^\mu_1(\gamma)\xrightarrow{\partial_1}P^\mu_0(\gamma)\xrightarrow{Y_\gamma(\eta)}M_\mu(\gamma)\longrightarrow0.
    \end{equation}
    By Lemma \ref{differential expression}, for $f\in P^\mu_2(\gamma)$ and $(g_1,g_2)\in P^\mu_1(\gamma)$, we have
    \begin{align*}
        \partial_2(f)&=\big(-f\circ r_{Z_1,\{o\}}[2],f\circ r_{Z_2,\{o\}}[2]\big),\\
        \partial_1(g_1,g_2)&=g_1\circ r_{\mathbb{E}_\gamma,Z_1}[2]+g_2\circ r_{\mathbb{E}_\gamma,Z_2}[2].
    \end{align*}
    By the proof of Proposition \ref{contravariant equivalance} and Proposition \ref{indecomposable projective module over the face quotient}, we obtain
    \begin{align*}
        P^\mu_0(\gamma)&\cong R(\gamma)e(321),& M_\mu(\gamma)&\cong S_\mu(\gamma)\overline{e(321)},\\
        P^\mu_1(\gamma)&\cong \big(R(\gamma)e(132)\oplus R(\gamma)e(213)\big)\linp{1},\\
        P^\mu_2(\gamma)&\cong R(\gamma)e(123)\linp{2},
    \end{align*}
    where $\overline{e(321)}$ is the image of $e(321)$ in $S_\mu(\gamma)$. Under these identifications, $Y_\gamma(\eta)$ is the natural projection.

    Finally, the only nonzero proper subrepresentations of $(1,1)$ have dimension vectors $e_3$ and $e_2+e_3$. Thus $X^\mu_{321}\cong\mathbb{E}^\mu_\gamma$ and $X^\mu_{\mathbf{i}}=\varnothing$ for $\mathbf{i}\neq321$. Since $b_{321}=D_\gamma=2$ and the stabilizer of $(1,1)$ is the diagonal subgroup $\mathbb{C}^\times$ of $G_\gamma$, by (\ref{word component and equivariant cohomology}) and Lemma \ref{change of groups} (1), we have
    \[e(\mathbf{i})M_\mu(\gamma)^n\cong
    \begin{cases}
        H^n_{\mathbb{C}^\times}(\pt,\mathbb{Q}),&\mathbf{i}=321,\\
        0,&\mathbf{i}\neq321.
    \end{cases}\]
    In particular, $e(321)M_\mu(\gamma)$ is isomorphic to $\mathbb{Q}[t^2]$ as a graded $\mathbb{Q}$-vector space.
\end{example}
\section{Real Schur roots and root modules}
In this section, we apply the results of Section 4 to real Schur roots and relate our construction to the theory of cuspidal modules over KLR algebras. In symmetric affine type, we obtain graded projective resolutions of real root modules for suitable convex orders.
\subsection{Real Schur roots and exceptional representations}
In this subsection, we consider the case where $\gamma=\beta$ is a real Schur root. We will show that for any slope function $\mu$ such that the exceptional representation $M_\beta$ is $\mu$-stable, $\mathbb{E}^\mu_\beta$ coincides with the orbit of $M_\beta$. Thus the graded projective resolutions in Theorem \ref{general projective resolution} for all such $\mu$ are resolutions of the same graded left $R(\beta)$-module.

Recall the \emph{Euler form} defined on $\mathbb{Z}Q_0$ is
\[\linp{\alpha,\beta}=\sum_{i\in Q_0}\alpha_i\beta_i-\sum_{a\in Q_1}\alpha_{s(a)}\beta_{t(a)}.\]
For any $X,Y\in\mathcal{A}$, we have
\[\linp{\udv X,\udv Y}=\dim\Hom_{\mathcal{A}}(X,Y)-\dim\Ext^1_{\mathcal{A}}(X,Y),\]
since $Q$ is acyclic.
\begin{definition}
    A representation $M\in\mathcal{A}$ of $Q$ is called \emph{exceptional} if
    \[\End_\mathcal{A}(M)\cong\mathbb{C},\Ext^1_{\mathcal{A}}(M,M)=0.\]
    The first identity is called the \emph{Schur condition} and the second is called the \emph{rigidity condition}. The dimension vector of an exceptional representation of $Q$ is called a \emph{real Schur root} of $Q$.
\end{definition}
In the rest of this subsection, we will fix an exceptional representation $M_\beta$ and the corresponding real Schur root $\beta=\udv M_\beta$. By the definition, we obtain
\[\linp{\beta,\beta}=\dim\Hom_\mathcal{A}(M_\beta,M_\beta)-\dim\Ext^1_\mathcal{A}(M_\beta,M_\beta)=1.\]
\begin{lemma}
    There exists a pair of linear forms $(\Theta,\rho)$ on $\mathbb{Z}Q_0$ satisfying the conditions in Subsection 2.2 such that $M_\beta$ is $\mu$-stable, where $\mu$ is the associated slope function.
\end{lemma}
\begin{proof}
    We set
    \[\Theta(\alpha)=\linp{\beta,\alpha}-\linp{\alpha,\beta},\rho(\alpha)=\dim\alpha.\]
    Thus $\Theta(\beta)=0$ and hence $\mu(\beta)=0$. Let $0\neq U\subsetneqq M_\beta$. Let $f\in\Hom_\mathcal{A}(M_\beta,U)$. Consider the composite
    \[M_\beta\xrightarrow{f}U\hookrightarrow M_\beta.\]
    It is not invertible since $U\subsetneqq M_\beta$. Note that $\End_\mathcal{A}(M_\beta)\cong\mathbb{C}$. So the composite is $0$ and hence $f=0$. Thus we have $\Hom_{\mathcal{A}}(M_\beta,U)=0$. Now we apply the functor $\Hom_\mathcal{A}(-,M_\beta)$ to the short exact sequence $0\rightarrow U\rightarrow M_\beta\rightarrow M_\beta/U\rightarrow0$. We obtain the following exact sequence:
    \[0=\Ext^1_\mathcal{A}(M_\beta,M_\beta)\rightarrow\Ext^1_\mathcal{A}(U,M_\beta)\rightarrow\Ext^2_\mathcal{A}(M_\beta/U,M_\beta)=0.\]
    Thus $\Ext^1_\mathcal{A}(U,M_\beta)=0$. Now we have
    \[\Theta(U)=\linp{\beta,\udv U}-\linp{\udv U,\beta}=-\dim\Ext^1_\mathcal{A}(M_\beta,U)-\dim\Hom_\mathcal{A}(U,M_\beta)<0,\]
    and hence $\mu(U)<0$. That proves that $M_\beta$ is $\mu$-stable.
\end{proof}
\begin{lemma}\label{real Schur root single orbit}
    For any slope function $\mu$ such that $M_\beta$ is $\mu$-stable, $\mathbb{E}^\mu_\beta=G_\beta M_\beta$ is a single $G_\beta$-orbit.
\end{lemma}
\begin{proof}
    Let $N\in\mathbb{E}^\mu_\beta$. Since
    \[\dim\Hom_\mathcal{A}(M_\beta,N)=\linp{\beta,\beta}+\dim\Ext^1_\mathcal{A}(M_\beta,N)\geqslant1,\]
    we can pick a nonzero morphism $f:M_\beta\rightarrow N$. By Lemma \ref{semistable objects of a fixed slope} (1), $M_\beta$ is a simple object in $\mathcal{A}_\mu(\mu(\beta))$. Since $N$ also belongs to this abelian subcategory, $f$ is a monomorphism. Thus $f$ is an isomorphism since $\udv M_\beta=\udv N$.
\end{proof}
Set $\mathcal{O}_\beta=G_\beta M_\beta$. By Lemma \ref{real Schur root single orbit}, we have $\mathbb{E}^\mu_\beta=\mathcal{O}_\beta$ whenever $M_\beta$ is $\mu$-stable. Let $j_\beta:\mathcal{O}_\beta\hookrightarrow\mathbb{E}_\beta$ be the open embedding and set
\[M(\beta)=Y_\beta(j_{\beta,!}\mathbb{Q}_{\mathcal{O}_\beta}[D_\beta])\in\mathcal{A}_\beta.\]
\begin{theorem}\label{projective resolution for a real Schur root}
    Let $\mu$ be a slope function such that $M_\beta$ is $\mu$-stable. Then $M_\mu(\beta)=M(\beta)$ and (\ref{projective resolution}) with $\gamma=\beta$ is a graded projective resolution of $M(\beta)$ over $R(\beta)$. In particular, if $\dim\beta=1$, then $M(\beta)\cong Y_\beta(C_\beta)$.

    Moreover, $M(\beta)$ is a nonzero indecomposable graded projective left $S_\mu(\beta)$-module and we have
    \[M(\beta)\cong S_\mu(\beta)\otimes_{R(\beta)}Y_\beta(C_\beta).\]
\end{theorem}
\begin{proof}
    By Lemma \ref{real Schur root single orbit}, we have $\mathcal{S}_{\mu,\beta}=j_{\beta,!}\mathbb{Q}_{\mathcal{O}_\beta}[D_\beta]$ and hence $M_\mu(\beta)=M(\beta)$. Now the first assertion follows from Theorem \ref{general projective resolution}. If $\dim\beta=1$, then $Y_\beta(\eta):P^\mu_0(\beta)=Y_\beta(C_\beta)\rightarrow M(\beta)$ is an isomorphism. The last assertion follows from Proposition \ref{indecomposable projective module over the face quotient} since $\mathcal{O}_\beta\neq\varnothing$.
\end{proof}
\subsection{Real root modules in affine type}\label{real root modules in affine type}
In this subsection, we relate Theorem \ref{projective resolution for a real Schur root} to the theory of cuspidal modules over KLR algebras. In symmetric affine type, we identify $M(\beta)$ with the real root module $\Delta(\beta)$ for a suitable convex order. Thus $P^\mu_\bullet(\beta)$ gives a graded projective resolution of $\Delta(\beta)$ over $R(\beta)$ whenever $M_\beta$ is $\mu$-stable.

Assume that the underlying graph of $Q$ is of affine type and let $\Phi^+$ be the set of positive roots. We first recall the notions of a face, a convex order and a cuspidal module. For any $A\subseteq\Phi^+$, we denote by $\mathbb{R}_{\geqslant0}A$ the set of all finite linear combinations of elements of $A$ with nonnegative real coefficients.
\begin{definition}[{\cite[Definition 2.1]{MT2017}}]\label{face}
    A decomposition $\Phi^+=F^-\sqcup F\sqcup F^+$ is called a \emph{face} if for any $x\in\mathbb{R}_{\geqslant0}F$, we have
    \[0\neq y\in\mathbb{R}_{\geqslant0}F^\pm\implies x+y\notin\mathbb{R}_{\geqslant0}(F^\mp\cup F).\]
    We usually denote the face simply by $F$.
\end{definition}
\begin{definition}[{\cite[Definition 2.3]{MT2017}}]\label{convex order}
    Let $\preceq$ be a total preorder on $\Phi^+$. We write $\alpha\prec\alpha'$ if $\alpha\preceq\alpha'$ and $\alpha'\npreceq\alpha$. For any $\alpha\in\Phi^+$, set
    \begin{align*}
        F^-&=\{\alpha'\in\Phi^+\mid\alpha'\prec\alpha\},\\
        F&=\{\alpha'\in\Phi^+\mid\alpha'\preceq\alpha\preceq\alpha'\},\\
        F^+&=\{\alpha'\in\Phi^+\mid\alpha\prec\alpha'\}.
    \end{align*}
    We call $\preceq$ a \emph{convex order} if
    \begin{itemize}
        \item its restriction to the set of positive real roots is a total order;
        \item the above decomposition is a face for any $\alpha\in\Phi^+$.
    \end{itemize}
    In this case, we call $F$ the face \emph{containing} $\alpha$.
\end{definition}
In particular, for any $\alpha,\alpha'\in\Phi^+$ such that $\alpha+\alpha'\in\Phi^+$, we have
\[\alpha\preceq\alpha'\implies\alpha\preceq\alpha+\alpha'\preceq\alpha'.\]
See also \cite[Definition~3.1 and Theorem~3.2]{McN2017}.
\begin{definition}[{\cite[\S2.3]{MT2017}}]\label{cuspidal module}
    Let $F$ be a face and $0\neq\gamma\in\mathbb{N}Q_0\cap\mathbb{R}_{\geqslant0}F$. A finitely generated graded left $R(\gamma)$-module $N$ is said to be \emph{cuspidal} with respect to $F$ if for any $0<\lambda<\gamma$ such that $\Res_{\lambda,\gamma-\lambda}N\neq0$, we have
    \[\lambda\in\mathbb{R}_{\geqslant0}(F^-\cup F),\qquad\gamma-\lambda\in\mathbb{R}_{\geqslant0}(F^+\cup F).\]
\end{definition}
As in Subsection 5.1, fix an exceptional representation $M_\beta$ of dimension vector $\beta$. Since $M_\beta$ is indecomposable and $\linp{\beta,\beta}=1$, $\beta$ is a positive real root by \cite[\S2.3]{DW2011}.

Take $\rho(\alpha)=\dim\alpha$ and $\Theta(\alpha)=\linp{\beta,\alpha}-\linp{\alpha,\beta}$. We have seen that $M_\beta$ is stable with respect to $\nu=\Theta/\rho$. Since the inequalities
\[\nu(U)<\nu(\beta),\qquad 0\neq U\subsetneqq M_\beta,\]
involve only finitely many dimension vectors, they still hold under a sufficiently small perturbation of $\Theta$. Avoiding countably many proper hyperplanes, we may thus assume that $\nu(\alpha)\neq\nu(\alpha')$ for any nonproportional $\alpha,\alpha'\in\Phi^+$. We continue to denote the perturbed linear form and the corresponding slope function by $\Theta$ and $\nu$, respectively. Set
\[\alpha\preceq\alpha'\iff\nu(\alpha)\leqslant\nu(\alpha').\]
For any $\alpha\in\Phi^+$, set $c_\alpha=\Theta-\nu(\alpha)\rho$. Since
\[c_\alpha(\alpha')=\rho(\alpha')(\nu(\alpha')-\nu(\alpha)),\qquad\alpha'\in\Phi^+,\]
$c_\alpha$ is negative on $F^-$, zero on $F$ and positive on $F^+$ in the notation of Definition \ref{convex order}. Thus $\Phi^+=F^-\sqcup F\sqcup F^+$ is a face. Since each positive real root is the only positive root on its ray, $\preceq$ is a convex order and the face containing $\beta$ is $\{\beta\}$.

The following lemma follows from \cite[Lemma~2.17]{MT2017} and Lemma \ref{equivalent conditions}.
\begin{lemma}
    Let $N\in\mathcal{A}_\beta$. The following are equivalent.
    \begin{enumerate}
        \item $N$ is cuspidal with respect to $\{\beta\}$.
        \item $\Res_{\lambda,\beta-\lambda}N=0$ whenever $0<\lambda<\beta$ with $c_\beta(\lambda)>0$.
        \item $I_\nu(\beta)N=0$.
    \end{enumerate}
\end{lemma}
Thus we identify the category of cuspidal $R(\beta)$-modules for this face with $S_\nu(\beta)-\grmod$. That is the reason why $S_\nu(\beta)$ is called the face quotient algebra. By \cite[Corollary~2.20 and Definition~2.21]{MT2017}, there exists a unique self-dual simple cuspidal $R(\beta)$-module $L(\beta)$ up to isomorphism. Its graded projective cover in $S_\nu(\beta)-\grmod$ is called the \emph{real root module} and is denoted by $\Delta(\beta)$. For the order defined by $\nu$, this is the category of semicuspidal modules of weight $\beta$ in \cite[Definition 8.1 and Lemma 12.1]{McN2017}. See \cite[\S 2.3]{MT2017} and \cite[Theorem 2.4 and Corollary 2.12]{TW2016}.

Let $m=\dim\beta$ and let $x_1,\dots,x_m$ be the dot generators of $R(\beta)$. By the defining relations, 
\[z=\dfrac{1}{m}\sum_{r=1}^m x_r\] 
is a central element of degree $2$.
\begin{lemma}\label{word component for a real Schur root}
    The graded module $M(\beta)$ is free of finite rank over $\mathbb{Q}[z]$. For any word $\mathbf{i}$ of weight $\beta$ and any $n\in\mathbb{Z}$, we have
    \[\big(e(\mathbf{i})(M(\beta)/zM(\beta))\big)^n\cong H^{n+b_{\mathbf{i}}-D_\beta}(\mathcal{F}_{d_{\mathbf{i}}}(M_\beta),\mathbb{Q}).\]
    Moreover, if $\mathcal{F}_{d_{\mathbf{i}}}(M_\beta)\neq\varnothing$, then it is smooth and projective of dimension $b_{\mathbf{i}}-D_\beta$.
\end{lemma}
\begin{proof}
    By Lemma \ref{real Schur root single orbit}, $\mathbb{E}^\nu_\beta=\mathcal{O}_\beta$. Since $\Aut_\mathcal{A}(M_\beta)=\mathbb{C}^\times$ acts trivially on $\mathcal{F}_{d_{\mathbf{i}}}(M_\beta)$, we have
    \[X^\nu_{\mathbf{i}}\cong G_\beta\times_{\mathbb{C}^\times}\mathcal{F}_{d_{\mathbf{i}}}(M_\beta)\cong\mathcal{O}_\beta\times\mathcal{F}_{d_{\mathbf{i}}}(M_\beta).\]
    Now $X^\nu_{\mathbf{i}}$ is open in $\widetilde{\mathcal{F}}_{d_{\mathbf{i}}}$, which is smooth and irreducible of dimension $b_{\mathbf{i}}$ by Lemma \ref{projections of flag varieties} (2). Hence any nonempty $\mathcal{F}_{d_{\mathbf{i}}}(M_\beta)$ is smooth of dimension $b_{\mathbf{i}}-\dim\mathcal{O}_\beta=b_{\mathbf{i}}-D_\beta$. It is projective since it is closed in $\Fl_{d_{\mathbf{i}}}(V_\beta)$.

    By Theorem \ref{projective resolution for a real Schur root}, (\ref{word component and equivariant cohomology}), Lemma \ref{change of groups} (1) and Lemma \ref{equivariant cohomology of a torus} (2), we have
    \begin{align*}
        e(\mathbf{i})M(\beta)^n&\cong H^{n+b_{\mathbf{i}}-D_\beta}_{\mathbb{C}^\times}(\mathcal{F}_{d_{\mathbf{i}}}(M_\beta),\mathbb{Q})\\
        &\cong\bigoplus_{a\geqslant0}H^{n+b_{\mathbf{i}}-D_\beta-2a}(\mathcal{F}_{d_{\mathbf{i}}}(M_\beta),\mathbb{Q})\otimes_{\mathbb{Q}}\mathbb{Q}t^a,
    \end{align*}
    where $t$ is the first $\mathbb{C}^\times$-equivariant Chern class of the standard character. Let $\mathscr{L}_r$ be the line bundle on $\mathcal{F}_{d_{\mathbf{i}}}(M_\beta)$ with fiber $U_r/U_{r-1}$ at $U_\bullet$. By \cite[\S2.14 and Theorem~3.6]{VV2011}, $x_re(\mathbf{i})$ is induced by the first equivariant Chern class of the $r$-th quotient line bundle on $\widetilde{\mathcal{F}}_{d_{\mathbf{i}}}$. Thus, by the naturality of (\ref{word component and equivariant cohomology}), $x_r$ acts under the above isomorphisms by cup product with
    \[c_1^{\mathbb{C}^\times}(\mathscr{L}_r)=c_1(\mathscr{L}_r)+t.\]
    For ordinary Chern classes, 
    \[\sum_{r=1}^m c_1(\mathscr{L}_r)=c_1(\det V_\beta)=0\]
    since $\det V_\beta$ gives a constant line bundle. Thus $z$ acts by multiplication by $t$ and the assertions follow.
\end{proof}
\begin{theorem}\label{affine real root module}
    For the above convex order, we have
    \[M(\beta)\cong\Delta(\beta),\qquad M(\beta)/zM(\beta)\cong L(\beta)\]
    in $\mathcal{A}_\beta$. In particular, for any slope function $\mu$ such that $M_\beta$ is $\mu$-stable, we have
    \[\Delta(\beta)\cong S_\mu(\beta)\otimes_{R(\beta)}Y_\beta(C_\beta),\]
    and (\ref{projective resolution}) with $\gamma=\beta$ gives a graded projective resolution of $\Delta(\beta)$ over $R(\beta)$ of length at most $\dim\beta-1$.
\end{theorem}
\begin{proof}
    By \cite[Theorem~18.3 and Corollary~18.4]{McN2017}, we have a graded Morita equivalence
    \begin{align*}
        S_\nu(\beta)-\grmod&\xrightarrow{\sim}\mathbb{Q}[u]-\grmod\\
        \Delta(\beta)&\mapsto\mathbb{Q}[u]\\
        L(\beta)&\mapsto\mathbb{Q}[u]/(u),
    \end{align*}
    where $\deg u=2$. Since $M(\beta)$ is a nonzero indecomposable graded projective $S_\nu(\beta)$-module by Theorem \ref{projective resolution for a real Schur root}, we have
    \[M(\beta)\cong\Delta(\beta)\linp{a}\]
    for some $a\in\mathbb{Z}$. By Lemma \ref{word component for a real Schur root}, the action of $z$ is nonzero of degree $2$. Thus it corresponds to multiplication by a nonzero scalar multiple of $u$. Hence
    \[M(\beta)/zM(\beta)\cong L(\beta)\linp{a}.\]

    By Lemma \ref{word component for a real Schur root} and Poincar\'e duality, for any word $\mathbf{i}$ of weight $\beta$, we have
    \[\dim e(\mathbf{i})L(\beta)^{n-a}=\dim H^{n+b_{\mathbf{i}}-D_\beta}(\mathcal{F}_{d_{\mathbf{i}}}(M_\beta),\mathbb{Q})=\dim e(\mathbf{i})L(\beta)^{-n-a}.\]
    Taking the sum over all $\mathbf{i}$ and using the self-duality of $L(\beta)$, we obtain
    \[\dim L(\beta)^{n-a}=\dim L(\beta)^{-n-a}=\dim L(\beta)^{n+a},\qquad n\in\mathbb{Z}.\]
    Thus $a=0$ since $L(\beta)$ is nonzero and finite-dimensional. Now the last assertion follows by applying Theorem \ref{projective resolution for a real Schur root} to $\mu$.
\end{proof}
By Lemma \ref{word component for a real Schur root} and Theorem \ref{affine real root module}, for any word $\mathbf{i}$ of weight $\beta$, we have
\begin{equation}\label{graded dimension of a real root module}
    \begin{aligned}
        (1-v^2)\sum_{n\in\mathbb{Z}}v^n\dim e(\mathbf{i})\Delta(\beta)^n
        &=\sum_{n\in\mathbb{Z}}v^n\dim e(\mathbf{i})L(\beta)^n\\
        &=v^{D_\beta-b_{\mathbf{i}}}\sum_{k\geqslant0}v^k\dim H^k(\mathcal{F}_{d_{\mathbf{i}}}(M_\beta),\mathbb{Q}).
    \end{aligned}
\end{equation}

Note that the graded projective cover of $L(\beta)$ over $R(\beta)$ is given by the composite
\[Y_\beta(C_\beta)\xrightarrow{Y_\beta(\eta)}M(\beta)\twoheadrightarrow M(\beta)/zM(\beta)\cong L(\beta).\]
Indeed, $C_\beta$ is a simple perverse sheaf. Thus $Y_\beta(C_\beta)$ is graded projective with endomorphism ring $\mathbb{Q}$ in $\mathcal{A}_\beta$ by Proposition \ref{contravariant equivalance}. In the cuspidal category, the projective cover is obtained by applying $S_\nu(\beta)\otimes_{R(\beta)}-$ to the above map.

Taking $\mu=\nu$ in the following corollary, we recover \cite[Theorem~18.1]{McN2017} for $\Delta(\beta)$.
\begin{corollary}\label{vanishing for an affine real root module}
    Let $\mu$ be a slope function such that $M_\beta$ is $\mu$-stable and $N\in S_\mu(\beta)-\grmod$. Then
    \[\Ext^p_{\mathcal{A}_\beta}(\Delta(\beta),N)=0,\qquad p\geqslant1.\]
\end{corollary}
\begin{proof}
    Let $p\geqslant1$ and $f\in\Hom_{\mathcal{A}_\beta}(P^\mu_p(\beta),N)$. By Proposition \ref{action of the face ideal} (2), we have
    \[f(P^\mu_p(\beta))=f(I_\mu(\beta)P^\mu_p(\beta))=I_\mu(\beta)f(P^\mu_p(\beta))=0.\]
    Now apply $\Hom_{\mathcal{A}_\beta}(-,N)$ to the resolution in Theorem \ref{affine real root module}.
\end{proof}
Finally, we interpret (\ref{alternative sum}) in terms of the PBW root vector $E_\beta$ for the above convex order. We follow \cite[\S\S4--5]{McN2017} with $q=v$ and $\theta_i=F_i$. We regard $E_\beta$ as an element of the graded dual of the integral form of $U^-$ over $\mathbb{Z}((v))$ via Lusztig's bilinear form. In the same space, $[N]$ is given by the graded composition multiplicities of $N\in\mathcal{A}_\beta$, with $[N\linp{1}]=v[N]$.
\begin{corollary}\label{PBW root vector and Reineke complex}
    Let $\mu$ be any slope function such that $M_\beta$ is $\mu$-stable. Then
    \[E_\beta=\sum_{p=0}^{m-1}(-1)^p[P^\mu_p(\beta)]=\sum_{b\in\mathcal{B}_\beta}\left(\sum_{p=0}^{m-1}\sum_{a\in\mathbb{Z}}(-1)^pm^p_{b,a}v^a\right)[P_b].\]
\end{corollary}
\begin{proof}
    By \cite[Theorem~18.2]{McN2017}, $E_\beta=[\Delta(\beta)]$. Thus the first equality follows from Theorem \ref{affine real root module}. The second follows from (\ref{alternative sum}) since $P^\mu_p(\beta)=Y_\beta(\mathcal{K}^p_\mu(\beta))$ and $Y_\beta(\IC_b[a])\cong P_b\linp{a}$.
\end{proof}
For any $b\in\mathcal{B}_\beta$, let $G_b=[P_b]$ be the canonical basis element corresponding to $\IC_b$ and $G_b^*$ the corresponding dual canonical basis element. The following theorem gives the connection between the canonical basis and the its dual basis.
\begin{theorem}\label{dual canonical basis and Reineke complex}
    Let $b_\beta\in\mathcal{B}_\beta$ be such that $\IC_{b_\beta}\cong C_\beta$. Then for any slope function $\mu$ such that $M_\beta$ is $\mu$-stable, we have
    \[G_{b_\beta}^*=(1-v^2)\sum_{b\in\mathcal{B}_\beta}\left(\sum_{p=0}^{m-1}\sum_{a\in\mathbb{Z}}(-1)^pm^p_{b,a}v^a\right)G_b.\]
\end{theorem}
\begin{proof}
    Since $P_{b_\beta}\cong Y_\beta(C_\beta)$ is the graded projective cover of $L(\beta)$ over $R(\beta)$, by \cite[\S7 and Theorem~9.1]{McN2017}, we have
    \[G_{b_\beta}^*=[L(\beta)]=E_\beta^*=(1-v^2)E_\beta.\]
    Now the assertion follows from Corollary \ref{PBW root vector and Reineke complex}.
\end{proof}
Theorem \ref{affine real root module} applies to preprojective, preinjective and regular exceptional representations. We will see in Corollary \ref{minimal projective resolution for a real Schur root} that all slope functions $\mu$ for which $M_\beta$ is $\mu$-stable give isomorphic minimal graded projective resolutions of $\Delta(\beta)$.
\section{Comparison for different slope functions}
Fix $0\neq\gamma\in\mathbb{N}Q_0$. In this section, we compare the graded projective resolutions in Theorem \ref{general projective resolution} for different slope functions. We will show that $\mathbb{E}^\mu_\gamma\subseteq\mathbb{E}^\nu_\gamma$ if and only if there exists a surjective homomorphism of graded left $R(\gamma)$-modules from $M_\nu(\gamma)$ to $M_\mu(\gamma)$. We will also compare the corresponding chain complexes and determine when their minimal complexes are isomorphic.
\subsection{Destabilizing dimension vectors and walls}
Let $\mu$ be a slope function. A dimension vector $0<\alpha<\gamma$ is called \emph{$\mu$-destabilizing} with respect to $\gamma$ if $\mu(\alpha)>\mu(\gamma)$. We set
\[B_\mu(\gamma)=\{\alpha\in\mathbb{N}Q_0\mid 0<\alpha<\gamma,\ \mu(\alpha)>\mu(\gamma)\}.\]
For any ordered factorization $d=(\gamma^1,\dots,\gamma^s)$ of $\gamma$, by (\ref{destabilizing condition}), we have
\[d\in\mathscr{D}_\mu(\gamma)\iff\gamma^1+\dots+\gamma^r\in B_\mu(\gamma)\text{ for any }1\leqslant r<s.\]
Let $\nu$ be another slope function. Thus $B_\nu(\gamma)\subseteq B_\mu(\gamma)$ implies that $\mathscr{D}_\nu(\gamma)\subseteq\mathscr{D}_\mu(\gamma)$. In particular,
\[B_\mu(\gamma)=B_\nu(\gamma)\implies\mathcal{I}^\bullet_\mu(\gamma)=\mathcal{I}^\bullet_\nu(\gamma)\implies P^\mu_\bullet(\gamma)=P^\nu_\bullet(\gamma).\]
On the other hand, we have
\[\mathbb{E}^\mu_\gamma=\mathbb{E}^\nu_\gamma\implies\mathcal{S}_{\mu,\gamma}=\mathcal{S}_{\nu,\gamma}\implies M_\mu(\gamma)=M_\nu(\gamma).\]
\begin{lemma}\label{include}
    If $B_\nu(\gamma)\subseteq B_\mu(\gamma)$, then $\mathbb{E}^\mu_\gamma\subseteq\mathbb{E}^\nu_\gamma$.
\end{lemma}
\begin{proof}
    Note that for any $M\in\mathbb{E}_\gamma$, $M\in\mathbb{E}^\mu_\gamma$ if and only if for any nonzero proper subobject $U$ of $M$, $\udv U\notin B_\mu(\gamma)$. Now pick any $M\in\mathbb{E}^\mu_\gamma$ together with a nonzero proper subobject $U$. We have $\udv U\notin B_\mu(\gamma)$, and hence $\udv U\notin B_\nu(\gamma)$. Thus $M\in\mathbb{E}^\nu_\gamma$.
\end{proof}
It follows that if $B_\mu(\gamma)=B_\nu(\gamma)$, then $\mathbb{E}^\mu_\gamma=\mathbb{E}^\nu_\gamma$ and the two graded projective resolutions in Theorem \ref{general projective resolution} coincide. We now consider how $B_\mu(\gamma)$ changes when $\mu$ varies.

Define
\[\gamma^\perp=\{c\in\Hom_{\mathbb{Z}}(\mathbb{Z}Q_0,\mathbb{R})|c(\gamma)=0\}.\]
\begin{definition}
    Let $0<\alpha<\gamma$ with $\alpha\notin\mathbb{Q}\gamma$. We define the \emph{wall} corresponding to $\alpha$ with respect to $\gamma$ to be
    \[H_{\alpha,\gamma}=\{c\in\gamma^\perp|c(\alpha)=0\}=\gamma^\perp\cap\alpha^\perp.\]
    It is a codimension-$1$ linear subspace of $\gamma^\perp$.
\end{definition}
We write $c^\mu_\gamma$ for the linear form $c_\gamma$ in the proof of Lemma \ref{least element}. Since $c^\mu_\gamma(\gamma)=0$, for any $0<\alpha<\gamma$, we have
\begin{align*}
    \alpha\in B_\mu(\gamma)&\iff c^\mu_\gamma(\alpha)>0,\\
    \gamma-\alpha\in B_\mu(\gamma)&\iff c^\mu_\gamma(\alpha)<0.
\end{align*}
In particular, if $\alpha\in\mathbb{Q}\gamma$, then neither $\alpha$ nor $\gamma-\alpha$ belongs to $B_\mu(\gamma)$. A connected component of
\[\gamma^\perp-\bigcup_{\substack{0<\alpha<\gamma\\\alpha\notin\mathbb{Q}\gamma}}H_{\alpha,\gamma}\]
is called a \emph{chamber}. Thus we obtain the following lemma.
\begin{lemma}\label{wall-crossing}
    We have $B_\mu(\gamma)=B_\nu(\gamma)$ if and only if
    \[\operatorname{sgn}c^\mu_\gamma(\alpha)=\operatorname{sgn}c^\nu_\gamma(\alpha)\qquad\text{for any }0<\alpha<\gamma.\]
    In particular, $B_\mu(\gamma)$ is constant as $c^\mu_\gamma$ varies in a chamber.
\end{lemma}
Suppose that $c^{\mu_-}_\gamma$ and $c^{\mu_+}_\gamma$ lie in two adjacent chambers and that $c^{\mu_0}_\gamma$ lies in their common boundary on the wall $H_{\alpha,\gamma}$ and on no other distinct wall. Note that we may have $H_{\lambda,\gamma}=H_{\alpha,\gamma}$ even if $\lambda\notin\{\alpha,\gamma-\alpha\}$. For any $0<\lambda<\gamma$ with $c^{\mu_0}_\gamma(\lambda)\neq0$, the three linear forms have the same sign on $\lambda$. Thus
\[B_{\mu_\pm}(\gamma)=B_{\mu_0}(\gamma)\sqcup\{\lambda\in\mathbb{N}Q_0\mid 0<\lambda<\gamma,\ c^{\mu_0}_\gamma(\lambda)=0,\ c^{\mu_\pm}_\gamma(\lambda)>0\}.\]
In particular, $B_{\mu_0}(\gamma)\subseteq B_{\mu_\pm}(\gamma)$ and hence $\mathbb{E}^{\mu_\pm}_\gamma\subseteq\mathbb{E}^{\mu_0}_\gamma$ by Lemma \ref{include}.
\begin{proposition}\label{projection of Reineke complexes}
    Let $\mu,\nu$ be two slope functions such that $B_\nu(\gamma)\subseteq B_\mu(\gamma)$. Then the projection
    \begin{align*}
        F_{\mu,\nu}:\mathcal{I}^\bullet_\mu(\gamma)&\rightarrow\mathcal{I}^\bullet_\nu(\gamma)\\
        (s_d)_{d\in\mathscr{D}_\mu(\gamma)}&\mapsto(s_d)_{d\in\mathscr{D}_\nu(\gamma)}
    \end{align*}
    is a morphism of complexes. Shifting each term by $D_\gamma$ and applying $Y_\gamma$, we obtain a short exact sequence of chain complexes
    \[0\rightarrow P^\nu_\bullet(\gamma)\rightarrow P^\mu_\bullet(\gamma)\rightarrow P^\mu_\bullet(\gamma)/P^\nu_\bullet(\gamma)\rightarrow0\]
    which splits in each degree. Moreover, let $Z=\mathbb{E}^\nu_\gamma-\mathbb{E}^\mu_\gamma$ and $k:Z\hookrightarrow\mathbb{E}_\gamma$ be the embedding. We have the following distinguished triangle.
    \begin{equation}\label{triangle from difference}
        \mathcal{S}_{\mu,\gamma}\rightarrow\mathcal{S}_{\nu,\gamma}\rightarrow k_!\mathbb{Q}_Z[D_\gamma]\rightarrow\mathcal{S}_{\mu,\gamma}[1].
    \end{equation}
\end{proposition}
\begin{proof}
    For any $d\in\mathscr{D}_\nu(\gamma)$ and $1\leqslant r<\ell(d)$, we have $\partial_rd\in\mathscr{D}_\nu(\gamma)$. Thus by Definition \ref{Reineke complex}, $F_{\mu,\nu}$ commutes with the differentials. Since each $F^p_{\mu,\nu}$ is the projection onto a direct summand, $Y_\gamma(F^p_{\mu,\nu}[D_\gamma])$ is the corresponding inclusion and
    \[(P^\mu_\bullet(\gamma)/P^\nu_\bullet(\gamma))_p=\bigoplus_{\substack{d\in\mathscr{D}_\mu(\gamma)-\mathscr{D}_\nu(\gamma)\\\ell(d)=p+1}}Y_\gamma(K_d[D_\gamma]).\]

    The same projection gives a morphism of the double complexes in Subsection 3.3. By Lemma \ref{include}, we have $\mathbb{E}^\mu_\gamma\subseteq\mathbb{E}^\nu_\gamma$. As in the proof of Theorem \ref{categorification of Reineke inversion}, only the zeroth column remains in both double complexes on $\mathbb{E}^\mu_\gamma$, and the projection is the identity on this column. Thus by adjunction, $\Tot(F_{\mu,\nu})[D_\gamma]$ is identified with the natural morphism $\mathcal{S}_{\mu,\gamma}\rightarrow\mathcal{S}_{\nu,\gamma}$.

    Applying $j_{\nu,\gamma,!}$ to the localization triangle for $\mathbb{Q}_{\mathbb{E}^\nu_\gamma}[D_\gamma]$ with respect to the open subvariety $\mathbb{E}^\mu_\gamma$ and its closed complement $Z$, we obtain (\ref{triangle from difference}).
\end{proof}
For $\mu_\pm$ and $\mu_0$ as above, we obtain the following morphisms.
\begin{gather*}
    \mathcal{S}_{\mu_-,\gamma}\longrightarrow\mathcal{S}_{\mu_0,\gamma}\longleftarrow\mathcal{S}_{\mu_+,\gamma},\\
    P_\bullet^{\mu_-}(\gamma)\longleftarrow P_\bullet^{\mu_0}(\gamma)\longrightarrow P_\bullet^{\mu_+}(\gamma).
\end{gather*}
\subsection{Comparison of the graded projective resolutions}
By Proposition \ref{projection of Reineke complexes}, if $B_\nu(\gamma)\subseteq B_\mu(\gamma)$, then we have a monomorphism of chain complexes $P^\nu_\bullet(\gamma)\hookrightarrow P^\mu_\bullet(\gamma)$. In this subsection, we only assume that $\mathbb{E}^\mu_\gamma\subseteq\mathbb{E}^\nu_\gamma$. We will show that the natural homomorphism $M_\nu(\gamma)\rightarrow M_\mu(\gamma)$ is surjective and lifts to a morphism of chain complexes which is the identity in degree zero.

Let $\mathbf{i}=(i_1,\dots,i_m)$ be a word on $Q_0$ of weight $\gamma$.
\begin{lemma}\label{nonzero word components}
    The following are equivalent.
    \begin{enumerate}
        \item $X^\mu_{\mathbf{i}}\neq\varnothing$.
        \item $e(\mathbf{i})M_\mu(\gamma)\neq0$.
        \item $e(\mathbf{i})M_\mu(\gamma)^{D_\gamma-b_{\mathbf{i}}}\cong\mathbb{Q}$ as $\mathbb{Q}$-vector spaces.
    \end{enumerate}
\end{lemma}
\begin{proof}
    By (\ref{word component and equivariant cohomology}), (2) implies (1). Suppose that $X^\mu_{\mathbf{i}}\neq\varnothing$. By Lemma \ref{projections of flag varieties} (2), $\widetilde{\mathcal{F}}_{d_{\mathbf{i}}}$ is a vector bundle over $\Fl_{d_{\mathbf{i}}}(V_\gamma)$ and hence is irreducible. Thus its nonempty open subvariety $X^\mu_{\mathbf{i}}$ is connected. Taking $n=D_\gamma-b_{\mathbf{i}}$ in (\ref{word component and equivariant cohomology}), we have
    \[e(\mathbf{i})M_\mu(\gamma)^{D_\gamma-b_{\mathbf{i}}}\cong H^0_{G_\gamma}(X^\mu_{\mathbf{i}},\mathbb{Q})\cong\mathbb{Q}.\]
    Thus (1) implies (3). Clearly, (3) implies (2).
\end{proof}
\begin{lemma}\label{semistability and composition series}
    Let $M\in\mathbb{E}_\gamma$. Then $M\in\mathbb{E}^\mu_\gamma$ if and only if
    \[e(\mathbf{i})M_\mu(\gamma)^{D_\gamma-b_{\mathbf{i}}}\neq0\]
    for any word $\mathbf{i}$ on $Q_0$ of weight $\gamma$ such that $\mathcal{F}_{d_{\mathbf{i}}}(M)\neq\varnothing$.
\end{lemma}
\begin{proof}
    If $M\in\mathbb{E}^\mu_\gamma$ and $\mathcal{F}_{d_{\mathbf{i}}}(M)\neq\varnothing$, then $X^\mu_{\mathbf{i}}\neq\varnothing$. The necessity follows from Lemma \ref{nonzero word components}.

    Conversely, suppose that the above condition holds and that $M$ is $\mu$-unstable. Pick a nonzero proper subobject $U$ of $M$ such that $\udv U\in B_\mu(\gamma)$. Taking composition series of $U$ and $M/U$ in $\mathcal{A}$, we obtain a composition series of $M$
    \[0=U_0\subsetneqq U_1\subsetneqq\dots\subsetneqq U_k=U\subsetneqq\dots\subsetneqq U_m=M.\]
    Since $Q$ is acyclic, we can write $\udv(U_r/U_{r-1})=e_{i_r}$ for any $1\leqslant r\leqslant m$. Set $\mathbf{i}=(i_1,\dots,i_m)$. Then $\mathcal{F}_{d_{\mathbf{i}}}(M)\neq\varnothing$. On the other hand, for any $(N,V_\bullet)\in\widetilde{\mathcal{F}}_{d_{\mathbf{i}}}$, we have
    \[\udv V_k=e_{i_1}+\dots+e_{i_k}=\udv U\in B_\mu(\gamma).\]
    Thus $N$ is $\mu$-unstable and hence $X^\mu_{\mathbf{i}}=\varnothing$. By Lemma \ref{nonzero word components}, we have $e(\mathbf{i})M_\mu(\gamma)=0$, a contradiction.
\end{proof}
In particular, by Lemmas \ref{nonzero word components} and \ref{semistability and composition series}, we have
\[\mathbb{E}_\gamma-\mathbb{E}^\mu_\gamma=\bigcup_{\substack{\mathbf{i}\text{ of weight }\gamma\\e(\mathbf{i})M_\mu(\gamma)=0}}q_{d_{\mathbf{i}}}(\widetilde{\mathcal{F}}_{d_{\mathbf{i}}}).\]
Let $\eta_\mu:\mathcal{S}_{\mu,\gamma}\rightarrow C_\gamma$ be the counit of $(j_{\mu,\gamma,!},j_{\mu,\gamma}^*)$ at $C_\gamma$ and similarly for $\nu$. Recall that $P^\mu_0(\gamma)=P^\nu_0(\gamma)=Y_\gamma(C_\gamma)$.
\begin{lemma}\label{inclusion of semistable loci}
    Let $\mu,\nu$ be two slope functions. The following are equivalent.
    \begin{enumerate}
        \item $\mathbb{E}^\mu_\gamma\subseteq\mathbb{E}^\nu_\gamma$.
        \item For any word $\mathbf{i}$ on $Q_0$ of weight $\gamma$, we have
        \[e(\mathbf{i})M_\mu(\gamma)\neq0\implies e(\mathbf{i})M_\nu(\gamma)\neq0.\]
        \item There exists a surjective homomorphism of graded left $R(\gamma)$-modules from $M_\nu(\gamma)$ to $M_\mu(\gamma)$.
    \end{enumerate}
    If (1) holds, then the natural morphism $\mathcal{S}_{\mu,\gamma}\rightarrow\mathcal{S}_{\nu,\gamma}$ induces such a surjective homomorphism.
\end{lemma}
\begin{proof}
    (1)$\implies$(3). By extension by zero, the composition of the natural morphisms
    \[\mathcal{S}_{\mu,\gamma}\longrightarrow\mathcal{S}_{\nu,\gamma}\xrightarrow{\eta_\nu}C_\gamma\]
    is $\eta_\mu$. Applying $Y_\gamma$, we obtain the following commutative diagram.
    \[\begin{tikzcd}[column sep=large]
        P^\nu_0(\gamma)\arrow[r,two heads,"Y_\gamma(\eta_\nu)"]\arrow[d,equal]&M_\nu(\gamma)\arrow[d]\\
        P^\mu_0(\gamma)\arrow[r,two heads,"Y_\gamma(\eta_\mu)"']&M_\mu(\gamma).
    \end{tikzcd}\]
    By Theorem \ref{general projective resolution}, both horizontal maps are surjective. Thus the right vertical map is also surjective.

    (3)$\implies$(2). For any word $\mathbf{i}$ of weight $\gamma$, the surjective homomorphism in (3) induces a surjective map $e(\mathbf{i})M_\nu(\gamma)\rightarrow e(\mathbf{i})M_\mu(\gamma)$.

    (2)$\implies$(1). Let $M\in\mathbb{E}^\mu_\gamma$. For any word $\mathbf{i}$ of weight $\gamma$ such that $\mathcal{F}_{d_{\mathbf{i}}}(M)\neq\varnothing$, we have $X^\mu_{\mathbf{i}}\neq\varnothing$. By Lemma \ref{nonzero word components} and (2), we have
    \[e(\mathbf{i})M_\mu(\gamma)\neq0\implies e(\mathbf{i})M_\nu(\gamma)\neq0\implies e(\mathbf{i})M_\nu(\gamma)^{D_\gamma-b_{\mathbf{i}}}\neq0.\]
    Thus $M\in\mathbb{E}^\nu_\gamma$ by Lemma \ref{semistability and composition series}.
\end{proof}
\begin{lemma}\label{vanishing for different slope functions}
    The following are equivalent.
    \begin{enumerate}
        \item $\mathbb{E}^\mu_\gamma\subseteq\mathbb{E}^\nu_\gamma$.
        \item $I_\nu(\gamma)M_\mu(\gamma)=0$.
        \item $\Hom_{\mathcal{A}_\gamma}(P^\nu_p(\gamma),M_\mu(\gamma))=0$ for any $p\geqslant1$.
    \end{enumerate}
\end{lemma}
\begin{proof}
    (1)$\implies$(2). By Lemma \ref{inclusion of semistable loci}, $M_\mu(\gamma)$ is a quotient of $M_\nu(\gamma)$. Thus (2) follows from Proposition \ref{action of the face ideal} (1).

    (2)$\implies$(3). For any $p\geqslant1$ and $f\in\Hom_{\mathcal{A}_\gamma}(P^\nu_p(\gamma),M_\mu(\gamma))$, by Proposition \ref{action of the face ideal} (2), we have
    \[f(P^\nu_p(\gamma))=f(I_\nu(\gamma)P^\nu_p(\gamma))\subseteq I_\nu(\gamma)M_\mu(\gamma)=0.\]

    (3)$\implies$(1). Taking $p=1$, we see that the composition
    \[P^\nu_1(\gamma)\longrightarrow P^\nu_0(\gamma)=P^\mu_0(\gamma)\xrightarrow{Y_\gamma(\eta_\mu)}M_\mu(\gamma)\]
    is zero. By Theorem \ref{general projective resolution}, $Y_\gamma(\eta_\mu)$ induces a surjective homomorphism $M_\nu(\gamma)\rightarrow M_\mu(\gamma)$. Now (1) follows from Lemma \ref{inclusion of semistable loci}.
\end{proof}

In the following, we write $\partial^\mu_p$ for the differential of $P^\mu_\bullet(\gamma)$ and similarly for $\nu$. In particular, $\partial^\mu_0=\partial^\nu_0=0$.
\begin{proposition}\label{comparison of chain complexes}
    Let $\mu,\nu$ be two slope functions. Then $\mathbb{E}^\mu_\gamma\subseteq\mathbb{E}^\nu_\gamma$ if and only if there exists a morphism of chain complexes in $\mathcal{P}_\gamma$
    \[f:P^\nu_\bullet(\gamma)\rightarrow P^\mu_\bullet(\gamma)\]
    such that $f_0=\id_{Y_\gamma(C_\gamma)}$. Under the isomorphisms induced by the augmentations, $H_0(f)$ is the natural surjective homomorphism in Lemma \ref{inclusion of semistable loci}. Moreover, any two such morphisms $f$ are homotopic.
\end{proposition}
\begin{proof}
    Suppose first that $\mathbb{E}^\mu_\gamma\subseteq\mathbb{E}^\nu_\gamma$. Set $f_0=\id_{Y_\gamma(C_\gamma)}$. By Lemma \ref{vanishing for different slope functions} and Theorem \ref{general projective resolution}, we have
    \[Y_\gamma(\eta_\mu)\circ\partial^\nu_1=0,\qquad\im\partial^\nu_1\subseteq\Ker Y_\gamma(\eta_\mu)=\im\partial^\mu_1.\]
    Since $P^\nu_1(\gamma)$ is graded projective, we can pick $f_1$ such that $\partial^\mu_1\circ f_1=\partial^\nu_1$. Let $p\geqslant2$ and suppose that $f_0,\dots,f_{p-1}$ have been constructed. Since
    \[\partial^\mu_{p-1}\circ f_{p-1}\circ\partial^\nu_p=f_{p-2}\circ\partial^\nu_{p-1}\circ\partial^\nu_p=0,\]
    we have $\im(f_{p-1}\circ\partial^\nu_p)\subseteq\Ker\partial^\mu_{p-1}=\im\partial^\mu_p$. By the graded projectivity of $P^\nu_p(\gamma)$, we can pick $f_p$ such that $\partial^\mu_p\circ f_p=f_{p-1}\circ\partial^\nu_p$.

    Conversely, suppose that such an $f$ exists. Since $f_0=\id_{Y_\gamma(C_\gamma)}$, $H_0(f)$ is surjective. By Theorem \ref{general projective resolution} and Lemma \ref{inclusion of semistable loci}, we have $\mathbb{E}^\mu_\gamma\subseteq\mathbb{E}^\nu_\gamma$. Under the given identifications, $H_0(f)\circ Y_\gamma(\eta_\nu)=Y_\gamma(\eta_\mu)$. Since $Y_\gamma(\eta_\nu)$ is surjective, this determines $H_0(f)$ uniquely.

    Let $f,g$ be two such morphisms. We construct $h_p:P^\nu_p(\gamma)\rightarrow P^\mu_{p+1}(\gamma)$ such that
    \begin{equation}\label{homotopy of comparison maps}
        f_p-g_p=\partial^\mu_{p+1}\circ h_p+h_{p-1}\circ\partial^\nu_p.
    \end{equation}
    Set $h_{-1}=h_0=0$. Since $f_0=g_0$, (\ref{homotopy of comparison maps}) holds for $p=0$. Let $p\geqslant1$ and suppose that it holds in degrees less than $p$. Then
    \begin{align*}
        \partial^\mu_p\circ(f_p-g_p-h_{p-1}\circ\partial^\nu_p)
        &=(f_{p-1}-g_{p-1}-\partial^\mu_p\circ h_{p-1})\circ\partial^\nu_p\\
        &=h_{p-2}\circ\partial^\nu_{p-1}\circ\partial^\nu_p=0.
    \end{align*}
    Since $\Ker\partial^\mu_p=\im\partial^\mu_{p+1}$ and $P^\nu_p(\gamma)$ is graded projective, we can pick $h_p$ satisfying (\ref{homotopy of comparison maps}). Thus $f$ and $g$ are homotopic.
\end{proof}

For $\mathbb{E}^\mu_\gamma\subseteq\mathbb{E}^\nu_\gamma$, we pick a morphism $f_{\nu,\mu}:P^\nu_\bullet(\gamma)\rightarrow P^\mu_\bullet(\gamma)$ as in Proposition \ref{comparison of chain complexes}. For any two morphisms $f,g$ of chain complexes, we write $f\simeq g$ if $f$ and $g$ are homotopic.
\begin{corollary}\label{composition of comparison maps}
    Let $\mu,\nu,\tau$ be three slope functions such that $\mathbb{E}^\mu_\gamma\subseteq\mathbb{E}^\nu_\gamma\subseteq\mathbb{E}^\tau_\gamma$. Then
    \[f_{\nu,\mu}\circ f_{\tau,\nu}\simeq f_{\tau,\mu},\qquad f_{\mu,\mu}\simeq\id_{P^\mu_\bullet(\gamma)}.\]
\end{corollary}
\begin{proof}
    Since all the above morphisms are the identity in degree zero, the assertion follows from Proposition \ref{comparison of chain complexes}.
\end{proof}
\begin{corollary}\label{comparison with the projection}
    Suppose that $\mathbb{E}^\mu_\gamma\subseteq\mathbb{E}^\nu_\gamma$.
    \begin{enumerate}
        \item Under the isomorphisms in Corollary \ref{H0}, $H_0(f_{\nu,\mu})$ is the natural projection
        \[Y_\gamma(C_\gamma)/I_\nu(\gamma)Y_\gamma(C_\gamma)\twoheadrightarrow Y_\gamma(C_\gamma)/I_\mu(\gamma)Y_\gamma(C_\gamma).\]
        \item If $B_\nu(\gamma)\subseteq B_\mu(\gamma)$, then $f_{\nu,\mu}$ is homotopic to the inclusion in Proposition \ref{projection of Reineke complexes} and
        \[H_p(P^\mu_\bullet(\gamma)/P^\nu_\bullet(\gamma))\cong
        \begin{cases}
            I_\mu(\gamma)Y_\gamma(C_\gamma)/I_\nu(\gamma)Y_\gamma(C_\gamma),&p=1,\\
            0,&p\neq1.
        \end{cases}\]
        In particular, $P^\mu_\bullet(\gamma)/P^\nu_\bullet(\gamma)$ is contractible if and only if $\mathbb{E}^\mu_\gamma=\mathbb{E}^\nu_\gamma$.
    \end{enumerate}
\end{corollary}
\begin{proof}
    (1) Since $(f_{\nu,\mu})_0=\id_{Y_\gamma(C_\gamma)}$ and $\im\partial^\nu_1\subseteq\im\partial^\mu_1$, the assertion follows from the proof of Corollary \ref{H0}.

    (2) Since $F^0_{\mu,\nu}=\id_{K_{(\gamma)}}$, the inclusion is the identity in degree zero. Thus it is homotopic to $f_{\nu,\mu}$ by Proposition \ref{comparison of chain complexes}. By (1), $H_0(f_{\nu,\mu})$ is surjective. Thus by Theorem \ref{general projective resolution}, the long exact sequence in homology associated with the short exact sequence in Proposition \ref{projection of Reineke complexes} gives
    \[0\longrightarrow H_1(P^\mu_\bullet(\gamma)/P^\nu_\bullet(\gamma))\longrightarrow M_\nu(\gamma)\xrightarrow{H_0(f_{\nu,\mu})}M_\mu(\gamma)\longrightarrow0\]
    and $H_p(P^\mu_\bullet(\gamma)/P^\nu_\bullet(\gamma))=0$ for $p\neq1$. Now the formula follows from (1).

    If $\mathbb{E}^\mu_\gamma=\mathbb{E}^\nu_\gamma$, then the natural map $M_\nu(\gamma)\rightarrow M_\mu(\gamma)$ is the identity. Thus the quotient complex is acyclic and hence contractible since it is a bounded complex of graded projective modules. Conversely, if the quotient complex is contractible, then $H_0(f_{\nu,\mu})$ is an isomorphism. Hence $\mathbb{E}^\nu_\gamma\subseteq\mathbb{E}^\mu_\gamma$ by Lemma \ref{inclusion of semistable loci}.
\end{proof}

\subsection{Minimal graded projective resolutions}
By Corollary \ref{composition of comparison maps}, if $\mathbb{E}^\mu_\gamma=\mathbb{E}^\nu_\gamma$, then $P^\mu_\bullet(\gamma)$ and $P^\nu_\bullet(\gamma)$ are homotopy equivalent. They need not be isomorphic as chain complexes. In this subsection, we compare the minimal graded projective resolutions obtained from $P^\mu_\bullet(\gamma)$ and $P^\nu_\bullet(\gamma)$.

We first recall some basic notions and results on minimal complexes. Since each homogeneous component of $R(\gamma)$ is finite-dimensional, $\Hom_{\mathcal{P}_\gamma}(P,P')$ is finite-dimensional for any $P,P'\in\mathcal{P}_\gamma$. Moreover, all idempotents in $\mathcal{P}_\gamma$ split. Thus $\mathcal{P}_\gamma$ is a Krull--Schmidt category by \cite[Corollary~4.4]{Kra2015}. By Proposition \ref{contravariant equivalance} and Corollary \ref{complete set of indecomposable projective}, the indecomposable objects in $\mathcal{P}_\gamma$ are, up to isomorphism,
\[P_b\linp{a},b\in\mathcal{B}_\gamma,a\in\mathbb{Z}.\]

For any two indecomposable objects $T,T'\in\mathcal{P}_\gamma$, we have
\[\mathrm{rad}_{\mathcal{P}_\gamma}(T,T')=\{f\in\Hom_{\mathcal{P}_\gamma}(T,T')\mid f\text{ is not an isomorphism}\}.\]
For any $P,P'\in\mathcal{P}_\gamma$, a morphism $f:P\rightarrow P'$ belongs to $\mathrm{rad}_{\mathcal{P}_\gamma}(P,P')$ if and only if each component of $f$ with respect to the Krull--Schmidt decompositions of $P$ and $P'$ belongs to the corresponding radical. See \cite[Proposition~2.9 and the discussion following Corollary~4.4]{Kra2015}.
\begin{definition}
    A chain complex $P_\bullet=(P_p,\partial_p)$ in $\mathcal{P}_\gamma$ is called \emph{minimal} if
    \[\partial_p\in\mathrm{rad}_{\mathcal{P}_\gamma}(P_p,P_{p-1})\]
    for any $p\in\mathbb{Z}$.
\end{definition}
\begin{lemma}[{\cite[Lemma~4.2]{Bar2007}, \cite[Corollary~2.4 and Lemma~2.6]{Gru2023}}]\label{minimal complex}
    Let $P_\bullet$ be a bounded chain complex in $\mathcal{P}_\gamma$.
    \begin{enumerate}
        \item $P_\bullet$ is isomorphic to the direct sum of a minimal complex $P_\bullet^{\min}$ and finitely many complexes of the form
        \[\cdots\rightarrow0\rightarrow T\xrightarrow{\id_T}T\rightarrow0\rightarrow\cdots,\]
        where $T\in\mathcal{P}_\gamma$ is indecomposable. Thus $P_\bullet$ is homotopy equivalent to $P_\bullet^{\min}$.
        \item Any homotopy equivalence between two minimal complexes is an isomorphism of chain complexes. In particular, $P_\bullet^{\min}$ is uniquely determined up to isomorphism by the homotopy equivalence class of $P_\bullet$. We call $P_\bullet^{\min}$ the \emph{minimal complex} of $P_\bullet$.
    \end{enumerate}
\end{lemma}
Let $P_\bullet$ be a bounded chain complex in $\mathcal{P}_\gamma$ and $\pi:\mathcal{P}_\gamma\rightarrow\overline{\mathcal{P}}_\gamma=\mathcal{P}_\gamma/\mathrm{rad}_{\mathcal{P}_\gamma}$ be the natural functor. For any indecomposable object $T=P_b\linp{a}$, set
\[D_T=\End_{\overline{\mathcal{P}}_\gamma}(\pi T),V_p(T)=\Hom_{\overline{\mathcal{P}}_\gamma}(\pi T,\pi P_p).\]
Then $D_T$ is a division ring and $V_p(T)$ is a right $D_T$-vector space. We write $[P_p:T]$ for the multiplicity of $T$ as a direct summand of $P_p$. Thus $[P_p:T]=\dim_{D_T}V_p(T)$. The differential $\partial_p$ induces
\begin{align*}
    d_p(T):V_p(T)&\longrightarrow V_{p-1}(T)\\
    f&\longmapsto\pi(\partial_p)\circ f.
\end{align*}
Since $\pi(\partial_p^{\min})=0$ for any $p$, applying $\Hom_{\overline{\mathcal{P}}_\gamma}(\pi T,\pi(-))$ to the direct sum decomposition in Lemma \ref{minimal complex} (1), we immediately obtain the following corollary.
\begin{corollary}\label{multiplicity in a minimal complex}
    For any $p\in\mathbb{Z}$, we have
    \begin{align*}
        [P_p^{\min}:T]&=\dim_{D_T}H_p(V_\bullet(T))\\
        &=[P_p:T]-\rk_{D_T}d_p(T)-\rk_{D_T}d_{p+1}(T).
    \end{align*}
\end{corollary}

Now we come back to $P^\mu_\bullet(\gamma)$. By Lemma \ref{minimal complex} (1), we may regard $(P^\mu_\bullet(\gamma))^{\min}$ as a direct summand of $P^\mu_\bullet(\gamma)$. The term in degree zero of the complementary contractible summand is contained in $\im\partial^\mu_1=\Ker Y_\gamma(\eta_\mu)$. Thus by Theorem \ref{general projective resolution}, the restriction of $Y_\gamma(\eta_\mu)$ gives a minimal graded projective resolution
\[\cdots\longrightarrow(P^\mu_\bullet(\gamma))^{\min}_1\longrightarrow(P^\mu_\bullet(\gamma))^{\min}_0\longrightarrow M_\mu(\gamma)\longrightarrow0.\]
\begin{theorem}\label{comparison of minimal complexes}
    Let $0\neq\gamma\in\mathbb{N}Q_0$ and $\mu,\nu$ be two slope functions. The following are equivalent.
    \begin{enumerate}
        \item $\mathbb{E}^\mu_\gamma=\mathbb{E}^\nu_\gamma$.
        \item $M_\mu(\gamma)\cong M_\nu(\gamma)$ as graded left $R(\gamma)$-modules.
        \item $P^\mu_\bullet(\gamma)$ and $P^\nu_\bullet(\gamma)$ are homotopy equivalent as chain complexes in $\mathcal{P}_\gamma$.
        \item $(P^\mu_\bullet(\gamma))^{\min}\cong(P^\nu_\bullet(\gamma))^{\min}$ as chain complexes in $\mathcal{P}_\gamma$.
    \end{enumerate}
\end{theorem}
\begin{proof}
    (1)$\implies$(3). By Corollary \ref{composition of comparison maps}, we have
    \begin{align*}
        f_{\nu,\mu}\circ f_{\mu,\nu}&\simeq f_{\mu,\mu}\simeq\id_{P^\mu_\bullet(\gamma)},\\
        f_{\mu,\nu}\circ f_{\nu,\mu}&\simeq f_{\nu,\nu}\simeq\id_{P^\nu_\bullet(\gamma)}.
    \end{align*}
    Thus $P^\mu_\bullet(\gamma)$ and $P^\nu_\bullet(\gamma)$ are homotopy equivalent.

    (3)$\implies$(2) follows by taking the zeroth homology and applying Theorem \ref{general projective resolution}. Applying Lemma \ref{inclusion of semistable loci} to an isomorphism in (2) and its inverse gives (1). Finally, the equivalence between (3) and (4) follows from Lemma \ref{minimal complex}.
\end{proof}
In particular, if $\mathbb{E}^\mu_\gamma=\mathbb{E}^\nu_\gamma$, then we can obtain $P^\nu_\bullet(\gamma)$ from $P^\mu_\bullet(\gamma)$ by successively removing and adding finitely many direct summands of the form in Lemma \ref{minimal complex} (1), up to isomorphism.

\begin{corollary}\label{empty semistable locus and minimal complex}
    Let $0\neq\gamma\in\mathbb{N}Q_0$ and $\mu$ be a slope function. The following are equivalent.
    \begin{enumerate}
        \item $\mathbb{E}^\mu_\gamma=\varnothing$.
        \item $M_\mu(\gamma)=0$.
        \item $P^\mu_\bullet(\gamma)$ is contractible.
        \item $(P^\mu_\bullet(\gamma))^{\min}=0$.
    \end{enumerate}
\end{corollary}
\begin{proof}
    (1) implies (2) by the definition of $M_\mu(\gamma)$. The converse follows from Proposition \ref{indecomposable projective module over the face quotient}. By Theorem \ref{general projective resolution}, $M_\mu(\gamma)=0$ if and only if $P^\mu_\bullet(\gamma)$ is acyclic. Since it is a bounded complex of graded projective modules, this is equivalent to (3). The equivalence between (3) and (4) follows from Lemma \ref{minimal complex}.
\end{proof}
\begin{corollary}\label{comparison of graded projective resolutions}
    Suppose that $\mathbb{E}^\mu_\gamma=\mathbb{E}^\nu_\gamma$. Then the composition
    \[(P^\nu_\bullet(\gamma))^{\min}\hookrightarrow P^\nu_\bullet(\gamma)\xrightarrow{f_{\nu,\mu}}P^\mu_\bullet(\gamma)\twoheadrightarrow(P^\mu_\bullet(\gamma))^{\min}\]
    is an isomorphism of minimal graded projective resolutions lifting the identity of $M_\mu(\gamma)=M_\nu(\gamma)$, where the first and the last morphisms are the inclusion and the projection, respectively.
\end{corollary}
\begin{proof}
    By Corollary \ref{composition of comparison maps} and Lemma \ref{minimal complex} (1), all three morphisms are homotopy equivalences. Thus the composition is an isomorphism by Lemma \ref{minimal complex} (2). Since $\eta_\mu=\eta_\nu$ and $(f_{\nu,\mu})_0=\id_{Y_\gamma(C_\gamma)}$, we have
    \[Y_\gamma(\eta_\mu)\circ(f_{\nu,\mu})_0=Y_\gamma(\eta_\nu).\]
    Since the augmentations vanish on the terms in degree zero of the complementary contractible summands, the composition commutes with the induced augmentations.
\end{proof}
\begin{corollary}\label{minimal projective resolution for a real Schur root}
    Let $\beta$ be a real Schur root and $\mu,\nu$ be two slope functions such that the exceptional representation $M_\beta$ is both $\mu$-stable and $\nu$-stable. Then
    \[(P^\mu_\bullet(\beta))^{\min}\cong(P^\nu_\bullet(\beta))^{\min}\]
    as chain complexes in $\mathcal{P}_\beta$. Together with the induced augmentations, they give isomorphic minimal graded projective resolutions of $M(\beta)$.
\end{corollary}
\begin{proof}
    By Lemma \ref{real Schur root single orbit}, we have $\mathbb{E}^\mu_\beta=\mathcal{O}_\beta=\mathbb{E}^\nu_\beta$. Now the assertion follows from Theorem \ref{projective resolution for a real Schur root} and Corollary \ref{comparison of graded projective resolutions}.
\end{proof}

\subsection{An example of wall-crossing}
We come back to Example \ref{A3 single orbit}. We are going to give an example in which the set of destabilizing dimension vectors changes when we cross a wall, while the open subvariety of semistable representations remains unchanged.
\begin{example}\label{wall-crossing for A3}
    Let $Q$ be the quiver $1\rightarrow2\rightarrow3$ of type $A_3$ and $\gamma=(1,1,1)$. For $-1<t<1$ and $\alpha=(\alpha_1,\alpha_2,\alpha_3)$, we take
    \[\Theta_t(\alpha)=\alpha_1+t\alpha_2-(1+t)\alpha_3,\qquad\rho(\alpha)=\dim\alpha\]
    and write $\mu_t$ for the corresponding slope function. In particular, $\mu_0$ is the slope function in Example \ref{A3 single orbit}. Since $\mu_t(\gamma)=0$, we have $c^{\mu_t}_\gamma=\Theta_t$ and
    \[B_{\mu_t}(\gamma)=\begin{cases}
        \{e_1,e_1+e_2,e_1+e_3\},&-1<t<0,\\
        \{e_1,e_1+e_2\},&t=0,\\
        \{e_1,e_1+e_2,e_2\},&0<t<1.
    \end{cases}\]
    Thus $c^{\mu_t}_\gamma$ crosses the wall $H_{e_2,\gamma}=H_{e_1+e_3,\gamma}$ at $t=0$.

    As in Example \ref{A3 single orbit}, we identify $(x,y)\in\mathbb{E}_\gamma$ with the representation $\mathbb{C}\xrightarrow{x}\mathbb{C}\xrightarrow{y}\mathbb{C}$ and set $Z_1=\{x=0\}$, $Z_2=\{y=0\}$ and $o=(0,0)$. Note that $(x,y)$ admits a subrepresentation of dimension vector $e_1+e_3$ (resp. $e_2$) if and only if $x=0$ (resp. $y=0$). Thus for any $-1<t<1$, we have
    \[\mathbb{E}^{\mu_t}_\gamma=\mathbb{E}_\gamma-(Z_1\cup Z_2)=G_\gamma\cdot(1,1)=\mathbb{E}^{\mu_0}_\gamma.\]
    By Corollary \ref{comparison of graded projective resolutions}, all these slope functions give isomorphic minimal graded projective resolutions of $M_{\mu_0}(\gamma)$.

    Let us write down these complexes explicitly. We keep the notation $r_{A,B}$ in Example \ref{A3 single orbit}. For $-1<t<0$, we have
    \[\mathscr{D}_{\mu_t}(\gamma)-\mathscr{D}_{\mu_0}(\gamma)=\{(e_1+e_3,e_2),(e_1,e_3,e_2)\}.\]
    Since $K_{(e_1+e_3,e_2)}=K_{(e_1,e_3,e_2)}=\mathbb{Q}_{Z_1}$, the Reineke complex $\mathcal{I}^\bullet_{\mu_t}(\gamma)$ is
    \[\mathbb{Q}_{\mathbb{E}_\gamma}
    \xrightarrow{\left(\begin{smallmatrix}r_{\mathbb{E}_\gamma,Z_1}\\r_{\mathbb{E}_\gamma,Z_2}\\r_{\mathbb{E}_\gamma,Z_1}\end{smallmatrix}\right)}
    \mathbb{Q}_{Z_1}\oplus\mathbb{Q}_{Z_2}\oplus\mathbb{Q}_{Z_1}
    \xrightarrow{\left(\begin{smallmatrix}-r_{Z_1,\{o\}}&r_{Z_2,\{o\}}&0\\-\id&0&\id\end{smallmatrix}\right)}
    \mathbb{Q}_{\{o\}}\oplus\mathbb{Q}_{Z_1}.\]
    Indeed, for $d=(e_1,e_3,e_2)$, we have $\partial_1d=(e_1+e_3,e_2)$ and $\partial_2d=(e_1,e_2+e_3)$. Both forgetful maps are the identity on $Z_1$. This gives the second row of the matrix of $\partial^1$. By the automorphism of $\mathbb{Q}_{Z_1}\oplus\mathbb{Q}_{Z_2}\oplus\mathbb{Q}_{Z_1}$ given by
    \[(s_1,s_2,s_3)\longmapsto(s_1,s_2,s_3-s_1),\]
    we obtain the direct sum of $\mathcal{I}^\bullet_{\mu_0}(\gamma)$ and $\mathbb{Q}_{Z_1}\xrightarrow{\id}\mathbb{Q}_{Z_1}$ in degrees $1$ and $2$.

    For $0<t<1$, we have
    \[\mathscr{D}_{\mu_t}(\gamma)-\mathscr{D}_{\mu_0}(\gamma)=\{(e_2,e_1+e_3),(e_2,e_1,e_3)\}.\]
    Similarly, $K_{(e_2,e_1+e_3)}=K_{(e_2,e_1,e_3)}=\mathbb{Q}_{Z_2}$ and the Reineke complex $\mathcal{I}^\bullet_{\mu_t}(\gamma)$ is
    \[\mathbb{Q}_{\mathbb{E}_\gamma}
    \xrightarrow{\left(\begin{smallmatrix}r_{\mathbb{E}_\gamma,Z_1}\\r_{\mathbb{E}_\gamma,Z_2}\\r_{\mathbb{E}_\gamma,Z_2}\end{smallmatrix}\right)}
    \mathbb{Q}_{Z_1}\oplus\mathbb{Q}_{Z_2}\oplus\mathbb{Q}_{Z_2}
    \xrightarrow{\left(\begin{smallmatrix}-r_{Z_1,\{o\}}&r_{Z_2,\{o\}}&0\\0&\id&-\id\end{smallmatrix}\right)}
    \mathbb{Q}_{\{o\}}\oplus\mathbb{Q}_{Z_2}.\]
    In this case, we take the automorphism $(s_1,s_2,s_3)\mapsto(s_1,s_2,s_2-s_3)$ of $\mathbb{Q}_{Z_1}\oplus\mathbb{Q}_{Z_2}\oplus\mathbb{Q}_{Z_2}$ and obtain the direct sum of $\mathcal{I}^\bullet_{\mu_0}(\gamma)$ and $\mathbb{Q}_{Z_2}\xrightarrow{\id}\mathbb{Q}_{Z_2}$ in degrees $1$ and $2$.

    In both cases, $F_{\mu_t,\mu_0}$ is the projection onto the first direct summand. Since $D_\gamma=2$, $\mathcal{L}_{132}=\mathbb{Q}_{Z_1}[1]$ and $\mathcal{L}_{213}=\mathbb{Q}_{Z_2}[1]$, shifting each term by $2$ and applying $Y_\gamma$, we obtain
    \[P^{\mu_t}_\bullet(\gamma)/P^{\mu_0}_\bullet(\gamma)\cong
    \begin{cases}
        \big(R(\gamma)e(132)\linp{1}\xrightarrow{\id}R(\gamma)e(132)\linp{1}\big),&-1<t<0,\\
        \big(R(\gamma)e(213)\linp{1}\xrightarrow{\id}R(\gamma)e(213)\linp{1}\big),&0<t<1,
    \end{cases}\]
    where the two terms on the right hand side are in degrees $2$ and $1$, respectively. Thus the quotient complex is contractible, as follows also from Corollary \ref{comparison with the projection} (2).

    Finally, by Example \ref{A3 single orbit}, the four objects
    \[\mathcal{L}_{321}=C_\gamma,\quad\mathcal{L}_{132}=\mathbb{Q}_{Z_1}[1],\quad\mathcal{L}_{213}=\mathbb{Q}_{Z_2}[1],\quad\mathcal{L}_{123}=\mathbb{Q}_{\{o\}}\]
    have pairwise different supports and their endomorphism rings in $\mathcal{Q}_\gamma$ are all isomorphic to $\mathbb{Q}$. Thus by Proposition \ref{contravariant equivalance}, no two consecutive terms of $P^{\mu_0}_\bullet(\gamma)$ have a common indecomposable direct summand up to isomorphism. Hence $P^{\mu_0}_\bullet(\gamma)$ is minimal.

    We can also see the cancellation directly from Corollary \ref{multiplicity in a minimal complex}. For $-1<t<0$ (resp. $0<t<1$), take $T=R(\gamma)e(132)\linp{1}$ (resp. $T=R(\gamma)e(213)\linp{1}$). By the above matrices, we have $\rk_{D_T}d_2(T)=1$ and $d_1(T)=0$. Thus the multiplicities of $T$ in degrees $2$ and $1$ of the minimal complex are $1-1=0$ and $2-1=1$, respectively.

    In either case, we have $(P^{\mu_t}_\bullet(\gamma))^{\min}\cong P^{\mu_0}_\bullet(\gamma)$, where the latter is
    \[0\longrightarrow R(\gamma)e(123)\linp{2}\xrightarrow{\partial_2}\big(R(\gamma)e(132)\oplus R(\gamma)e(213)\big)\linp{1}\xrightarrow{\partial_1}R(\gamma)e(321)\longrightarrow0\]
    with $\partial_2$ and $\partial_1$ given in Example \ref{A3 single orbit}. Thus $P^{\mu_t}_\bullet(\gamma)$ gives a graded projective resolution of $M_{\mu_0}(\gamma)$ for any $-1<t<1$, and this resolution is minimal if and only if $t=0$. In particular, (\ref{A3 projective resolution}) is a minimal graded projective resolution of $M_{\mu_t}(\gamma)$ for any $-1<t<1$.
\end{example}
\section*{Acknowledgments}
This work was supported by NSF of China (No. 12371036).
\section*{Declaration of AI use}
The authors used ChatGPT to assist in improving some of the mathematical arguments and the English expression. The table of notation in Subsection 1.3 is generated by ChatGPT and carefully checked by the authors. The authors take full responsibility
for all mathematical results, arguments, and proofs in the paper.

\end{document}